\documentclass[12pt,twoside,a4paper]{article}

\usepackage{amsmath}
\usepackage{amssymb}
\usepackage{mathrsfs}
\usepackage{amsthm}
\usepackage[noadjust]{cite}

\usepackage{latexsym}

\usepackage{indentfirst}
\usepackage{xcolor}
\usepackage{txfonts}

\usepackage{anysize}

\allowdisplaybreaks[2]
\usepackage{tikz,float}
\usepackage[colorlinks=true,
  linkcolor=red,
  citecolor=blue,
  urlcolor=magenta,
  backref=page]{hyperref}

\def\R{{\mathbb R}}
\def\rn{{{\R}^n}}
\def\D{\mathcal{D}}
\def\d{\mathrm{d}}

\newtheorem{theorem}{Theorem}[section]
\newtheorem{lemma}[theorem]{Lemma}
\newtheorem{corollary}[theorem]{Corollary}
\newtheorem{proposition}[theorem]{Proposition}
\newtheorem{example}[theorem]{Example}
\theoremstyle{definition}
\newtheorem{remark}[theorem]{Remark}
\newtheorem{definition}[theorem]{Definition}

\numberwithin{equation}{section}

\usepackage[T1]{fontenc}
\usepackage{mathtools,esint,array}
\newcommand{\Z}{\mathbb Z}

\newcommand{\dd}{\,\mathrm d}

\newcommand{\avint}{\mathop{\fint}}
\DeclareMathOperator{\supp}{supp}
\DeclareMathOperator*{\esssup}{ess\,sup}

\hypersetup{pdftitle={Sharp Herz conditions and optimal weight dependence for Fourier multipliers on matrix-weighted Triebel-Lizorkin spaces},
pdfauthor={Tengfei Bai, Pengfei Guo and Jingshi Xu},
pdfsubject={Sharp Herz conditions and quantitative matrix-weighted multiplier estimates},
pdfkeywords={Fourier multipliers, matrix weights, Triebel-Lizorkin spaces, Herz conditions}}
\newcommand{\avg}[2]{\langle #1\rangle_{#2}}
\begin{document}
\title{Sharp Herz conditions and optimal weight dependence for Fourier multipliers on matrix-weighted Triebel--Lizorkin spaces
\footnotetext{\hspace{-0.35cm}2020 {\it Mathematics Subject Classification}.
Primary 42B15; Secondary 42B25, 42B35, 46E40.\endgraf
{\it Key words and phrases}. Fourier multiplier, matrix weight,
homogeneous Triebel--Lizorkin space, Herz condition, sharp weighted estimate.}}
\author{Tengfei Bai, Pengfei Guo and Jingshi Xu\thanks{Corresponding author,
E-mail: \texttt{jingshixu@126.com}.}}
\date{}
\maketitle
\begin{center}
\begin{minipage}{13cm}
{\small\textbf{Abstract:}\quad
Let $0<p<\infty$, $0<q\leq\infty$ and $\alpha\in\mathbb R$.
We determine sharp Herz conditions on the localized kernels of
Fourier multipliers for boundedness on the homogeneous
Triebel--Lizorkin spaces $\dot F_p^{\alpha,q}(W)$ for all matrix
weights $W\in\mathcal A_p$ on $\mathbb R^n$. For the Herz spaces
$K_u^{s,t}$, $0<u,t\leq\infty$, the critical decay is
$\max\{n/\min\{1,p\},n/q-n/u\}$. We determine the admissible
summability indices $t$ at critical decay. For $q\ne p$, whenever
the critical decay is admissible, we also determine the optimal
power of $[W]_{\mathcal A_p}$ at the largest admissible $t$.}
\end{minipage}
\end{center}

\clearpage
\setcounter{tocdepth}{2}
\begingroup
\hypersetup{linkcolor=black}
\tableofcontents
\endgroup
\clearpage

\section{Introduction}\label{sec:introduction}
Let $n,N\in\mathbb N$, $0<p<\infty$, $0<q\leq\infty$ and $\alpha\in\mathbb R$.
For $m\in L^\infty(\mathbb R^n)$, let $T_m\vec f:=(m\widehat{\vec f})^\vee$
act componentwise on $\mathbb C^N$-valued Schwartz functions.
We study which conditions on the localized kernels
$(m(2^j\cdot)\varphi)^\vee$, $j\in\mathbb Z$, ensure that $T_m$ is bounded on
$\dot F_p^{\alpha,q}(W)$ for every $N\times N$ matrix weight
$W\in\mathcal A_p$. We also determine the optimal dependence of the
multiplier norm on $[W]_{\mathcal A_p}$ at the critical indices.

In the unweighted case, Park \cite{Park} measured the localized kernels
in the Herz spaces $K_u^{s,t}$, where $u$ measures integrability on
each annulus, $s$ measures decay and $t$ measures summability over annuli.
His counterexamples show that even for $1<p,q<\infty$ with $p\ne q$,
a uniform $L^1$ bound on these kernels does not suffice for boundedness
on $\dot F_p^{0,q}$ \cite[Theorem~3.2]{Park}.
For $0<q<\min\{1,p\}$ and $u>q$, Park also showed that
$s\geq n/q-n/u$ and that $t\leq q$ at equality
\cite[Theorem~3.3]{Park}.
In \cite{ParkVV}, Park obtained $L^p(\ell^q)$ estimates for sequences
of multipliers acting on functions with prescribed Fourier supports
under uniform Sobolev conditions on the rescaled symbols.

Roudenko \cite{Roudenko03} studied matrix-weighted Besov spaces
for $1<p<\infty$, and Frazier and Roudenko \cite{FR04} treated
$0<p\le1$. An important tool in this theory is the reducing operator,
which represents the average of $|W^{1/p}\vec v|^p$ over a cube
up to equivalence, uniformly in $\vec v\in\mathbb C^N$
\cite[Proposition~1.2]{Goldberg03}, \cite[p.~1237]{FR04}.
Frazier and Roudenko \cite{FR21} subsequently developed the
Littlewood--Paley theory of matrix-weighted Triebel--Lizorkin spaces.

In a series of papers, Bu, Hyt\"onen, Yang and Yuan developed the
theory of matrix-weighted Besov-type and Triebel--Lizorkin-type spaces.
They introduced $\mathcal A_p$-dimensions of matrix weights and identified
the corresponding sequence spaces via the $\varphi$-transform
\cite{BHYY1}. They then obtained sharp boundedness criteria for
almost diagonal operators on these sequence spaces \cite{BHYYII}.
These estimates led to molecular and wavelet characterizations and
boundedness results for pseudo-differential and Calder\'on--Zygmund
operators \cite{BHYYIII}.

For the larger class of matrix $\mathcal A_{p,\infty}$ weights, the same
authors introduced lower and upper dimensions and used them to obtain
sharp estimates for reducing operators associated with different
cubes \cite{BHYYdim}. They applied these estimates to the study of
inhomogeneous Besov-type and Triebel--Lizorkin-type spaces
\cite{BHYYinfty}. Bu, Yang, Yuan and Zhang \cite{BYYZ} obtained
real-variable characterizations and Sobolev embeddings for a more
general scale defined by growth functions. Yang, Yuan and Zhang
\cite{YYZop} studied pseudo-differential and Calder\'on--Zygmund
operators on this scale. For related developments on matrix-weighted
Hardy and Campanato spaces, we refer to \cite{BCYY,CYY}. Variable
smoothness, anisotropic dilations and the multi-parameter setting
are treated in \cite{YYZvar,BFXYY,BCHYY}, respectively.

For Fourier multipliers on $\dot F_p^{\alpha,q}(W)$, Wang, Yang and
Zhang \cite[Theorem~4.8]{WYZ} used real-variable characterizations of these spaces
to establish boundedness under a generalized H\"ormander condition.
Here we ask how much decay of the localized kernels is required
for a given annular integrability index $u$, and which summability
indices $t$ are admissible at the critical decay.
For $\dot B_p^{\alpha,q}(W)$, our results in
\cite[Corollary~2.12 and Theorems~2.14 and~2.15]{BGX} give the
critical decay $n/\min\{1,p\}$ over $\mathcal A_p$, independently
of $q$, as well as quantitative multiplier estimates.
To see how the role of
$q$ changes, let $\{\phi_j\}_{j\in\mathbb Z}$ be as in \eqref{eq:resolution}
and put $F_j:=2^{j\alpha}|W^{1/p}(\phi_j*\vec f)|$. Then
\[
 \|\vec f\|_{\dot B_p^{\alpha,q}(W)}
 =\big\|\{\|F_j\|_{L^p}\}_{j\in\mathbb Z}\big\|_{\ell^q},\qquad
 \|\vec f\|_{\dot F_p^{\alpha,q}(W)}
 =\big\|\|\{F_j\}_{j\in\mathbb Z}\|_{\ell^q}\big\|_{L^p}.
\]
For $q=p$, the two quasi-norms coincide. For general $q$, a uniform
estimate at each frequency suffices in the Besov case. In the
Triebel--Lizorkin case, one must also control how the functions at
different frequencies overlap in space.

Our first result combines the restriction on $s$ from the Besov
examples in \cite[Corollary~2.12~(iii) and~(iv)]{BGX} with the
restriction from \cite[Theorem~3.3]{Park}.
Theorems~\ref{th:full} and~\ref{th:necessity} give the critical decay
over the whole class $\mathcal A_p$,
\[
 s_{\rm crit}=\max\left\{\frac n{\min\{1,p\}},\frac nq-\frac nu\right\},
\]
and determine the full range of $t$ at equality. In particular, for
$1<p<\infty$ and $0<q<1$, the critical decay remains $n$ as $u$
increases up to $q/(1-q)$, whereas the largest admissible $t$ changes
from $\infty$ to $q$ at $u=q/(1-q)$.

Our second question concerns the optimal power of the weight
characteristic. Recent quantitative results for matrix weights
include estimates for fractional integrals and Sobolev inequalities
\cite{YYZsharp} and weak-type inequalities \cite{BYYweak}.
For Besov spaces and $0<u<\infty$, the optimal power under the
critical Herz condition is $2/p$ \cite[Theorem~2.15]{BGX}.
For Triebel--Lizorkin spaces, even when the critical Herz condition
is unchanged, the optimal
power of $[W]_{\mathcal A_p}$ can depend on $q$. For example, let
$2<p<\infty$ and $0<u<\infty$. Under the same condition
$\mathcal K_u^{n,\infty}[m]\leq1$, Theorem~\ref{th:weight} and
\cite[Theorem~2.15]{BGX} give, for $1\le q\le\infty$,
\[
 \|T_m\|_{\dot F_p^{\alpha,q}(W)\to\dot F_p^{\alpha,q}(W)}
 \lesssim
 \begin{cases}
 [W]_{\mathcal A_p},&q=1,\\
 [W]_{\mathcal A_p}^{1/q+(1-1/q)/(p-1)},&1<q<p,\\
 [W]_{\mathcal A_p}^{2/p},&p\le q\le\infty.
 \end{cases}
\]
Each power is optimal. As $q$ increases from $1$ to $p$, the exponent
decreases from $1$ to $2/p$ and then remains constant.

For $q>p$, randomization reduces the problem to a supremum over
frequencies. For $1<q<p$, we interpolate between the estimates
at $q=1$ and $q=p$. At $q=1$, we estimate a positive integral
operator by comparing the masses of dyadic cubes at different scales.
For $q<1$, we also count the levels at which a cube carries a large
fraction of the mass of an ancestor in some direction of $\mathbb C^N$.
For $1<p\le2$, this count allows us to apply the $q=1$ estimate
on successive sets of active levels. We estimate the other levels
one annulus at a time and use matrix-weighted extrapolation for $p>2$.

We state the results in Section~\ref{sec:main} and illustrate the
Herz conditions in Subsection~\ref{subsec:examples}. In
Section~\ref{sec:tools} we reduce the multiplier estimates to estimates
for finite sequences of functions with prescribed Fourier supports
and prove the necessity of the Herz conditions.
Section~\ref{sec:small} treats $0<p\le1$. For $1<p<\infty$,
Section~\ref{sec:large} treats $u=\infty$ with $q\ge1$ and
$0<u<\infty$ with $q>p$. In Section~\ref{sec:count}, we use
the directional masses of the weight to treat $0<q<p$ with
$0<u<\infty$ and complete the proof of Theorem~\ref{th:full}.
The examples in
Section~\ref{sec:lower} give the lower estimates for the powers
of the weight characteristic.

\section{Preliminaries and main results}\label{sec:main}
\subsection{Notation and definitions}
We write $\mathbb N=\{1,2,\ldots\}$ and $\mathbb N_0=\mathbb N\cup\{0\}$.
Throughout this article, $n,N\in\mathbb N$ are fixed and $|\cdot|$ denotes the
Euclidean norm on $\mathbb R^n$ or $\mathbb C^N$.
We write $\log$ for the natural logarithm and $\log_2$ for the logarithm to base $2$.
We use $\vec f,\vec g,\vec h$ for $\mathbb C^N$-valued functions
and $f,g,h$ for scalar-valued functions.
For a matrix $M$, $\|M\|$
denotes its operator norm. We write $B(x,r)=\{y\in\mathbb R^n:|y-x|<r\}$ for $x\in\mathbb R^n$ and $r>0$,
$\operatorname{dist}(x,E)=\inf_{y\in E}|x-y|$, $\mathbf1_E$ for the indicator
of a measurable set $E$, and $\#E$ for the cardinality of the set $E$.
For $t\in\mathbb R$, $\lceil t\rceil$ denotes the smallest integer greater than or equal to $t$.
The matrix $I_N$ is the identity on $\mathbb C^N$. $M^*$ is the conjugate
transpose of $M$.
For the standard basis $\{\vec e_i\}_{i=1}^N$ of $\mathbb C^N$,
\[
 \max_{1\leq i\leq N}|M\vec e_i|\leq\|M\|
 \leq\left(\sum_{i=1}^N|M\vec e_i|^2\right)^{1/2},\qquad
 \|M\|=\|M^*\|.
\]
All cubes have sides parallel to the coordinate axes. The center and side length of a cube $Q$ are denoted by $c_Q$ and
$\ell(Q)$, respectively, and $\lambda Q$ is its concentric dilation by
$\lambda>0$. We write $\avint_Q g=|Q|^{-1}\int_Qg$. The notation
$X\lesssim Y$ means $X\leq CY$ for a constant independent of the multiplier
and the functions being estimated. $X\asymp Y$ means $X\lesssim Y\lesssim X$.

We use $1/\infty=0$, $a_+=\max(a,0)$ and $r'=r/(r-1)$ for $1<r<\infty$.
For $x\in\rn$, put $|x|_\infty=\max_{1\leq i\leq n}|x_i|$.
A dyadic grid $\D$ in $\rn$ is a collection of half-open cubes
such that
\[
 \D=\bigcup_{j\in\Z}\D_j,\qquad
 \D_j=\{Q\in\D:\ell(Q)=2^{-j}\},\quad j\in\Z,
\]
each $\D_j$ is a partition of $\rn$, and any two cubes in $\D$
are either disjoint or one contains the other. For example, the
standard dyadic grid is
\[
 Q_{j,\nu}:=2^{-j}([0,1)^n+\nu),\qquad
 \D^{\,0}:=\{Q_{j,\nu}:j\in\Z,\ \nu\in\Z^n\}.
\]
For $x\in\rn$ and $j\in\Z$, let $Q_j(x)$ be the unique cube in
$\D_j$ containing $x$. For $Q\in\D$, its generation $k(Q)$ and
the family ${\rm ch}(Q)$ of its $2^n$ dyadic children are given by
\[
 k(Q)=-\log_2\ell(Q),\qquad
 {\rm ch}(Q)=\{R\in\D_{k(Q)+1}:R\subset Q\}.
\]
For $l\in\mathbb N_0$, let $Q^{(l)}$ be the unique cube in
$\D_{k(Q)-l}$ containing $Q$. In particular, $Q^{(0)}=Q$ and
$Q^{(1)}$ is the dyadic parent of $Q$.

\begin{lemma}[{\cite[Theorem~3.1]{LN15}}]\label{lem:adjacent-grids}
There exist $3^n$ dyadic grids $\D^{(1)},\ldots,\D^{(3^n)}$ in $\rn$
such that for every cube $P\subset\rn$, there exists
$Q\in\bigcup_{a=1}^{3^n}\D^{(a)}$ satisfying
\[
 P\subseteq Q,\qquad \ell(Q)\le6\ell(P).
\]
\end{lemma}

\begin{definition}[{\cite[Subsection~2.1]{Lerner16}}]\label{def:sparse}
Let $0<\eta<1$. A family $\mathcal S\subseteq\D$ is said to be
\emph{$\eta$-sparse} if there exist pairwise disjoint measurable sets
$E_S\subseteq S$, $S\in\mathcal S$, such that $|E_S|\ge\eta|S|$
for every $S\in\mathcal S$.
\end{definition}

The stopping families used below satisfy the stronger condition
\[
 \left|\bigcup_{\substack{T\in\mathcal S\\T\subsetneq S}}T\right|
 \le |S|/2,\qquad S\in\mathcal S.
\]
Taking $E_S$ to be the complement of this union in $S$ shows that
each such family is $1/2$-sparse.

For a locally integrable
function $g$ and a scalar weight $w$, put
\[
 \avg gQ:=\fint_Q g(x)\dd x,\qquad w(E):=\int_E w(x)\dd x .
\]
We denote by $\mathcal M$ and $\mathcal M^{\D}$ the uncentered Hardy--Littlewood maximal
operator and the dyadic maximal operator associated with $\D$, respectively. Thus
\[
 \mathcal M g(x):=\sup_{Q\ni x}\fint_Q |g(y)|\dd y,\qquad
 \mathcal M^{\D}g(x):=\sup_{\substack{Q\in\D\\x\in Q}}\fint_Q |g(y)|\dd y.
\]

\begin{lemma}\label{lem:hl-norm}
Let $1<r<\infty$ and $g\in L^r(\rn)$. Then
\[
 \|\mathcal M g\|_{L^r}\le C_n\frac{r}{r-1}\|g\|_{L^r}.
\]
\end{lemma}
\begin{proof}
By Lemma~\ref{lem:adjacent-grids}, for every cube $Q\ni x$ there exist
$a\in\{1,\ldots,3^n\}$ and $P\in\D^{(a)}$ such that $Q\subseteq P$ and $|P|\le6^n|Q|$. Hence
\[
 \fint_Q|g(y)|\dd y\le6^n\fint_P|g(y)|\dd y
 \le6^n\max_{1\le a\le3^n}\mathcal M^{\D^{(a)}}g(x).
\]
Taking the supremum over $Q\ni x$ and applying \cite[(15.2)]{LN15} with $w\equiv1$, we obtain
\[
 \|\mathcal M g\|_{L^r}\le 6^n\sum_{a=1}^{3^n}\|\mathcal M^{\D^{(a)}}g\|_{L^r}
 \le 18^n\frac{r}{r-1}\|g\|_{L^r}.\qedhere
\]
\end{proof}

\par\smallskip
For a positive definite Hermitian matrix $H\in\mathbb C^{N\times N}$,
the spectral theorem gives a unitary matrix $U$ and positive
eigenvalues $\lambda_1,\ldots,\lambda_N$ such that
\[
 H=U\operatorname{diag}(\lambda_1,\ldots,\lambda_N)U^*.
\]
For $t\in\mathbb R$, define
\[
 H^t:=U\operatorname{diag}(\lambda_1^t,\ldots,\lambda_N^t)U^*.
\]
This definition is independent of the choice of the orthonormal
eigenbasis. See \cite[Theorems~2.5.6~(c) and~4.1.8]{HJMatrix}.

A matrix weight is a measurable function
$W:\mathbb R^n\to\mathbb C^{N\times N}$ whose entries are locally
integrable and whose values are positive definite Hermitian matrices
almost everywhere. For $0<p<\infty$, $L^p(W)$ consists of all measurable
$\vec f:\mathbb R^n\to\mathbb C^N$ such that
\begin{equation*}
 \|\vec f\|_{L^p(W)}
 :=\left(\int_{\mathbb R^n}|W^{1/p}(x)\vec f(x)|^p\dd x\right)^{1/p}<\infty.
\end{equation*}
We recall the matrix Muckenhoupt condition in the integral form
of Roudenko \cite{Roudenko03} for $1<p<\infty$ and of Frazier
and Roudenko \cite{FR04} for $0<p\leq1$. We use the normalization
of \cite[Definition~2.1]{Nielsen}.
\begin{definition}\label{def:ap}
Let $0<p<\infty$, and let $W$ be a matrix weight.
If $1<p<\infty$, define
\[
 [W]_{\mathcal A_p}:=\sup_Q\avint_Q\left(\avint_Q
 \left\|W^{1/p}(x)W^{-1/p}(y)\right\|^{p'}\dd y\right)^{p/p'}\dd x.
\]
If $0<p\leq1$, define
\[
 [W]_{\mathcal A_p}:=\sup_Q\esssup_{y\in Q}\avint_Q
 \left\|W^{1/p}(x)W^{-1/p}(y)\right\|^p\dd x.
\]
We write $W\in\mathcal A_p$ if $[W]_{\mathcal A_p}<\infty$.
The suprema are taken over all cubes in $\mathbb R^n$.
\end{definition}
For $v\in\mathbb C^N\setminus\{0\}$, put $w_v(x)=|W^{1/p}(x)v|^p$.
For $1<p<\infty$, define the dual weight by
\[
 \widetilde W:=W^{-p'/p}=W^{-1/(p-1)}.
\]
For $0<q\leq\infty$ and a sequence $\{\vec g_j\}_{j\in I}$ of measurable
$\mathbb C^N$-valued functions indexed by $I\subseteq\mathbb Z$, put
\[
 \|\{\vec g_j\}_{j\in I}\|_{L^p(W;\ell^q)}
 :=\left(\int_{\rn}\left(\sum_{j\in I}|W^{1/p}(x)\vec g_j(x)|^q\right)^{p/q}
 \dd x\right)^{1/p},
\]
with the usual modification when $q=\infty$.
When $W=I_N$, we write $L^p(\ell^q)$.
Let $\mathcal S(\mathbb R^n)$ be the Schwartz space and
$\mathcal S_0(\mathbb R^n)=\{f\in\mathcal S:
\int_{\mathbb R^n}x^\gamma f(x)\dd x=0\text{ for all }
\gamma\in\mathbb N_0^n\}$.
We identify $\mathcal S_0'$ with tempered distributions modulo polynomials.
The Fourier transform is defined by
\begin{equation*}
 \widehat f(\xi)=\int_{\mathbb R^n}f(x)e^{-2\pi ix\cdot\xi}\dd x,
\end{equation*}
and the inverse Fourier transform is defined by $f^\vee(x)=\widehat f(-x)$.
For a function of several variables, we use $\mathcal F_y$
to denote the Fourier transform with respect to the variable $y$.

Let $\phi\in\mathcal S(\rn)$ satisfy
\begin{equation}\label{eq:resolution}
 \supp\widehat\phi\subset\{\xi:1/2\leq|\xi|\leq2\},\qquad
 \sum_{j\in\mathbb Z}\widehat\phi(2^{-j}\xi)=1,\qquad \xi\ne0.
\end{equation}
We choose $\phi$ so that
\[
 \widehat\phi(\xi)>0\qquad\text{for }3/5\leq|\xi|\leq5/3
\]
and, for some $\delta\in(0,1)$, whenever $1-\delta<|\xi|<1+\delta$,
\[
 \widehat\phi(\xi)=1,\qquad
 \widehat\phi(2^{-j}\xi)=0\quad\text{for all }j\in\Z\setminus\{0\}.
\]
Put
\[
 \phi_j(x)=2^{jn}\phi(2^jx),\qquad
 j\in\mathbb Z.
\]
Since $\widehat\phi_j$ vanishes near the origin, $\phi_j$ has
vanishing moments of every order. Hence for every vector-valued
polynomial $\vec P$,
\[
 \phi_j*(\vec f+\vec P)=\phi_j*\vec f,\qquad j\in\mathbb Z.
\]
Thus $\phi_j*\vec f$ is independent of the representative of
$\vec f\in(\mathcal S'_0)^N$.

\begin{definition}\label{def:tl}
Let $0<p<\infty$, $0<q\leq\infty$, $\alpha\in\R$ and
$W\in\mathcal A_p$. The homogeneous matrix-weighted
Triebel--Lizorkin space $\dot F_p^{\alpha,q}(W)$ consists of
all $\vec f\in(\mathcal S'_0)^N$ such that
\begin{equation}\label{eq:tl}
 \|\vec f\|_{\dot F_p^{\alpha,q}(W)}
 :=\left\|\left(\sum_{j\in\Z}2^{j\alpha q}
 |W^{1/p}(\phi_j*\vec f)|^q\right)^{1/q}\right\|_{L^p}<\infty ,
\end{equation}
where the $\ell^q$ quasi-norm is replaced by the supremum if
$q=\infty$.
\end{definition}

Set $B_0=\{x:|x|\leq2\}$ and
$B_l=\{x:2^l<|x|\leq2^{l+1}\}$ for $l\geq1$.
\begin{definition}\label{def:herz}
For $0<u,t\leq\infty$ and $s\in\mathbb R$, the Herz space $K_u^{s,t}$
consists of measurable functions $h:\mathbb R^n\to\mathbb C$ such that
\begin{equation*}
 \|h\|_{K_u^{s,t}}
 :=\left\|\left\{2^{ls}\|h\|_{L^u(B_l)}\right\}_{l\geq0}\right\|_{\ell^t}<\infty.
\end{equation*}
Fix $\varphi\in C_c^\infty(\mathbb R^n\setminus\{0\})$ such that
$\varphi=1$ in a neighborhood of $\{1/2\leq|\xi|\leq2\}$ and
$\supp\varphi\subset\{1/4\leq|\xi|\leq4\}$. For a function
$m\in L^\infty(\mathbb R^n)$, put
\begin{equation}\label{eq:multiplier-herz}
 \mathcal K_u^{s,t}[m]
 :=\sup_{j\in\mathbb Z}\left\|(m(2^j\cdot)\varphi)^\vee\right\|_{K_u^{s,t}}.
\end{equation}
\end{definition}

\begin{lemma}[{\cite[Proposition~1.1.1]{LYH08}}]\label{lem:herz-embeddings}
Let $s,s_1,s_2\in\R$ and $0<u,u_1,u_2,t,t_1,t_2\leq\infty$.
\par\smallskip
\noindent$\mathrm{(i)}$ If $t_1\leq t_2$, then
$K_u^{s,t_1}\hookrightarrow K_u^{s,t_2}$.

\par\smallskip
\noindent$\mathrm{(ii)}$ If $s_1>s_2$, then
$K_u^{s_1,t_1}\hookrightarrow K_u^{s_2,t_2}$.

\par\smallskip
\noindent$\mathrm{(iii)}$ If $u_2\leq u_1$, then
$K_{u_1}^{s,t}\hookrightarrow K_{u_2}^{s-n(1/u_2-1/u_1),t}$.
\end{lemma}

For $m\in L^\infty(\rn)$ and $\vec f=(f_1,\ldots,f_N)\in(\mathcal S_0)^N$,
define the Fourier multiplier $T_m$ componentwise by
\[
 T_m\vec f:=\big((m\widehat f_1)^\vee,\ldots,(m\widehat f_N)^\vee\big).
\]
For $j\in\mathbb Z$, let
\[
 k_j:=(m(2^j\cdot)\varphi)^\vee,\qquad
 K_j:=(m\varphi(2^{-j}\cdot))^\vee=2^{jn}k_j(2^j\cdot).
\]
Since $\varphi(2^{-j}\cdot)=1$ on $\supp\widehat\phi_j$, we have
\[
 \phi_j*T_m\vec f=T_m(\phi_j*\vec f)=K_j*\phi_j*\vec f.
\]
\begin{table}[H]
\centering
\textbf{Notation}\par\smallskip
\small
\renewcommand{\arraystretch}{1.10}
\begin{tabular}{@{}p{.28\linewidth}@{\quad}p{.67\linewidth}@{}}
\hline
\multicolumn{2}{@{}l}{\textit{Dimensions and indices}}\\
$n,\ N$ & Dimensions of the domain $\rn$ and the range $\mathbb C^N$\\
$p,\ q,\ \alpha$ & Integrability, summability and smoothness indices\\
$u,\ s,\ t$ & Local integrability, decay and summability indices in the Herz condition\\
$s_{\rm crit},\ t_{\max}$ & Critical decay in \eqref{eq:critical} and maximal admissible $t$ at that decay (Table~\ref{tab:matrix-herz})\\
$a_+,\ r'$ & $\max\{a,0\}$ and $r/(r-1)$ for $1<r<\infty$\\
\hline
\multicolumn{2}{@{}l}{\textit{Cubes and sparse families}}\\
$c_Q,\ \ell(Q),\ \lambda Q$ & Center, side length and concentric dilate of $Q$\\
$\D,\ \D_j,\ Q_j(x)$ & Dyadic grid, cubes of side $2^{-j}$ and the cube in $\D_j$ containing $x$\\
$\D^{\,0},\ Q_{j,\nu}$ & Standard dyadic grid and its cube $2^{-j}([0,1)^n+\nu)$\\
$k(Q),\ {\rm ch}(Q),\ Q^{(l)}$ & Generation, dyadic children and $l$th dyadic ancestor of $Q$\\
$\mathcal S,\ \mathcal C(T)$ & Sparse family and its maximal members strictly contained in $T$\\
$\mathcal C^k(R),\ N_R(x)$ & $k$th generation below $R$ in $\mathcal S$ and number of strict descendants of $R$ containing $x$\\
\hline
\multicolumn{2}{@{}l}{\textit{Maximal operators}}\\
$\mathcal M$ & Uncentered Hardy--Littlewood maximal operator (Lemma~\ref{lem:hl-norm})\\
$\mathcal M^{\D}$ & Dyadic maximal operator associated with $\D$ (Lemma~\ref{lem:hl-norm})\\
$\mathcal M_\nu$ & Shifted dyadic maximal operator (Lemma~\ref{lem:tl-shift-max})\\
$\mathcal M_W$ & Matrix-weighted maximal operator (proof of Proposition~\ref{th:quant-uniform})\\
\hline
\multicolumn{2}{@{}l}{\textit{Matrix weights and reducing operators}}\\
$W,\ [W]_{\mathcal A_p}$ & Matrix weight and its characteristic (Definition~\ref{def:ap})\\
$A$ & Upper bound for $[W]_{\mathcal A_p}$ in the definition of $\Phi_{p,q,u}^{s,t}(A)$\\
$\widetilde W$ & Dual weight $W^{-1/(p-1)}$ for $1<p<\infty$\\
$w_{\vec v}(x),\ w_{\vec v}(E)$ & $|W^{1/p}(x)\vec v|^p$ and $\int_E w_{\vec v}(x)\dd x$\\
$V$ & A constant matrix in the local convolution estimates\\
$V_Q,\ \widetilde V_Q$ & Reducing operators on $Q$ for $W$ and $\widetilde W$, respectively\\
$L^p(W;\ell^q)$ & Mixed norm with the $\ell^q$ quasi-norm taken after applying $W^{1/p}$ to each vector\\
$\dot F_p^{\alpha,q}(W),\ \dot B_p^{\alpha,q}(W)$ & Triebel--Lizorkin and Besov spaces with matrix weight $W$\\
\hline
\multicolumn{2}{@{}l}{\textit{Fourier multipliers and sampling}}\\
$\widehat f,\ f^\vee,\ \mathcal F_y$ & Fourier transform, inverse Fourier transform and Fourier transform in $y$\\
$\phi_j,\ \varphi$ & Littlewood--Paley kernel in \eqref{eq:resolution} and frequency cutoff in \eqref{eq:multiplier-herz}\\
$T_m,\ K_j$ & Fourier multiplier with symbol $m$ and kernel $(m\varphi(2^{-j}\cdot))^\vee$ at scale $j$\\
$k_j,\ \vec g_j$ & Rescaled kernel $(m(2^j\cdot)\varphi)^\vee$ and localized function $2^{j\alpha}\phi_j*\vec f$ in the multiplier estimates\\
$B_l,\ \Lambda_l$ & Spatial regions in Definition~\ref{def:herz} and lattice annuli in \eqref{eq:lattice-annuli}\\
$K_u^{s,t},\ \mathcal K_u^{s,t}[m]$ & Herz space and $\sup_{j\in\Z}\|k_j\|_{K_u^{s,t}}$\\
$a_{j\nu},\ H_{jl}$ & $\sup_{x\in[-1,1]^n-\nu}|k_j(x)|$ and $2^{ls}\|\{a_{j\nu}\}_{\nu\in\Lambda_l}\|_{\ell^u}$\\
$\mathcal G_j(z),\ \mathbb E_j$ & Shifted lattice $z+2^{-j-M}\Z^n$ and average in $z$ over $[0,2^{-j-M})^n$\\
$\eta_{j,M}(x)$ & $2^{jn}(1+2^j|x|)^{-M}$ for $j\in\Z$ and $M>n$\\
\hline
\end{tabular}
\end{table}

In Subsection~\ref{subsec:frequency-localization}, we use
Littlewood--Paley reconstruction to define $T_m$ on
$\dot F_p^{\alpha,q}(W)$ under the hypotheses of the following theorem.

\subsection{Boundedness of Fourier multipliers}
For $0<p<\infty$ and $0<q,u\leq\infty$, put
\begin{equation}\label{eq:critical}
 s_{\rm crit}:=\max\left\{\frac{n}{\min\{1,p\}},\frac nq-\frac nu\right\}.
\end{equation}

\begin{theorem}\label{th:full}
Let $0<p<\infty$, $0<q,u,t\leq\infty$, $\alpha,s\in\R$,
$W\in\mathcal A_p$ and $m\in L^\infty(\rn)$. Suppose that
$\mathcal K_u^{s,t}[m]<\infty$. Then for every
$\vec f\in\dot F_p^{\alpha,q}(W)$,
\begin{equation}\label{eq:main}
 \|T_m\vec f\|_{\dot F_p^{\alpha,q}(W)}
 \leq C_W\mathcal K_u^{s,t}[m]\|\vec f\|_{\dot F_p^{\alpha,q}(W)}
\end{equation}
under any of the following assumptions.
\par\smallskip
\noindent$\mathrm{(i)}$ $s>s_{\rm crit}$.
\par\smallskip
\noindent$\mathrm{(ii)}$ $0<u<\infty$, $s=n/\min\{1,p\}$ and $1/q<1/\min\{1,p\}+1/u$.
\par\smallskip
\noindent$\mathrm{(iii)}$ $q<\min\{1,p\}$, $1/q\geq1/\min\{1,p\}+1/u$,
$s=n/q-n/u$ and $0<t\leq q$.
\par\smallskip
\noindent$\mathrm{(iv)}$ $u=\infty$, $q\geq \min\{1,p\}$, $s=n/\min\{1,p\}$ and
$0<t\leq \min\{1,p\}$, except when $p=1<q$.
\end{theorem}

\subsection{Sharp Herz conditions}
For a fixed weight, the estimates may hold under weaker conditions.
Here we require boundedness for every $W\in\mathcal A_p$.

\begin{theorem}\label{th:necessity}
Let $p,q,u,t,\alpha,s$ be as in Theorem~\ref{th:full}.
If none of the conditions $\mathrm{(i)}$--$\mathrm{(iv)}$ in
Theorem~\ref{th:full} holds, there exist
$W=wI_N\in\mathcal A_p$ and $m\in L^\infty(\rn)$ such that
\[
 \mathcal K_u^{s,t}[m]<\infty,\qquad
 T_m\text{ is unbounded on }\dot F_p^{\alpha,q}(W).
\]
\end{theorem}

Together, Theorems~\ref{th:full} and~\ref{th:necessity} characterize
the Herz conditions for boundedness over the whole class $\mathcal A_p$.
Table~\ref{tab:matrix-herz} gives the admissible $t$ at $s=s_{\rm crit}$.
\begin{table}[H]
\centering\small
\caption{Critical decay and maximal summability over the full matrix $\mathcal A_p$ class.}
\label{tab:matrix-herz}
\renewcommand{\arraystretch}{1.55}
\begin{tabular*}{.96\linewidth}{@{\extracolsep{\fill}}ccccc@{}}
\hline
$p$ & $q$ & $u$ & $s_{\rm crit}$ & $t_{\max}$ \\
\hline
$(0,\infty)$ & $q\ge\min\{1,p\}$, except $p=1<q$ & $\infty$ & $\frac{n}{\min\{1,p\}}$ & $\min\{1,p\}$ \\
$1$ & $(1,\infty]$ & $\infty$ & $n$ & unbounded for all $t$ \\
$(0,\infty)$ & $0<q<\min\{1,p\}$ & $\infty$ & $n/q$ & $q$ \\
\hline
$(0,1]$ & $\frac1q<\frac1p+\frac1u$ & $(0,\infty)$ & $n/p$ & $\infty$ \\
$(0,1]$ & $\frac1q\ge\frac1p+\frac1u$ & $(0,\infty)$ & $n/q-n/u$ & $q$ \\
\hline
$(1,\infty)$ & $\frac1q<1+\frac1u$ & $(0,\infty)$ & $n$ & $\infty$ \\
$(1,\infty)$ & $\frac1q\ge1+\frac1u$ & $(0,\infty)$ & $n/q-n/u$ & $q$ \\
\hline
\end{tabular*}
\end{table}
\subsection{Sharp dependence on the weight characteristic}
\label{subsec:quantitative}
Fix the resolution in \eqref{eq:resolution} and the cutoff
$\varphi$ in \eqref{eq:multiplier-herz}. Fix $\alpha\in\R$ and $N\in\mathbb N$.
For $A\geq2$, define
\begin{equation}\label{eq:char}
 \Phi_{p,q,u}^{s,t}(A):=
 \sup_{\substack{W\in\mathcal A_p\\{}[W]_{\mathcal A_p}\leq A}}
 \ \sup_{\substack{m\in L^\infty(\rn)\\ \mathcal K_u^{s,t}[m]\leq1}}
 \|T_m\|_{\dot F_p^{\alpha,q}(W)\to\dot F_p^{\alpha,q}(W)} .
\end{equation}
On the diagonal $q=p$, \eqref{eq:tl} gives
$\dot F_p^{\alpha,p}(W)=\dot B_p^{\alpha,p}(W)$ with equal
quasi-norms. We refer to \cite[Theorems~2.14 and~2.15]{BGX} for
this case.

\begin{theorem}\label{th:weight}
Let $0<p<\infty$, $0<q,u\leq\infty$, $q\ne p$, $\alpha\in\R$
and $N\in\mathbb N$. Let $(s,t)=(s_{\rm crit},t_{\max})$ be as in
Table~\ref{tab:matrix-herz}, excluding the case $p=1<q$ with $u=\infty$. Then
\begin{equation}\label{eq:optimal-power}
 c A^\theta\leq\Phi_{p,q,u}^{s,t}(A)\leq C A^\theta
 \qquad\text{for all sufficiently large } A,
\end{equation}
where $c,C>0$ are independent of $A$.
\par\smallskip
\noindent$\mathrm{(i)}$ If $u=\infty$, then
\[
 \theta=
 \begin{cases}
  1/\min\{p,q\},&0<p\leq1,\\
  \max\{1/q,(1-1/q)/(p-1)\},&1<p<\infty.
 \end{cases}
\]
\par\smallskip
\noindent$\mathrm{(ii)}$ If $0<u<\infty$ and $q>p$, then
$\theta=2/p$. If $0<q<p$ and $1/q\geq1/\min\{1,p\}+1/u$, then $\theta=1/q$.
In the remaining case $0<q<p$ and $1/q<1/\min\{1,p\}+1/u$, we have
\[
 \theta=
 \begin{cases}
 1/p+1/q,&0<p\leq1,\\
 2/p+(1/q-1)_+,&1<p\leq2,\\
 1/q+(1-1/q)_+/(p-1),&2<p<\infty .
 \end{cases}
\]
\end{theorem}

The two tables below give the critical Herz indices together with
the optimal bounds in \eqref{eq:optimal-power}. The last column
refers to the upper estimate or the exceptional case of unboundedness.
Section~\ref{sec:lower} gives the matching lower estimates.
\begin{table}[H]
\centering\small
\caption{Sharp characteristic bounds for $u=\infty$.}
\label{tab:weight-powers}
\renewcommand{\arraystretch}{1.24}
\begin{tabular*}{.96\linewidth}{@{\extracolsep{\fill}}cccccl@{}}
\hline
$p$ & $q$ & $s_{\rm crit}$ & $t_{\max}$ & Optimal bound & Proof\\
\hline
$(0,1)$ & $(p,\infty]$ & $n/p$ & $p$ & $[W]_{\mathcal A_p}^{1/p}$ & Prop.~\ref{prop:small-sup}\\
$1$ & $(1,\infty]$ & $n$ & --- & unbounded & Thm.~\ref{th:necessity}\\
$(0,1]$ & $(0,p)$ & $n/q$ & $q$ & $[W]_{\mathcal A_p}^{1/q}$ & Prop.~\ref{prop:mass-small-u}\\
\hline
$(1,\infty)$ & $[1,p)$ & $n$ & $1$ & $[W]_{\mathcal A_p}^{1/q}$ & Prop.~\ref{th:quant-uniform}\\
$(1,\infty)$ & $(p,\infty]$ & $n$ & $1$ & $[W]_{\mathcal A_p}^{\frac{1-1/q}{p-1}}$ & Prop.~\ref{th:quant-uniform}\\
$(1,\infty)$ & $(0,1)$ & $n/q$ & $q$ & $[W]_{\mathcal A_p}^{1/q}$ & Cor.~\ref{cor:small-q-extrap}\\
\hline
\end{tabular*}
\end{table}
\begin{table}[H]
\centering\small
\caption{Characteristic bounds for $0<u<\infty$.}
\label{tab:weight-powers-finite}
\renewcommand{\arraystretch}{1.35}
\setlength{\tabcolsep}{2pt}
\begin{tabular*}{\linewidth}{@{\extracolsep{\fill}}cccccll@{}}
\hline
$p$ & $q$ & $u$ & $s_{\rm crit}$ & $t_{\max}$ & Optimal bound & Proof\\
\hline
$(0,1]$ & $(p,\infty]$ & $(0,\infty)$ & $n/p$ & $\infty$ & $[W]_{\mathcal A_p}^{2/p}$ & Prop.~\ref{prop:small-sup}\\
$(0,1]$ & $(0,p)$ & $(0,\frac{pq}{p-q})$ & $n/p$ & $\infty$ &
$[W]_{\mathcal A_p}^{1/p+1/q}$ & Prop.~\ref{prop:mass-small-u}\\
$(0,1]$ & $(0,p)$ & $[\frac{pq}{p-q},\infty)$ & $n/q-n/u$ & $q$ &
$[W]_{\mathcal A_p}^{1/q}$ & Prop.~\ref{prop:mass-small-u}\\
\hline
$(1,2]$ & $[1,p)$ & $(0,\infty)$ & $n$ & $\infty$ & $[W]_{\mathcal A_p}^{2/p}$ & Cor.~\ref{cor:off-diagonal-infima}\\
$(2,\infty)$ & $[1,p)$ & $(0,\infty)$ & $n$ & $\infty$ &
$[W]_{\mathcal A_p}^{1/q+(1-1/q)/(p-1)}$ & Cor.~\ref{cor:off-diagonal-infima}\\
$(1,\infty)$ & $(p,\infty]$ & $(0,\infty)$ & $n$ & $\infty$ & $[W]_{\mathcal A_p}^{2/p}$ & Prop.~\ref{prop:infty-band}\\
\hline
$(1,2]$ & $(0,1)$ & $(0,\frac{q}{1-q})$ & $n$ & $\infty$ &
$[W]_{\mathcal A_p}^{1/q+2/p-1}$ & Prop.~\ref{prop:count}\\
$(2,\infty)$ & $(0,1)$ & $(0,\frac{q}{1-q})$ & $n$ & $\infty$ &
$[W]_{\mathcal A_p}^{1/q}$ & Cor.~\ref{cor:off-diagonal-infima}\\
$(1,\infty)$ & $(0,1)$ & $[\frac{q}{1-q},\infty)$ & $n/q-n/u$ & $q$ &
$[W]_{\mathcal A_p}^{1/q}$ & Cor.~\ref{cor:small-q-extrap}\\
\hline
\end{tabular*}
\end{table}

We prove the necessity of the Herz conditions in
Section~\ref{sec:tools} and their sufficiency in
Sections~\ref{sec:small}--\ref{sec:count}. The proof of
Theorem~\ref{th:full} also yields the upper bounds in
Theorem~\ref{th:weight}. The examples in Section~\ref{sec:lower}
show that the powers of $[W]_{\mathcal A_p}$ are optimal.

\subsection{Examples of Fourier multipliers}\label{subsec:examples}
\begin{example}\label{ex:mikhlin}
Let $0<u,t\le\infty$, $s\in\R$ and $M\in\mathbb N$ with $M>s+n/u$.
Suppose that $m\in C^M(\rn\setminus\{0\})$ satisfies
\[
 \sup_{\xi\ne0}|\xi|^{|\beta|}|\partial^\beta m(\xi)|<\infty,
 \qquad |\beta|\le M.
\]
Integration by parts gives $|k_j(x)|\lesssim(1+|x|)^{-M}$ uniformly in $j$.
Hence
\[
 \mathcal K_u^{s,t}[m]\lesssim
 \big\|\{2^{-l(M-s-n/u)}\}_{l\ge0}\big\|_{\ell^t}<\infty.
\]
In particular, the Riesz transforms and the imaginary powers
$(-\Delta)^{i\gamma}$, $\gamma\in\R$, are bounded on
$\dot F_p^{\alpha,q}(W)$ for all $p,q,\alpha,W$ in Theorem~\ref{th:full}.
\end{example}

\begin{example}\label{ex:translates}
Let $s>0$, $0<u,t\le\infty$ and choose a nonzero, nonnegative
$\zeta\in C_c^\infty(\{\xi:3/4<|\xi|<5/4\})$.
For $L\in\mathbb N$, $L\ge4$, and a bounded scalar sequence
$c=(c_k)_{k\ge1}$, put
\[
 d_k:=\tfrac32\,2^{Lk},\qquad
 m(\xi):=\zeta(\xi)\sum_{k\ge1}c_k d_k^{-s}e^{-2\pi i d_k\xi_1}.
\]
The series converges uniformly. For $L$ sufficiently large depending
only on $s$ and $\zeta$, we have, uniformly in $c$ and $L$,
\begin{equation}\label{eq:example-translates}
 \mathcal K_u^{s,t}[m]\asymp\|c\|_{\ell^t}.
\end{equation}
Indeed, $k_j=0$ for $|j|>2$. For $|j|\le2$ and $e_1=(1,0,\ldots,0)\in\rn$,
\[
 k_j(x)=\sum_{k\ge1}c_kd_k^{-s}
 (\zeta(2^j\cdot)\varphi)^\vee(x-2^jd_ke_1).
\]
For $x\in B_l$ and $Lk+j\ne l$, we have
$|x-2^jd_ke_1|\gtrsim 2^l+2^{Lk}$. Hence, for every $M>0$,
\begin{equation}\label{eq:translate-remainder}
 \sum_{\substack{k\ge1\\Lk+j\ne l}}|c_k|d_k^{-s}
 |(\zeta(2^j\cdot)\varphi)^\vee(x-2^jd_ke_1)|
 \lesssim_M 2^{-lM}\|c\|_{\ell^\infty}\sum_{k\ge1}2^{-Lks}
 \lesssim_M 2^{-lM}\|c\|_{\ell^\infty}.
\end{equation}
Since at most one $k$ satisfies $Lk+j=l$, taking $M>s+n/u+1$ gives
\[
 2^{ls}\|k_j\|_{L^u(B_l)}
 \lesssim\sum_{k:\,Lk+j=l}|c_k|+2^{-l}\|c\|_{\ell^\infty},
 \qquad \mathcal K_u^{s,t}[m]\lesssim\|c\|_{\ell^t}.
\]

Conversely, $\zeta\varphi=\zeta$ and $\zeta^\vee(0)>0$.
Choose $0<\delta<1$ such that $|\zeta^\vee|\ge\zeta^\vee(0)/2$
on $B(0,\delta)$. By \eqref{eq:translate-remainder} with $j=0$,
$l=Lk$ and $M=s+1$, for $x\in B(d_ke_1,\delta)\subset B_{Lk}$,
\[
 \tfrac12\zeta^\vee(0)d_k^{-s}|c_k|
 \le |k_0(x)|+C2^{-Lk(s+1)}\|c\|_{\ell^\infty}.
\]
Taking the infimum over $B(d_ke_1,\delta)$ yields
\begin{equation}\label{eq:translate-coefficient}
 |c_k|\le C_u2^{Lks}\|k_0\|_{L^u(B_{Lk})}+C2^{-Lk}\|c\|_{\ell^\infty}.
\end{equation}
Choose $L$ so that $C2^{-L}\le1/2$, independently of $u,t$. Then
\[
 \tfrac12\|c\|_{\ell^\infty}\le C_u\mathcal K_u^{s,\infty}[m]
 \le C_u\mathcal K_u^{s,t}[m].
\]
Taking the $\ell^t$ quasi-norm in \eqref{eq:translate-coefficient}, we obtain
\[
 \|c\|_{\ell^t}\lesssim \mathcal K_u^{s,t}[m]
 +\|\{2^{-Lk}\}_{k\ge1}\|_{\ell^t}\|c\|_{\ell^\infty}
 \lesssim\mathcal K_u^{s,t}[m].
\]

For $s=n$ and $c_k=1$, we obtain
\[
 \mathcal K_u^{n,\infty}[m]<\infty\quad(0<u<\infty),\qquad
 \mathcal K_\infty^{n,1}[m]=\infty.
\]
Nevertheless, Theorem~\ref{th:full}~\textup{(ii)} applies for every
$1<p<\infty$ and $1\le q\le\infty$. For $0<q<1$ and $u=q/(1-q)$,
the critical condition $\mathcal K_u^{n,q}[m]<\infty$ for this family
is equivalent to $c\in\ell^q$.
\end{example}

\section{Auxiliary estimates and necessity}\label{sec:tools}
\subsection{Reducing operators and reverse H\"older inequalities}
\begin{definition}\label{def:reducing}
Let $0<p<\infty$, $W\in\mathcal A_p$ and $Q\subset\mathbb R^n$ be a cube.
A positive definite Hermitian matrix $V_Q\in\mathbb C^{N\times N}$ is
called a reducing operator of order $p$ for $W$ on $Q$ if
\begin{equation}\label{eq:reducing-property}
 |V_Q\vec e|\asymp\left(\avint_Q|W^{1/p}(x)\vec e|^p\dd x\right)^{1/p}
 ,\qquad \vec e\in\mathbb C^N,
\end{equation}
where the equivalence constants depend only on $p,N$.
\end{definition}
Such operators exist for every cube $Q$. See \cite[p.~1237]{FR04} for
$0<p\leq1$ and \cite[Proposition~1.2]{Goldberg03} for $p>1$.

The following characterizations are given in
\cite[Lemmas~2.14 and~2.18\textup{(i)}]{BHYY1}.
\begin{lemma}\label{lem:reducing-characteristic}
Let $0<p<\infty$, $W\in\mathcal A_p$, and let $\{V_Q\}_Q$ be
reducing operators of order $p$ for $W$ as in
Definition~\ref{def:reducing}. If $0<p\leq1$, then
\[
 [W]_{\mathcal A_p}^{1/p}\asymp
 \sup_Q\esssup_{x\in Q}\|V_QW^{-1/p}(x)\|.
\]
If $p>1$, let $\widetilde W:=W^{-1/(p-1)}$ and let
$\widetilde V_Q$ be a reducing operator of order $p'=p/(p-1)$ for
$\widetilde W$ on $Q$. Then
\[
 [W]_{\mathcal A_p}^{1/p}\asymp
 \sup_Q\|V_Q\widetilde V_Q\|.
\]
The suprema are taken over all cubes, and the equivalence constants depend
only on $N,p$.
\end{lemma}
In particular, if $1<p<\infty$, by the definition of the reducing
operator $\widetilde V_Q$, we have
\begin{equation}\label{eq:dual-average}
 \left(\fint_Q\|V_QW^{-1/p}(y)\|^{p'}\dd y\right)^{1/p'}
 \asymp\|\widetilde V_Q V_Q\|\lesssim [W]_{\mathcal A_p}^{1/p}.
\end{equation}
Let $\rho:=1+c_{n,p}/[W]_{\mathcal A_p}$,
where $c_{n,p}>0$ is sufficiently small. By the sharp reverse
H\"older inequality \cite[Theorem~2.3]{HPR12}, for every cube $Q$
and measurable set $E\subset Q$,
\begin{equation}\label{eq:direction}
 \left(\fint_Q w_v^\rho\right)^{1/\rho}\lesssim\fint_Q w_v,
 \qquad \frac{w_v(E)}{w_v(Q)}
 \lesssim\left(\frac{|E|}{|Q|}\right)^{1/\rho'} .
\end{equation}
Here we use $[w_v]_{A_\infty}\lesssim_{n,p}[w_v]_{A_{\max\{1,p\}}}$
and the following consequence of Definition~\ref{def:ap}, uniform in $v\ne0$,
\begin{equation}\label{eq:direction-class}
 [w_v]_{A_{\max\{1,p\}}}\leq [W]_{\mathcal A_p}.
\end{equation}
For the scalar weight classes of $w_v$, see
\cite[Lemma~2.1]{FR04} for $0<p\leq1$ and
\cite[Corollary~2.2]{Goldberg03} for $1<p<\infty$.
See also \cite[Remark~2.3]{Nielsen}.

\begin{lemma}\label{lem:directional-mass}
Let $0<p<\infty$ and $W\in\mathcal A_p$.

\noindent$\mathrm{(i)}$ If $0<p\le1$, then for every cube $Q$, every
measurable set $E\subseteq Q$ and every $\vec v\ne0$,
\begin{equation}\label{eq:direction-lower}
 w_{\vec v}(E)\ge\frac{|E|}{[W]_{\mathcal A_p}|Q|}w_{\vec v}(Q).
\end{equation}

\noindent$\mathrm{(ii)}$ If $0<p\le1$, then for $R\in\D$ and $l\in\mathbb N_0$,
\begin{equation}\label{eq:small-ancestor}
 \sup_{\vec v\ne0}\frac{w_{\vec v}(R)}{w_{\vec v}(R^{(l)})}
 \le\left(1-\frac1{2[W]_{\mathcal A_p}}\right)^l\le 2^{-cl/[W]_{\mathcal A_p}},
\end{equation}
where $R^{(l)}$ denotes the $l$th dyadic ancestor of $R$.

\noindent$\mathrm{(iii)}$ For every cube $Q$ and every family of
pairwise disjoint subcubes $R_i\subseteq Q$,
\begin{equation}\label{eq:mass-pack-tl}
 \sum_i\sup_{\vec v\ne0}\frac{w_{\vec v}(R_i)}{w_{\vec v}(Q)}\le C_0,
\end{equation}
where $C_0$ depends only on $N$ and $p$.
\end{lemma}
\begin{proof}
$\mathrm{(i)}$ By \eqref{eq:direction-class} and the scalar $A_1$ condition,
\[
 w_{\vec v}(E)\ge |E|\mathop{\rm ess\,inf}_{x\in Q}w_{\vec v}(x)
 \ge\frac{|E|}{[W]_{\mathcal A_p}|Q|}w_{\vec v}(Q).
\]

\noindent$\mathrm{(ii)}$ For a dyadic child $B$ of $T$, \eqref{eq:direction-lower} gives
\[
 w_{\vec v}(B)=w_{\vec v}(T)-w_{\vec v}(T\setminus B)
 \le\left(1-\frac{1-2^{-n}}{[W]_{\mathcal A_p}}\right)w_{\vec v}(T).
\]
Iterating over the $l$ successive parents of $R$ gives \eqref{eq:small-ancestor}.

\noindent$\mathrm{(iii)}$ By \eqref{eq:reducing-property},
\[
 \frac{w_{\vec v}(R_i)}{w_{\vec v}(Q)}
 \lesssim\frac{\int_{R_i}|W^{1/p}(x)V_Q^{-1}V_Q\vec v|^p\dd x}{|Q||V_Q\vec v|^p}
 \le\frac1{|Q|}\int_{R_i}\|W^{1/p}(x)V_Q^{-1}\|^p\dd x.
\]
By disjointness and \eqref{eq:reducing-property},
\[
 \sum_i\sup_{\vec v\ne0}\frac{w_{\vec v}(R_i)}{w_{\vec v}(Q)}
 \lesssim\fint_Q\|W^{1/p}(x)V_Q^{-1}\|^p\dd x
 \lesssim\sum_{k=1}^N\fint_Q|W^{1/p}(x)V_Q^{-1}\vec e_k|^p\dd x
 \lesssim1.\qedhere
\]
\end{proof}

\subsection{Reduction to finitely many frequency scales}\label{subsec:frequency-localization}
\begin{lemma}\label{lem:finite-window}
Let $p,q,u,s,t,\alpha,W$ and $m$ satisfy the hypotheses of
Theorem~\ref{th:full}. Suppose that for every finite interval
$I\subset\Z$ and every $\vec f\in(\mathcal S(\rn))^N$ with compact
Fourier support away from the origin,
\begin{equation}\label{eq:finite-window}
 \|\{K_j*\vec g_j\}_{j\in I}\|_{L^p(W;\ell^q)}
 \le C\mathcal K_u^{s,t}[m]\|\{\vec g_j\}_{j\in I}\|_{L^p(W;\ell^q)},
\end{equation}
where $\vec g_j=2^{j\alpha}\phi_j*\vec f$ and $C$ is independent of
$I$ and $\vec f$. Then \eqref{eq:main} holds for every
$\vec f\in\dot F_p^{\alpha,q}(W)$ with $C_W=C$.
\end{lemma}
\begin{proof}
Let $\vec f\in\dot F_p^{\alpha,q}(W)$. Since
\[
 \|\vec f\|_{\dot B_p^{\alpha,\infty}(W)}
 =\sup_{j\in\Z}\|\vec g_j\|_{L^p(W)}
 \leq\|\vec f\|_{\dot F_p^{\alpha,q}(W)},
\]
the reconstruction in \cite[Subsection~3.2]{BGX} applies by
\cite[Corollary~2.12~(i) and~(ii)]{BGX} and gives
\[
 2^{j\alpha}\phi_j*T_m\vec f=K_j*\vec g_j,\qquad j\in\Z.
\]

Fix $I$ and choose
$\chi\in\mathcal S$ with $\chi(0)=1$ and $\widehat\chi$ compactly
supported, and put
\[
 \vec h_I=\sum_{\operatorname{dist}(k,I)\le3}\phi_k*\vec f,\qquad
 \vec h_{I,\epsilon}=\chi(\epsilon\,\cdot)\vec h_I,\qquad
 \vec g_{j,\epsilon}=2^{j\alpha}\phi_j*\vec h_{I,\epsilon}.
\]
For $j\in I$, we have $\phi_j*\vec h_I=\phi_j*\vec f$. For fixed $I$,
the support of $\widehat{\vec h_{I,\epsilon}}$ is contained in a fixed
compact annulus for all sufficiently small $\epsilon>0$.
By the dominated convergence theorem
and \cite[Lemmas~3.9 and~3.11]{BGX},
\[
 \|\vec g_{j,\epsilon}-\vec g_j\|_{L^p(W)}
 +\|K_j*\vec g_{j,\epsilon}-K_j*\vec g_j\|_{L^p(W)}
 \xrightarrow{\epsilon\downarrow0}0,\qquad j\in I.
\]
Since $I$ is finite, letting $\epsilon\downarrow0$ in
\eqref{eq:finite-window} with $\vec h_{I,\epsilon}$ in place
of $\vec f$, we obtain \eqref{eq:finite-window} for $\vec f$.
Taking $I=\{-k,\ldots,k\}$ and letting $k\to\infty$,
we obtain \eqref{eq:main} by the monotone convergence theorem.
\end{proof}

\subsection{Necessity of the Herz conditions (Proof of Theorem~\ref{th:necessity})}
\noindent\textbf{Case 1.} Suppose that
\[
 s<n/\min\{1,p\}\qquad\text{or}\qquad
 u=\infty,\quad s=n/\min\{1,p\},\quad t>\min\{1,p\}.
\]
We argue by contradiction. By \cite[Corollary~2.12~(iii) and~(iv)]{BGX},
there exist $W=wI_N\in\mathcal A_p$ and $m\in L^\infty(\rn)$ such that
$\mathcal K_u^{s,t}[m]<\infty$ and $T_m$ is unbounded on
$\dot B_p^{\alpha,p}(W)$. Assume that $T_m$ is
bounded on $\dot F_p^{\alpha,q}(W)$.
For $\vec f\in(\mathcal S(\rn))^N$ with compact Fourier support away
from the origin and $j\in\Z$, put
\[
 \vec h_j=\sum_{|k-j|\le3}\phi_k*\vec f.
\]
Since $\phi_j*\vec h_j=\phi_j*\vec f$, we have
\[
 2^{j\alpha p}\|\phi_j*T_m\vec f\|_{L^p(W)}^p
 =2^{j\alpha p}\|\phi_j*T_m\vec h_j\|_{L^p(W)}^p
 \le \|T_m\vec h_j\|_{\dot F_p^{\alpha,q}(W)}^p
 \lesssim \|\vec h_j\|_{\dot F_p^{\alpha,q}(W)}^p.
\]
Since $\phi_l*\vec h_j=0$ for $|l-j|>5$ and
$\|\cdot\|_{\ell^q}\le 11^{(1/q-1/p)_+}\|\cdot\|_{\ell^p}$
on $\mathbb C^{11}$, \cite[Lemmas~3.9 and~3.11]{BGX} yield
\[
 \|\vec h_j\|_{\dot F_p^{\alpha,q}(W)}^p
 \lesssim \sum_{|l-j|\le5}2^{l\alpha p}\|\phi_l*\vec h_j\|_{L^p(W)}^p
 \lesssim \sum_{|k-j|\le3}2^{k\alpha p}\|\phi_k*\vec f\|_{L^p(W)}^p.
\]
Summing over $j\in\Z$, we obtain
\[
 \|T_m\vec f\|_{\dot B_p^{\alpha,p}(W)}^p
 \lesssim \sum_{j\in\Z}\sum_{|k-j|\le3}2^{k\alpha p}\|\phi_k*\vec f\|_{L^p(W)}^p
 =7\|\vec f\|_{\dot B_p^{\alpha,p}(W)}^p.
\]
Since $p<\infty$, this estimate extends by density to all of
$\dot B_p^{\alpha,p}(W)$, a contradiction.

\par\smallskip
\noindent\textbf{Case 2.} Suppose that $q<\min\{1,p\}$ and
$n/q-n/u\ge n/\min\{1,p\}$. Then $u>q=\min\{p,q\}$.
Taking $W=I_N$, we obtain a counterexample from
\cite[Theorem~3.3]{Park} whenever
\[
 s<n/q-n/u\qquad\text{or}\qquad s=n/q-n/u,\quad t>q.
\]

\par\smallskip
\noindent\textbf{Case 3.} Suppose that $p=1<q$, $u=\infty$ and $s=n$.
Taking $W=I_N$, we obtain a counterexample for every $t$ by
\cite[Theorem~3.4~(2)]{Park}.

In Cases 2 and 3, since the lifting operator $(-\Delta)^{\alpha/2}$ commutes with $T_m$,
the same necessary conditions hold for every $\alpha\in\mathbb R$.

\subsection{Randomization}
Let $(\Omega,\mathcal F,\mathbb P)$ be a probability space.
For a nonnegative random variable $X$ on $\Omega$ and $t\in\mathbb R$, we write
\[
 \mathbb P(X\le t):=\mathbb P(\{\omega\in\Omega:X(\omega)\le t\}),
 \qquad \mathbb E[X]:=\int_\Omega X(\omega)\,d\mathbb P(\omega).
\]
We denote by $\Gamma$ the gamma function. For background on extreme
value distributions, see \cite[Chapter~3]{Coles}.

\begin{lemma}\label{lem:frechet}
Let $0<p<q<\infty$ and let $I\subset\mathbb Z$ be finite and nonempty.
Let $\{Z_j\}_{j\in I}$ be independent standard $q$-Fr\'echet
random variables, that is,
\[
 \mathbb P(Z_j\leq t)=\exp(-t^{-q}),\qquad t>0,\quad j\in I.
\]
Then, for any nonnegative numbers $\{a_j\}_{j\in I}$,
\[
 \mathbb E\left[\left(\max_{j\in I}a_jZ_j\right)^p\right]
 =\Gamma(1-p/q)\left(\sum_{j\in I}a_j^q\right)^{p/q}.
\]
\end{lemma}
\begin{proof}
By homogeneity, we may assume that $\sum_{j\in I}a_j^q=1$.
By independence, for $t>0$,
\[
 \mathbb P\left(\max_{j\in I}a_jZ_j\le t\right)
 =\prod_{j:\,a_j>0}\exp(-a_j^qt^{-q})=\exp(-t^{-q}).
\]
Hence, by the substitution $v=t^{-q}$ and $p<q$,
\[
 \mathbb E\left[\left(\max_{j\in I}a_jZ_j\right)^p\right]
 =q\int_0^\infty t^{p-q-1}e^{-t^{-q}}\dd t
 =\int_0^\infty v^{-p/q}e^{-v}\dd v=\Gamma(1-p/q).\qedhere
\]
\end{proof}

\begin{lemma}\label{lem:random}
Let $0<p<q<\infty$, let $(X,\mu)$ be a $\sigma$-finite measure space and let
$I\subset\Z$ be finite and nonempty. Suppose that $\{F_j\}_{j\in I}$
and $\{G_j\}_{j\in I}$ are two sequences of nonnegative measurable
functions on $X$ such that
\[
 \left\|\max_{j\in I}a_jF_j\right\|_{L^p(\mu)}
 \le C\left\|\max_{j\in I}a_jG_j\right\|_{L^p(\mu)}
\]
for all $a_j\ge0$, $j\in I$. Then, with the same constant $C$,
\[
 \left\|\left(\sum_{j\in I}F_j^q\right)^{1/q}\right\|_{L^p(\mu)}
 \le C\left\|\left(\sum_{j\in I}G_j^q\right)^{1/q}\right\|_{L^p(\mu)}.
\]
\end{lemma}
\begin{proof}
Let $\{Z_j\}_{j\in I}$ be as in Lemma~\ref{lem:frechet}.
Taking $a_j=Z_j(\omega)$ and applying Lemma~\ref{lem:frechet}
and Tonelli's theorem, we obtain
\begin{align*}
 \Gamma(1-p/q)\int_X\left(\sum_{j\in I}F_j^q\right)^{p/q}\dd\mu
 &=\mathbb E\left[\int_X\max_{j\in I}(Z_jF_j)^p\dd\mu\right]\\
 &\le C^p\mathbb E\left[\int_X\max_{j\in I}(Z_jG_j)^p\dd\mu\right]\\
 &=C^p\Gamma(1-p/q)\int_X\left(\sum_{j\in I}G_j^q\right)^{p/q}\dd\mu.\qedhere
\end{align*}
\end{proof}

\subsection{Extrapolation}
We recall two facts from finite-dimensional convex analysis.
For a nonempty set $E\subset\mathbb C^N$, its \emph{polar} is defined by
\[
 E^\circ=\{\vec v\in\mathbb C^N:
 |\langle\vec v,\vec e\rangle|\le1\ \text{for every }\vec e\in E\}.
\]
We say that $E$ is \emph{balanced} if $\lambda E\subseteq E$ for every
$\lambda\in\mathbb C$ with $|\lambda|\le1$.
The \emph{bipolar theorem} (\cite[Theorem~V.28]{RS}) states that
$E^{\circ\circ}=(E^\circ)^\circ$
is the smallest closed, convex and balanced set containing $E$.
In particular, if $E$ is balanced, then
\[
 E^{\circ\circ}=\overline{\operatorname{conv}}E.
\]
Since $\mathbb C^N$ has real dimension $2N$, \emph{Carath\'eodory's theorem}
(\cite[Theorem~17.1]{Rockafellar})
asserts that every point of $\operatorname{conv}E$ is a convex combination
of at most $2N+1$ points of $E$.

\begin{definition}\label{def:convex-list}
Let $0<q\le1$ and let $I\subset\Z$ be finite and nonempty.
For $\vec z=(\vec z_j)_{j\in I}$ with $\vec z_j\in\mathbb C^N$ and $\vec e\in\mathbb C^N$, put
\[
 h_{\vec z}(\vec e)=\left(\sum_{j\in I}|\langle\vec z_j,\vec e\rangle|^q\right)^{1/q},
\]
\[
 K_{\vec z}=\{\vec v\in\mathbb C^N:|\langle \vec v,\vec e\rangle|\le h_{\vec z}(\vec e)
                     \text{ for all }\vec e\in\mathbb C^N\}.
\]
For a sequence $\vec f=(\vec f_j)_{j\in I}$ of measurable
$\mathbb C^N$-valued functions on $\rn$, define
\[
 K_{\vec f}(x):=K_{\vec f(x)},\qquad
 \vec f(x)=(\vec f_j(x))_{j\in I},\quad x\in\rn.
\]
\end{definition}

\begin{lemma}\label{lem:convex-list}
With the notation of Definition~\ref{def:convex-list}, the following statements hold.
\par\smallskip
\noindent$\mathrm{(i)}$ The set $K_{\vec z}$ is compact, balanced and convex.

\par\smallskip
\noindent$\mathrm{(ii)}$ For every
$M\in\mathbb C^{N\times N}$,
\begin{equation}\label{eq:convex-list}
 \sup_{\vec v\in K_{\vec z}}|M\vec v|\asymp_{N,q}
 \left(\sum_{j\in I}|M\vec z_j|^q\right)^{1/q},
\end{equation}
with constants independent of $I$, $\vec z$ and $M$.

\par\smallskip
\noindent$\mathrm{(iii)}$ The set-valued function $K_{\vec f}$ is measurable.
\end{lemma}
\begin{proof}
$\mathrm{(i)}$ The defining inequalities give a closed, balanced and convex set
containing zero. Taking $\vec e=\vec v/|\vec v|$ for $0\ne \vec v\in K_{\vec z}$ gives
$|\vec v|\le(\sum_{j\in I}|\vec z_j|^q)^{1/q}$, proving compactness.

\par\smallskip
\noindent$\mathrm{(ii)}$ Put $B_{\vec z}=\{\vec e\in\mathbb C^N:h_{\vec z}(\vec e)\le1\}$.
Since $h_{\vec z}(\lambda\vec e)=|\lambda|h_{\vec z}(\vec e)$, $B_{\vec z}$ is balanced.
Clearly $K_{\vec z}\subseteq B_{\vec z}^\circ$. Conversely, for $\vec v\in B_{\vec z}^\circ$
and $\epsilon>0$,
\[
 \frac{\vec e}{h_{\vec z}(\vec e)+\epsilon}\in B_{\vec z}
 \quad\Longrightarrow\quad
 |\langle\vec v,\vec e\rangle|\le h_{\vec z}(\vec e)+\epsilon .
\]
Letting $\epsilon\downarrow0$ gives $K_{\vec z}=B_{\vec z}^\circ$, even if
$h_{\vec z}$ vanishes on a nontrivial subspace. Thus
\[
 K_{\vec z}^\circ=B_{\vec z}^{\circ\circ}=\overline{\operatorname{conv}}B_{\vec z}.
\]
For $\vec e\in\operatorname{conv}B_{\vec z}$, Carath\'eodory's theorem gives
\[
 \vec e=\sum_{i=1}^{2N+1}\lambda_i\vec u_i,\qquad
 \vec u_i\in B_{\vec z},\quad \lambda_i\ge0,\quad \sum_{i=1}^{2N+1}\lambda_i=1.
\]
Since $0<q\le1$,
\[
 h_{\vec z}(\vec e)^q\le\sum_{i=1}^{2N+1}\lambda_i^q h_{\vec z}(\vec u_i)^q
 \le\sum_{i=1}^{2N+1}\lambda_i^q\le(2N+1)^{1-q}.
\]
By continuity of $h_{\vec z}$, with $C_{N,q}=(2N+1)^{1/q-1}$, we obtain
\[
 B_{\vec z}\subseteq K_{\vec z}^\circ\subseteq C_{N,q}B_{\vec z}.
\]
For every $\lambda>0$,
\[
 \sup_{\vec v\in K_{\vec z}}|\langle\vec v,\vec e\rangle|\le\lambda
 \quad\Longleftrightarrow\quad \vec e/\lambda\in K_{\vec z}^\circ
 \quad\Longrightarrow\quad
 h_{\vec z}(\vec e)\le C_{N,q}\lambda.
\]
Taking the infimum over such $\lambda$ and using the definition of $K_{\vec z}$, we obtain
\[
 C_{N,q}^{-1}h_{\vec z}(\vec e)\le
 \sup_{\vec v\in K_{\vec z}}|\langle\vec v,\vec e\rangle|\le h_{\vec z}(\vec e).
\]
Hence
\[
 \sup_{\vec v\in K_{\vec z}}|M\vec v|
 =\sup_{|\vec e|=1}\sup_{\vec v\in K_{\vec z}}|\langle\vec v,M^*\vec e\rangle|
 \asymp_{N,q}\sup_{|\vec e|=1}h_{\vec z}(M^*\vec e).
\]
Finally, for the standard basis $\{\vec e_i\}_{i=1}^N$,
\[
 \sup_{|\vec e|=1}h_{\vec z}(M^*\vec e)^q
 \le\sum_{j\in I}|M\vec z_j|^q
 \le\sum_{i=1}^N h_{\vec z}(M^*\vec e_i)^q
 \le N\sup_{|\vec e|=1}h_{\vec z}(M^*\vec e)^q.
\]
This proves \eqref{eq:convex-list}.

\par\smallskip
\noindent$\mathrm{(iii)}$ For a compact set $D\subset\mathbb C^N$, put
\[
 E_D=\{\vec z\in(\mathbb C^N)^I:K_{\vec z}\cap D\ne\varnothing\}.
\]
We claim that $E_D$ is closed. If $\vec z^{(k)}\in E_D$ and
$\vec z^{(k)}\to\vec z$, choose $\vec v_k\in K_{\vec z^{(k)}}\cap D$.
Passing to a subsequence, we may assume $\vec v_k\to\vec v\in D$.
For every $\vec e\in\mathbb C^N$,
\[
 |\langle\vec v,\vec e\rangle|
 =\lim_{k\to\infty}|\langle\vec v_k,\vec e\rangle|
 \le\lim_{k\to\infty}h_{\vec z^{(k)}}(\vec e)=h_{\vec z}(\vec e).
\]
Thus $\vec v\in K_{\vec z}\cap D$. For any open set $O\subset\mathbb C^N$,
write $O=\bigcup_{k=1}^\infty D_k$ with $D_k$ compact. Then
\[
 \{x:K_{\vec f}(x)\cap O\ne\varnothing\}
 =\bigcup_{k=1}^\infty\{x:\vec f(x)\in E_{D_k}\}
\]
is measurable.
\end{proof}

The following consequence of the matrix-weighted extrapolation
theorem of Bownik and Cruz-Uribe will be used at $p_0=1$ and $p_0=2$.

\begin{lemma}\label{lem:list-extrapolation}
Let $1\le p_0<\infty$, $0<q\le1$ and $\theta>0$.
Let $\mathcal F$ be a weight-independent family of pairs
$(\vec f,\vec g)$ of finite sequences of measurable $\mathbb C^N$-valued
functions, where
\[
 \vec f=(\vec f_j)_{j\in I},\qquad
 \vec g=(\vec g_j)_{j\in I}.
\]
Suppose that for every $V\in\mathcal A_{p_0}$ and every pair
with finite right-hand side,
\[
 \|\vec g\|_{L^{p_0}(V;\ell^q)}
 \le C_0[V]_{\mathcal A_{p_0}}^\theta\|\vec f\|_{L^{p_0}(V;\ell^q)}.
\]
Then for $1<p<\infty$ and $W\in\mathcal A_p$,
\[
 \|\vec g\|_{L^p(W;\ell^q)}
 \le C C_0[W]_{\mathcal A_p}^{\theta\max\{1,(p_0-1)/(p-1)\}}
       \|\vec f\|_{L^p(W;\ell^q)},
\]
where $C$ depends only on $n,N,p_0,p,q$ and $\theta$.
\end{lemma}
\begin{proof}
For $1\le r<\infty$
and $U\in\mathcal A_r$, Lemma~\ref{lem:convex-list} gives
\[
 \|K_{\vec f}\|_{L^r(U)}
 :=\left(\int_{\rn}\sup_{\vec v\in K_{\vec f}(x)}|U^{1/r}(x)\vec v|^r\dd x\right)^{1/r}
 \asymp_{N,q}\|\vec f\|_{L^r(U;\ell^q)}.
\]
If $\vec f=0$ a.e., take $V=I_N$ to obtain $\vec g=0$ a.e.
Otherwise, for $R\in(0,\infty)$, put
\[
 E_R=\{x:|x|\le R,\ \sup_{\vec v\in K_{\vec g}(x)}|\vec v|\le R\},\qquad
 K_{\vec g,R}=\mathbf1_{E_R}K_{\vec g} .
\]
The truncation is independent of the weight and
\[
 \|K_{\vec g,R}\|_{L^r(U)}^r\le R^r\int_{|x|\le R}\|U(x)\|\dd x<\infty.
\]
Since $K_{\vec g,R}\subseteq K_{\vec g}$, the hypothesis yields
\[
 \|K_{\vec g,R}\|_{L^{p_0}(V)}
 \lesssim_{N,q} C_0[V]_{\mathcal A_{p_0}}^\theta\|K_{\vec f}\|_{L^{p_0}(V)}.
\]
If $K_{\vec g,R}(x)=\{0\}$ for almost every $x$, the following estimate
is trivial. Otherwise, by \cite[Theorem~A]{KSG} applied to the pairs
$(K_{\vec g,R},K_{\vec f})$, we obtain
\[
 \|K_{\vec g,R}\|_{L^p(W)}
 \lesssim C_0[W]_{\mathcal A_p}^{\theta\max\{1,(p_0-1)/(p-1)\}}
 \|K_{\vec f}\|_{L^p(W)}.
\]
Since $K_{\vec g}(x)$ is compact for almost every $x$, we have
$E_R\uparrow\rn$ up to a null set as $R\to\infty$. Thus, by the
monotone convergence theorem,
\[
 \|K_{\vec g,R}\|_{L^p(W)}^p
 =\int_{E_R}\sup_{\vec v\in K_{\vec g}(x)}
 |W^{1/p}(x)\vec v|^p\dd x
 \longrightarrow \|K_{\vec g}\|_{L^p(W)}^p.
\]
Applying \eqref{eq:convex-list} to both sequences gives
\begin{align*}
 \|\vec g\|_{L^p(W;\ell^q)}
 &\lesssim_{N,q}\|K_{\vec g}\|_{L^p(W)}\\
 &\lesssim C_0[W]_{\mathcal A_p}^{\theta\max\{1,(p_0-1)/(p-1)\}}
 \|K_{\vec f}\|_{L^p(W)}\\
 &\lesssim_{N,q} C_0[W]_{\mathcal A_p}^{\theta\max\{1,(p_0-1)/(p-1)\}}
 \|\vec f\|_{L^p(W;\ell^q)}.\qedhere
\end{align*}
\end{proof}

\section{Boundedness for \texorpdfstring{$0<p\le1$}{0 < p <= 1}}\label{sec:small}
In this section, we prove the upper estimates in Theorem~\ref{th:weight}
for $0<p\le1$ and $q\ne p$.

\subsection{Sampling estimates}
For $l=0,1,\ldots$, put
\begin{equation}\label{eq:lattice-annuli}
 \Lambda_l=\{\nu\in\Z^n:2^l\le 1+|\nu|_\infty<2^{l+1}\},
 \qquad |\nu|_\infty=\max_{1\le i\le n}|\nu_i|.
\end{equation}
Let $m\in L^\infty(\rn)$ and let $\varphi$ be the cutoff in
\eqref{eq:multiplier-herz}. For $j\in\Z$ and $\nu\in\Z^n$, put
\begin{equation}\label{eq:kernel-samples}
 k_j=(m(2^j\cdot)\varphi)^\vee,\qquad
 a_{j\nu}=\sup_{x\in[-1,1]^n-\nu}|k_j(x)|.
\end{equation}
If $R\in\D_j$ and $Q=R+2^{-j}\nu$, then
\[
 \sup_{x\in R,\,y\in Q}|K_j(x-y)|\le 2^{jn}a_{j\nu}.
\]

The following lemma is an immediate consequence of
\cite[Lemma~3.5~(ii)]{BGX}.
\begin{lemma}\label{lem:kernel-annuli}
Let $s\in\R$, $0<u,t\le\infty$ and $m\in L^\infty(\rn)$ with
$\mathcal K_u^{s,t}[m]<\infty$. Let $\Lambda_l$ and $a_{j\nu}$ be
as in \eqref{eq:lattice-annuli} and \eqref{eq:kernel-samples},
respectively. For $j\in\Z$ and $l\in\mathbb N_0$, put
\[
 H_{jl}=2^{ls}\|\{a_{j\nu}\}_{\nu\in\Lambda_l}\|_{\ell^u}.
\]
Then
\[
 \sup_{j\in\Z}\|\{H_{jl}\}_{l\ge0}\|_{\ell^t}
 \lesssim \mathcal K_u^{s,t}[m].
\]
\end{lemma}

For $j\in\Z$ and $M>n$, put
\[
 \eta_{j,M}(x):=2^{jn}(1+2^j|x|)^{-M},\qquad x\in\rn.
\]
The following lemma is an immediate consequence of the
scalar submean inequality in \cite[proof of Theorem~2.4]{FR21}.
\begin{lemma}\label{lem:local-submean}
Let $0<r<\infty$, $D>n$, $C_0>0$ and $j\in\Z$.
Suppose that $\vec g_j\in(\mathcal S(\rn))^N$ and
$\supp\widehat{\vec g_j}\subset B(0,C_0 2^j)$.
Then for every constant $N\times N$ matrix $V$ and $x\in\rn$,
\begin{equation}\label{eq:local-submean}
 |V\vec g_j(x)|^r\lesssim\int_{\rn}\eta_{j,D}(x-y)|V\vec g_j(y)|^r\dd y.
\end{equation}
In particular, for every $Q\in\D_j$,
\begin{equation}\label{eq:local-cube-sup}
 \sup_{x\in Q}|V\vec g_j(x)|^r
 \lesssim\sum_{\mu\in\Z^n}\eta_{0,D}(\mu)
 \fint_{Q+2^{-j}\mu}|V\vec g_j(y)|^r\dd y.
\end{equation}
The implicit constants depend only on $n,N,r,D$ and $C_0$.
\end{lemma}

We recall the Poisson summation formula in the following form
(see also \cite[proof of Lemma~3.4]{BHYYinfty}).
\begin{lemma}\label{lem:shifted-sampling}
Let $a>0$ and $h\in\mathcal S(\rn)$ with $\supp\widehat h\subset B(0,a^{-1})$.
Then, for every $z\in\rn$,
\[
 a^n\sum_{k\in\Z^n}h(z+ak)
 =\sum_{k\in\Z^n}\widehat h(k/a)e^{2\pi i z\cdot k/a}
 =\widehat h(0)=\int_{\rn}h(y)\dd y.
\]
\end{lemma}

\subsection{The case \texorpdfstring{$p<q\le\infty$}{p < q <= infinity}}
\begin{lemma}\label{lem:local-quantile}
Let $0<p\le1$, $W\in\mathcal A_p$, $C_0>0$ and $D>n$.
Let $I\subset\Z$ be finite and nonempty, and let
$\vec g=(\vec g_j)_{j\in I}$ be a sequence of $\mathbb C^N$-valued
Schwartz functions with $\supp\widehat{\vec g_j}\subset B(0,C_0 2^j)$
for each $j\in I$.
Fix $0<\epsilon<1$ sufficiently small depending only on $n,N,p,C_0,D$.
For each $j\in I$ and $Q\in\D_j$, set $b_Q=0$ if
$|Q\cap\{\sup_{i\in I}|W^{1/p}\vec g_i|>0\}|\leq\epsilon|Q|$. Otherwise take the least
$b_Q\in 2^\Z$ for which $|Q\cap\{\sup_{i\in I}|W^{1/p}\vec g_i|>b_Q\}|\leq\epsilon|Q|$.
Then for every $j\in I$, $Q\in\D_j$ and constant matrix $V$,
\[
 \sup_Q |V\vec g_j|^p\lesssim
 \sum_{\mu\in\Z^n}\eta_{0,D}(\mu) b_{Q+2^{-j}\mu}^p
 \mathop{\rm ess\,sup}_{y\in Q+2^{-j}\mu}\|VW^{-1/p}(y)\|^p.
\]
\end{lemma}
\begin{proof}
By the definition of $b_P$, for every $P\in\D_j$,
\[
 \fint_P |V\vec g_j|^p
 \le b_P^p\mathop{\rm ess\,sup}_{y\in P}\|VW^{-1/p}(y)\|^p
 +\epsilon\sup_P|V\vec g_j|^p.
\]
Since $D>n$,
\[
 \sum_{\mu\in\Z^n}\eta_{0,D}(\mu)\eta_{0,D}(\nu-\mu)
 \lesssim \eta_{0,D}(\nu),\qquad \nu\in\Z^n.
\]
Apply \eqref{eq:local-cube-sup} with $r=p$ to $Q+2^{-j}\nu$,
multiply by $\eta_{0,D}(\nu)$ and sum over $\nu\in\Z^n$.
By the preceding two estimates,
\[
 \begin{aligned}
 &\sum_{\nu\in\Z^n}\eta_{0,D}(\nu)\sup_{Q+2^{-j}\nu}|V\vec g_j|^p
 \le C_D\sum_{\mu\in\Z^n}\eta_{0,D}(\mu)
       \fint_{Q+2^{-j}\mu}|V\vec g_j|^p\\
 &\quad\le C_D\sum_{\mu\in\Z^n}\eta_{0,D}(\mu)b_{Q+2^{-j}\mu}^p
       \mathop{\rm ess\,sup}_{y\in Q+2^{-j}\mu}\|VW^{-1/p}(y)\|^p\\
 &\qquad+C_D\epsilon\sum_{\nu\in\Z^n}\eta_{0,D}(\nu)
       \sup_{Q+2^{-j}\nu}|V\vec g_j|^p.
 \end{aligned}
\]
The left-hand side is finite since $\vec g_j$ is bounded and $D>n$.
Choose $\epsilon>0$ so that $C_D\epsilon\le1/2$.
Absorbing the last term into the left-hand side gives the desired estimate since
\[
 \sup_Q|V\vec g_j|^p\le
 \sum_{\nu\in\Z^n}\eta_{0,D}(\nu)\sup_{Q+2^{-j}\nu}|V\vec g_j|^p.\qedhere
\]
\end{proof}

\begin{proposition}\label{prop:small-sup}
Let $0<p\le1$ and $p<q\le\infty$. The estimates of
Theorem~\ref{th:weight} hold for $0<u<\infty$ and also for
$u=\infty$ if $p<1$.
\end{proposition}
\begin{proof}
By homogeneity, we may suppose that $\mathcal K_u^{n/p,t}[m]=1$.
Let $I\subset\Z$ be finite and nonempty, and let
$\vec g=(\vec g_j)_{j\in I}$ be a sequence of $\mathbb C^N$-valued
Schwartz functions with $\supp\widehat{\vec g_j}\subset B(0,C_0 2^j)$
for each $j\in I$.
We first consider $q=\infty$.
Fix $j\in I$ and $R\in\D_j$.
For $\nu\in\Z^n$, put $Q=R+2^{-j}\nu$.
By Lemma~\ref{lem:kernel-annuli} with $s=n/p$, we have
\[
 \|\{a_{j\nu}\}_{\nu\in\Lambda_l}\|_{\ell^u}=2^{-ln/p}H_{jl},
 \qquad \sup_{j\in I}\|\{H_{jl}\}_{l\ge0}\|_{\ell^t}\lesssim1,
\]
where $a_{j\nu}$ and $H_{jl}$ are defined in \eqref{eq:kernel-samples}
and Lemma~\ref{lem:kernel-annuli}, respectively.
Here $t=\infty$ when $0<u<\infty$, and $t=p$ when $u=\infty$.
Since $\#\Lambda_l\lesssim 2^{ln}$, H\"older's inequality for
$1<u\le\infty$ and the embedding $\ell^u\hookrightarrow\ell^1$ for
$0<u\le1$ give
\[
 \sum_{\nu\in\Z^n}a_{j\nu}
 =\sum_{l=0}^\infty\sum_{\nu\in\Lambda_l}a_{j\nu}
 \lesssim\sum_{l=0}^\infty 2^{ln(1-1/u)_+}
 \|\{a_{j\nu}\}_{\nu\in\Lambda_l}\|_{\ell^u}
 =\sum_{l=0}^\infty 2^{-ln[1/p-(1-1/u)_+]}H_{jl}.
\]
Since $1/p-(1-1/u)_+>0$ in both cases and
$\sup_{j\in I,\,l\ge0}H_{jl}\lesssim1$ by Lemma~\ref{lem:kernel-annuli},
we obtain $\sup_{j\in I}\sum_{\nu\in\Z^n}a_{j\nu}\lesssim1$.

Choose $L>n/p+n/u$ and $D>Lp+n(1-p)$, and then fix $\epsilon$
and $b_Q$ as in Lemma~\ref{lem:local-quantile}.
For $0<p\le1$ and $c_\mu\ge0$, we have
\begin{equation}\label{eq:shift-holder}
 \left(\sum_{\mu\in\Z^n}\eta_{0,D}(\mu)c_\mu^p\right)^{1/p}
 \lesssim \sum_{\mu\in\Z^n}\eta_{0,L}(\mu)c_\mu.
\end{equation}
For $p=1$, this follows from $D>L$. For $0<p<1$, apply H\"older's
inequality with exponents $1/p$ and $1/(1-p)$, noting that
$\sum_{\mu\in\Z^n}\eta_{0,(D-Lp)/(1-p)}(\mu)<\infty$.
For $x\in R$ and a constant matrix $V$, by \eqref{eq:kernel-samples} and
$2^{jn}|R|=1$, we have
\[
 |V(K_j*\vec g_j)(x)|\le
 \sum_{\nu\in\Z^n}\int_{R+2^{-j}\nu}|K_j(x-y)|\,|V\vec g_j(y)|\dd y
 \le
 \sum_{\nu\in\Z^n}a_{j\nu}\sup_{R+2^{-j}\nu}|V\vec g_j|.
\]
By Lemma~\ref{lem:local-quantile} and \eqref{eq:shift-holder}, we obtain
\begin{equation}\label{eq:shifted-pointwise}
 \begin{aligned}
 |V(K_j*\vec g_j)(x)|
 &\lesssim\sum_{\nu,\mu\in\Z^n}a_{j\nu}\eta_{0,L}(\mu)
 b_{R+2^{-j}(\nu+\mu)}
 \mathop{\rm ess\,sup}_{y\in R+2^{-j}(\nu+\mu)}\|VW^{-1/p}(y)\|\\
 &=\sum_{\lambda\in\Z^n}a'_{j\lambda}b_{R+2^{-j}\lambda}
 \mathop{\rm ess\,sup}_{y\in R+2^{-j}\lambda}\|VW^{-1/p}(y)\|,
 \end{aligned}
\end{equation}
where $\lambda=\nu+\mu$ and
\[
 a'_{j\nu}:=\sum_{\mu\in\Z^n}\eta_{0,L}(\mu)a_{j,\nu-\mu}.
\]
To estimate $a'_{j\nu}$ on $\Lambda_l$, split the sum into
$|\mu|_\infty\le 2^{l-2}$ and $|\mu|_\infty>2^{l-2}$.
In the first sum, $\nu-\mu\in\bigcup_{k\ge0,\,|k-l|\le1}\Lambda_k$.
Since $\{\eta_{0,L}(\mu)\}_\mu\in\ell^{\min\{1,u\}}$, Young's
inequality for $u\ge1$ and the $u$-triangle inequality for $u<1$ give
\[
 \left\|\left\{\sum_{|\mu|_\infty\le 2^{l-2}}
 \eta_{0,L}(\mu)a_{j,\nu-\mu}\right\}_{\nu\in\Lambda_l}\right\|_{\ell^u}
 \lesssim 2^{-ln/p}\sum_{\substack{k\ge0\\ |k-l|\le1}}H_{jk}.
\]
The second sum is bounded by $C2^{-lL}\sum_{\mu\in\Z^n}a_{j\mu}
\lesssim 2^{-lL}$. Since $\#\Lambda_l\lesssim 2^{ln}$, we have
\[
 2^{ln/p}\|\{a'_{j\nu}\}_{\nu\in\Lambda_l}\|_{\ell^u}
 \lesssim \sum_{\substack{k\ge0\\ |k-l|\le1}}H_{jk}
 +2^{-l(L-n/p-n/u)}.
\]
Taking the $\ell^t$ quasi-norm in $l$, we obtain
\[
 \sup_{j\in I}\|\{H'_{jl}\}_{l\ge0}\|_{\ell^t}\lesssim1,
 \qquad H'_{jl}:=2^{ln/p}\|\{a'_{j\nu}\}_{\nu\in\Lambda_l}\|_{\ell^u}.
\]

For $b_Q=2^k$, let $S$ be the maximal dyadic cube containing $Q$ such that
\[
 \left|S\cap\left\{\sup_{i\in I}|W^{1/p}\vec g_i|>2^{k-1}\right\}\right|>\epsilon|S|.
\]
For each $k$, the distinct maximal cubes are pairwise disjoint.
Thus, by the layer cake formula,
\[
 \sum_{k,S}2^{kp}|S|
 \le \epsilon^{-1}\sum_{k\in\Z}2^{kp}
 \left|\left\{\sup_{i\in I}|W^{1/p}\vec g_i|>2^{k-1}\right\}\right|
 \lesssim \int_{\rn}\sup_{i\in I}|W^{1/p}(x)\vec g_i(x)|^p\dd x.
\]
Write $Q\sim(k,S)$ if $b_Q=2^k$ and $S$ is the maximal cube selected
above for $Q$. For $x\in R_j(x)\in\D_j$, put
\[
 F_{k,S}(x)=\sup_{j\in I}
 \sum_{\substack{\nu\in\Z^n\\ R_j(x)+2^{-j}\nu\sim(k,S)}}
 a'_{j\nu}\mathop{\rm ess\,sup}_{y\in R_j(x)+2^{-j}\nu}
 \|W^{1/p}(x)W^{-1/p}(y)\|.
\]
For almost every fixed $x\in\rn$, take $R=R_j(x)$ and $V=W^{1/p}(x)$
in \eqref{eq:shifted-pointwise}. Rearranging the sum according to $(k,S)$ and
using $0<p\le1$, we obtain
\[
 \sup_{j\in I}|W^{1/p}(x)(K_j*\vec g_j)(x)|^p
 \lesssim\left(\sum_{k,S}2^kF_{k,S}(x)\right)^p
 \le\sum_{k,S}2^{kp}F_{k,S}(x)^p.
\]
Fix $(k,S)$. We estimate the integral of $F_{k,S}^p$ on $5S$ and its complement.

\par\smallskip
\noindent\textbf{Step 1.} For any cube $P\supset S$, the definition of
$V_P$ and the $\mathcal A_p$ condition give, for almost every $y\in P$,
\[
 \|V_PW^{-1/p}(y)\|^p
 \lesssim\fint_P\|W^{1/p}(z)W^{-1/p}(y)\|^p\dd z\le [W]_{\mathcal A_p}.
\]
Thus, for $E\subseteq P$, \eqref{eq:direction} with
$v=V_P^{-1}\vec e_i$ gives
\begin{equation}\label{eq:small-subset}
 \begin{aligned}
 \int_E\mathop{\rm ess\,sup}_{y\in P}\|W^{1/p}(x)W^{-1/p}(y)\|^p\dd x
 &\lesssim [W]_{\mathcal A_p}\int_E\|W^{1/p}(x)V_P^{-1}\|^p\dd x\\
 &\lesssim [W]_{\mathcal A_p}\left(\frac{|E|}{|P|}\right)^{c/[W]_{\mathcal A_p}}
 \sum_{i=1}^N\int_P|W^{1/p}(x)V_P^{-1}\vec e_i|^p\dd x\\
 &\lesssim [W]_{\mathcal A_p}|P|\left(\frac{|E|}{|P|}\right)^{c/[W]_{\mathcal A_p}}.
 \end{aligned}
\end{equation}
Since $Q\sim(k,S)$ implies $Q\subseteq S$ and
$\sup_j\sum_\nu a'_{j\nu}\lesssim1$, \eqref{eq:small-subset} with $E=P=5S$ yields
\[
 \int_{5S}F_{k,S}(x)^p\dd x
 \lesssim\int_{5S}\mathop{\rm ess\,sup}_{y\in5S}
 \|W^{1/p}(x)W^{-1/p}(y)\|^p\dd x\lesssim [W]_{\mathcal A_p}|S|.
\]

\par\smallskip
\noindent\textbf{Step 2.} We prove that
\[
 \int_{\rn\setminus5S}F_{k,S}(x)^p\dd x\lesssim
 \begin{cases}[W]_{\mathcal A_p}|S|,&u=\infty,\\ [W]_{\mathcal A_p}^2|S|,&0<u<\infty.\end{cases}
\]
For $j\in I$ with $j\ge k(S)$, put $d=j-k(S)$. Then
\[
 \ell(S)=2^{d-j},\qquad
 \#\{Q\in\D_j:Q\sim(k,S)\}\le\#\{Q\in\D_j:Q\subseteq S\}=2^{dn}.
\]
If $x\notin5S$, $\nu\in\Lambda_l$ and $R_j(x)+2^{-j}\nu\sim(k,S)$, then
\[
 x+2^{-j}\nu\in S,\qquad 2\ell(S)\le 2^{-j}|\nu|_\infty<2^{l+1-j}.
\]
Hence $l\ge d$. For $P=8\cdot2^{l-d}S$, we have
\[
 S-2^{-j}\nu\subset P,\qquad \nu\in\Lambda_l,\qquad |P|=8^n2^{n(l-d)}|S|.
\]
For fixed $k,S$, put
\[
 F_{jl}(x):=\sum_{\substack{\nu\in\Lambda_l\\ R_j(x)+2^{-j}\nu\sim(k,S)}}
 a'_{j\nu}\mathop{\rm ess\,sup}_{y\in R_j(x)+2^{-j}\nu}
 \|W^{1/p}(x)W^{-1/p}(y)\|.
\]
Since $0<p\le1$, setting $F_{jl}=0$ for $j\notin I$, we obtain
\[
 \int_{\rn\setminus5S}F_{k,S}(x)^p\dd x
 \le\sum_{d=0}^\infty\sum_{l=d}^\infty\int_{\rn}F_{k(S)+d,l}(x)^p\dd x.
\]

\noindent\textbf{Case 1.} $u=\infty$. Since $\sup_{\nu\in\Lambda_l}a'_{j\nu}=2^{-ln/p}H'_{jl}$,
\[
 F_{jl}(x)\le 2^{dn-ln/p}H'_{jl}\mathbf1_P(x)
 \mathop{\rm ess\,sup}_{y\in P}\|W^{1/p}(x)W^{-1/p}(y)\|.
\]
By \eqref{eq:small-subset} with $E=P$,
\[
 \int_{\rn}F_{jl}(x)^p\dd x
 \lesssim 2^{dnp-ln}(H'_{jl})^p [W]_{\mathcal A_p}|P|
 \lesssim [W]_{\mathcal A_p}|S|\,2^{-dn(1-p)}(H'_{jl})^p.
\]
Since $t=p<1$ and $\sup_{j\in I}\sum_{l\ge0}(H'_{jl})^p\lesssim1$,
\[
 \int_{\rn\setminus5S}F_{k,S}(x)^p\dd x
 \lesssim [W]_{\mathcal A_p}|S|\sum_{d=0}^\infty 2^{-dn(1-p)}
 \sup_{j\in I}\sum_{l=d}^\infty(H'_{jl})^p\lesssim [W]_{\mathcal A_p}|S|.
\]

\noindent\textbf{Case 2.} $0<u<\infty$. For $\nu\in\Lambda_l$, put
\[
 z_\nu=\int_{S-2^{-j}\nu}\mathop{\rm ess\,sup}_{y\in P}
 \|W^{1/p}(x)W^{-1/p}(y)\|^p\dd x.
\]
Since $R_j(x)+2^{-j}\nu\subseteq S$ implies $x\in S-2^{-j}\nu$, we have
\[
 \int_{\rn}F_{jl}(x)^p\dd x\le\sum_{\nu\in\Lambda_l}(a'_{j\nu})^p z_\nu.
\]
By \eqref{eq:small-subset} with $E=S-2^{-j}\nu$,
\[
 \sup_{\nu\in\Lambda_l}z_\nu
 \lesssim [W]_{\mathcal A_p}|P|(|S|/|P|)^{c/[W]_{\mathcal A_p}}\lesssim [W]_{\mathcal A_p}|P|2^{-c(l-d)/[W]_{\mathcal A_p}}.
\]
Moreover, since $\ell(S)=2^{d-j}$,
\[
 \sum_{\nu\in\Lambda_l}\mathbf1_{S-2^{-j}\nu}(x)\le 2^{dn}\mathbf1_P(x),
 \qquad \sum_{\nu\in\Lambda_l}z_\nu\lesssim 2^{dn}[W]_{\mathcal A_p}|P|.
\]
Let $\eta=\min\{1,p/u\}$. By H\"older's inequality for $u>p$ and
$\ell^u\hookrightarrow\ell^p$ for $u\le p$, with all indices restricted to $\Lambda_l$,
\[
 \begin{aligned}
 \sum_\nu(a'_{j\nu})^p z_\nu
 &\le\|\{a'_{j\nu}\}_\nu\|_{\ell^u}^p
 (\sup_\nu z_\nu)^\eta\left(\sum_\nu z_\nu\right)^{1-\eta}\\
 &\lesssim 2^{-ln}[W]_{\mathcal A_p}|P|\,2^{dn(1-\eta)}2^{-c\eta(l-d)/[W]_{\mathcal A_p}}
 \lesssim [W]_{\mathcal A_p}|S|\,2^{-dn\eta}2^{-c\eta(l-d)/[W]_{\mathcal A_p}}.
 \end{aligned}
\]
Consequently,
\[
 \int_{\rn\setminus5S}F_{k,S}(x)^p\dd x
 \lesssim [W]_{\mathcal A_p}|S|\sum_{d=0}^\infty 2^{-dn\eta}\sum_{l=d}^\infty 2^{-c\eta(l-d)/[W]_{\mathcal A_p}}
 \lesssim [W]_{\mathcal A_p}^2|S|.
\]
Restoring the factors $2^{kp}$ gives
\[
 \int_{\rn}\sup_j |W^{1/p}(K_j*\vec g_j)|^p
 \lesssim [W]_{\mathcal A_p}^\gamma\sum_{k,S}2^{kp}|S|
 \lesssim [W]_{\mathcal A_p}^\gamma\|\vec g\|_{L^p(W;\ell^\infty)}^p,
 \quad
 \gamma=\begin{cases}1,&u=\infty,\\2,&u<\infty.\end{cases}
\]
For $p<q<\infty$, replacing $\vec g_j$ by $a_j\vec g_j$ with $a_j\ge0$
preserves the Fourier support condition. Applying Lemma~\ref{lem:random}
with $F_j=|W^{1/p}(K_j*\vec g_j)|$ and $G_j=|W^{1/p}\vec g_j|$, we obtain
\[
 \|\{K_j*\vec g_j\}_{j\in I}\|_{L^p(W;\ell^q)}
 \lesssim [W]_{\mathcal A_p}^{\gamma/p}\|\vec g\|_{L^p(W;\ell^q)}.
\]
For $p<q\le\infty$, taking $\vec g_j=2^{j\alpha}\phi_j*\vec f$,
$j\in I$, and using the reduction in
Lemma~\ref{lem:finite-window} yields the desired estimate.
\end{proof}

\subsection{The case \texorpdfstring{$0<q<p$}{q less than p}}
To prove Proposition~\ref{prop:mass-small-u}, we first establish three lemmas.
\begin{lemma}\label{lem:sparse-synthesis}
Let $0<\tau<1$, $A\ge1$ and $0<c_0<1$.
Let $\mathcal S\subseteq\D$. For each $T\in\mathcal S$,
denote by $\mathcal C(T)$ the collection of maximal cubes
in $\{R\in\mathcal S:R\subsetneq T\}$. Suppose that
\[
 \sum_{R\in\mathcal C(T)}|R|\leq\frac12|T|,\qquad T\in\mathcal S.
\]
For each $R\in\mathcal S$, let $f_R:R\to[0,\infty)$ be a measurable
function with $\int_R f_R(x)\dd x<\infty$.
Suppose that for every $T\in\mathcal S$ contained in $R$, including
$T=R$, and every measurable $E\subseteq T$ with $|E|\ge |T|/2$,
\[
 \int_E f_R(x)\dd x\ge(c_0/A)\int_T f_R(x)\dd x.
\]
Then
\begin{equation}\label{eq:mass-synthesis-tl}
 \left\|\sum_{R\in\mathcal S}\mathbf1_R f_R^\tau\right\|_{L^{1/\tau}}
 \lesssim A^{1-\tau}\left(\sum_{R\in\mathcal S}\int_R f_R(x)\dd x\right)^\tau .
\end{equation}
\end{lemma}
\begin{proof}
By monotone convergence, we may assume $\mathcal S$ finite.
For $T\subseteq R$ in $\mathcal S$,
the hypothesis with $E=T\setminus\bigcup_{B\in\mathcal C(T)}B$ gives
\[
 \sum_{B\in\mathcal C(T)}\int_B f_R(x)\dd x
 =\int_T f_R(x)\dd x-\int_E f_R(x)\dd x\le (1-c_0/A)\int_T f_R(x)\dd x.
\]
Put $N_R(x)=\#\{T\in\mathcal S:x\in T\subsetneq R\}$.
Define the generations of $\mathcal S$ below $R$ recursively by
\[
 \mathcal C^0(R)=\{R\},\qquad
 \mathcal C^{k+1}(R)=\bigcup_{T\in\mathcal C^k(R)}\mathcal C(T),
 \qquad k\in\mathbb N_0.
\]
Since the cubes containing $x$ form a chain, we have
\[
 \{x\in R:N_R(x)\ge k\}=\bigsqcup_{T\in\mathcal C^k(R)}T,
\]
where $\bigsqcup$ denotes a disjoint union.
Figure~\ref{fig:sparse-generations} illustrates this identity for $k=0,1,2$.
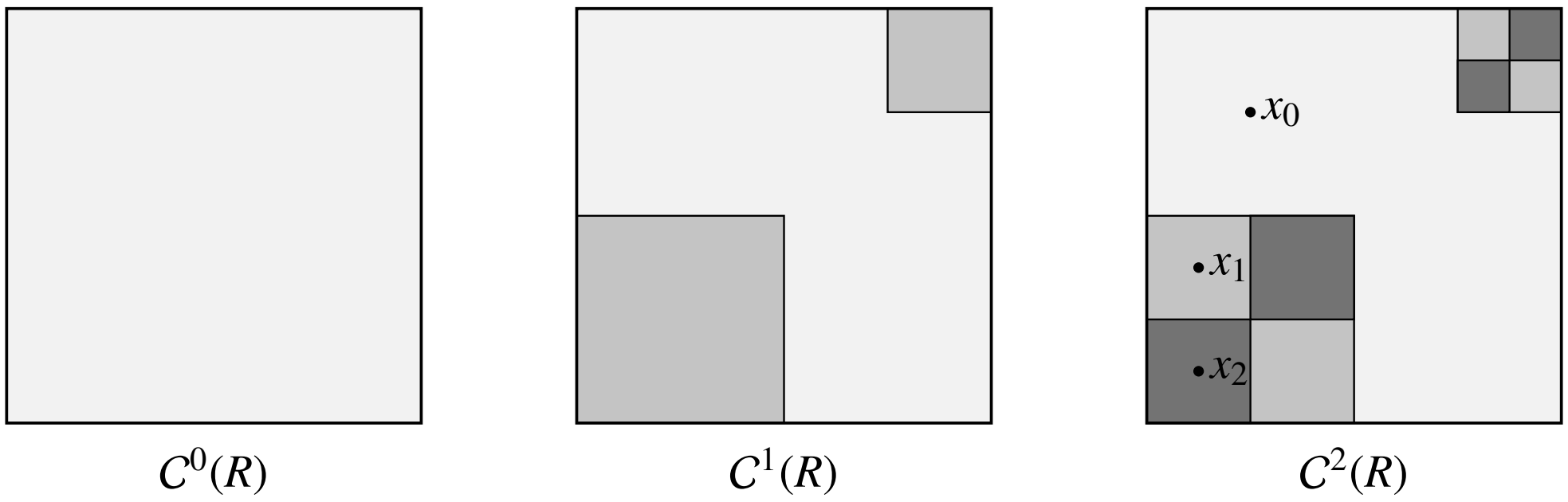
\begin{figure}[H]
\centering
\begin{tikzpicture}[x=.43cm,y=.43cm,font=\small,line width=.45pt]
 \foreach \k/\offset in {0/0,1/11,2/22}{
  \begin{scope}[shift={(\offset,0)}]
   \fill[black!5] (0,0) rectangle (8,8);
   \ifnum\k>0
    \foreach \a/\b in {0/4,6/8}
     \draw[fill=black!23] (\a,\a) rectangle (\b,\b);
   \fi
   \ifnum\k=2
    \foreach \a/\b/\c/\d in {0/0/2/2,2/2/4/4,6/6/7/7,7/7/8/8}
     \draw[fill=black!55] (\a,\b) rectangle (\c,\d);
   \fi
   \draw[line width=.7pt] (0,0) rectangle (8,8);
   \node[below] at (4,-.12) {$\mathcal C^{\k}(R)$};
   \ifnum\k=2
    \foreach \i/\a/\b in {0/2/6,1/1/3,2/1/1}
     \fill (\a,\b) circle[radius=1.25pt] node[right,inner sep=2pt] {$x_{\i}$};
   \fi
  \end{scope}
 }
\end{tikzpicture}
\caption{Three generations of a sparse family in $\mathbb R^2$.
The darkest regions in each panel form $\{x\in R:N_R(x)\ge k\}$
for $k=0,1,2$, respectively. In the last panel, $N_R(x_i)=i$ for $i=0,1,2$.}
\label{fig:sparse-generations}
\end{figure}
Summing over $T\in\mathcal C^k(R)$ gives
\[
 \sum_{B\in\mathcal C^{k+1}(R)}\int_B f_R(x)\dd x
 \le (1-c_0/A)\sum_{T\in\mathcal C^k(R)}\int_T f_R(x)\dd x.
\]
Hence, by induction,
\begin{equation}\label{eq:descendant-tail}
 \int_{\{x\in R:N_R(x)\ge k\}}f_R(x)\dd x\le(1-c_0/A)^k\int_R f_R(x)\dd x,\qquad k\in\mathbb N_0.
\end{equation}
For $c=c_0/2$, we have
\[
 2^{cN_R(x)/A}=1+(2^{c/A}-1)\sum_{k=1}^{N_R(x)}2^{c(k-1)/A}.
\]
Since $2^{c/A}(1-c_0/A)\le 2^{-c/A}$, \eqref{eq:descendant-tail} yields
\begin{equation}\label{eq:descendant-moment}
 \int_R2^{cN_R(x)/A}f_R(x)\dd x
 \le\left(1+\frac{2^{c/A}-1}{1-2^{-c/A}}\right)\int_R f_R(x)\dd x\lesssim\int_R f_R(x)\dd x.
\end{equation}
For fixed $x$, the integers $N_R(x)$ are distinct along the chain
of cubes containing $x$. Hence H\"older's inequality gives
\[
 \left(\sum_{R\ni x} f_R(x)^\tau\right)^{1/\tau}
 \le\left(\sum_{k=0}^\infty 2^{-ck\tau/[A(1-\tau)]}\right)^{(1-\tau)/\tau}
 \sum_{R\ni x}2^{cN_R(x)/A}f_R(x).
\]
By the geometric series formula,
\[
 \sum_{k=0}^\infty 2^{-ck\tau/[A(1-\tau)]}
 =\frac{1}{1-2^{-c\tau/[A(1-\tau)]}}\lesssim A.
\]
Integrating and using \eqref{eq:descendant-moment}, we obtain
\[
 \left\|\sum_{R\in\mathcal S}\mathbf1_R f_R^\tau\right\|_{L^{1/\tau}}^{1/\tau}
 \lesssim A^{(1-\tau)/\tau}\sum_{R\in\mathcal S}\int_R2^{cN_R(x)/A}f_R(x)\dd x
 \lesssim A^{(1-\tau)/\tau}\sum_{R\in\mathcal S}\int_R f_R(x)\dd x.\qedhere
\]
\end{proof}
For the next lemma, let $0<p\le1$ and $W\in\mathcal A_p$.
Recall that $w_{\vec v}:=|W^{1/p}\vec v|^p$.
For $j\in\Z$, $R\in\D_j$, $l\in\mathbb N_0$ and $\nu\in\Lambda_l$,
put $Q:=R+2^{-j}\nu$. Let $R^{(l)}$ denote the $l$th dyadic ancestor of $R$,
with $R^{(0)}:=R$. Choose $C_1$ depending only on $n$ as below and put
\[
 d(R,Q):=\mathop{\rm ess\,sup}_{y\in Q}\sup_{\vec v\ne0}
 \frac{w_{\vec v}(R)}{C_1 [W]_{\mathcal A_p}\,2^{ln}|R|w_{\vec v}(y)} .
\]
Since $Q\subseteq C R^{(l)}$, by \eqref{eq:direction-class}, for a.e. $y\in Q$,
\[
 w_{\vec v}(R^{(l)})\le w_{\vec v}(C R^{(l)})
 \le [W]_{\mathcal A_p}|C R^{(l)}|\mathop{\rm ess\,inf}_{C R^{(l)}}w_{\vec v}
 \le C_1 [W]_{\mathcal A_p}2^{ln}|R|w_{\vec v}(y).
\]
Taking first $\vec v\in(\mathbb Q+\mathrm i\mathbb Q)^N$ and then passing
to the limit gives the bound $w_{\vec v}(R^{(l)})\le C_1 [W]_{\mathcal A_p}2^{ln}|R|w_{\vec v}(y)$ for all $\vec v\in\mathbb C^N$
outside a common null set.
Thus, by \eqref{eq:small-ancestor},
\begin{equation}\label{eq:pair-bound}
 d(R,Q)\le\sup_{\vec v\ne0}\frac{w_{\vec v}(R)}{w_{\vec v}(R^{(l)})}
 \le2^{-cl/[W]_{\mathcal A_p}}.
\end{equation}
Fix $C_*>1$. By \eqref{eq:pair-bound}, each pair $(R,Q)$ determines
a unique $m_0\in\mathbb N_0$ such that $2^{-m_0-1}<d(R,Q)\le2^{-m_0}$.
We call $(R,Q)$ a \emph{large pair} if $2^{ln}\ge C_*2^{m_0}$
and a \emph{small pair} otherwise.

\begin{lemma}\label{lem:large-pair-sparse}
For $C_*$ sufficiently large and each $m_0\in\mathbb N_0$, the family
\[
 \{R\in\D:(R,Q)\text{ is a large pair for some }Q
             \text{ with }2^{-m_0-1}<d(R,Q)\le2^{-m_0}\}
\]
is the disjoint union of at most $C(1+m_0)$ families $\mathcal S$,
each satisfying $\sum_{R\in\mathcal C(S)}|R|\le |S|/2$ for every
$S\in\mathcal S$, where $\mathcal C(S)$ is as in Lemma~\ref{lem:sparse-synthesis}.
\end{lemma}
\begin{proof}
Let $C_0$ be the constant in \eqref{eq:mass-pack-tl} and let $D_0$ be
the least positive integer such that $2^{nD_0}\ge8C_0 2^{m_0}$.
Then $D_0\lesssim1+m_0$. For $a\in\{0,\ldots,D_0-1\}$, put
\[
 \mathcal S_a:=\{R\in\D:k(R)\equiv a\pmod{D_0},\
 (R,Q)\text{ is a large pair for some }Q\}.
\]
Fix $S\in\mathcal S_a$ and let $\mathcal C(S)=\{R_i\}_i$ be the maximal
proper subcubes of $S$ in $\mathcal S_a$. To apply
Lemma~\ref{lem:sparse-synthesis}, we first show that $\sum_i|R_i|\le |S|/2$.
Since $k(R_i)-k(S)$ is a positive multiple of $D_0$,
\[
 \frac{|R_i|}{|S|}=2^{-n[k(R_i)-k(S)]}\le 2^{-nD_0}\le\frac{2^{-m_0}}{8C_0}.
\]
For each $i$, choose a large pair $(R_i,Q_i)$ with shift in $\Lambda_{l_i}$. Put
\[
 I:=\{i:R_i^{(l_i)}\supseteq S\},\qquad
 d_i:=\sup_{\vec v\ne0}\frac{w_{\vec v}(R_i)}{w_{\vec v}(S)}.
\]
For $i\in I$, \eqref{eq:pair-bound} gives $d_i\ge d(R_i,Q_i)>2^{-m_0-1}$.
By \eqref{eq:mass-pack-tl},
\[
 \sum_{i\in I}|R_i|\le 2^{-nD_0}|S|\#I
 \le 2^{m_0+1-nD_0}|S|\sum_{i\in I}d_i\le |S|/4.
\]
For $i\notin I$, we have $Q_i\subset CS$. Hence for almost every $y\in Q_i$,
\[
w_{\vec v}(y)\ge\frac{w_{\vec v}(S)}{[W]_{\mathcal A_p}|CS|},\qquad
d(R_i,Q_i)\lesssim\frac{|S|}{2^{nl_i}|R_i|}d_i.
\]
Since $2^{nl_i}d(R_i,Q_i)>C_*/2$, \eqref{eq:mass-pack-tl} gives
\[
 \sum_{i\notin I}|R_i|\lesssim C_*^{-1}|S|\sum_i d_i\le |S|/4
\]
for $C_*$ sufficiently large. Hence
\[
 \sum_{R\in\mathcal C(S)}|R|
 =\sum_{i\in I}|R_i|+\sum_{i\notin I}|R_i|\le |S|/2.\qedhere
\]
\end{proof}

For $j\in\Z$ and $y\in\rn$, let $Q_j(y)$ be the cube in $\D_j$ containing $y$.

\begin{lemma}\label{lem:tl-shift-max}
Let $J\subset\Z$ be finite and nonempty, $l\in\mathbb N_0$ and
$\nu=(\nu_j)_{j\in J}$ with $\nu_j\in\Lambda_l$ for each $j\in J$.
For $H\in L^1_{\rm loc}(\rn)$, put
\[
 \mathcal M_\nu H(y):=\sup_{j\in J}\fint_{Q_j(y)-2^{-j}\nu_j}|H(x)|\dd x.
\]
Then, for $\lambda>0$ and $1<r<\infty$, respectively,
\[
 |\{\mathcal M_\nu H>\lambda\}|\lesssim\frac{1+l}{\lambda}\|H\|_{L^1},
 \qquad
 \|\mathcal M_\nu H\|_{L^r}^r\le C\,2^r(1+l)\frac{r}{r-1}\|H\|_{L^r}^r,
\]
where $C$ depends only on $n$.
\end{lemma}
\begin{proof}
For $H\in L^1(\rn)$, let $\mathcal P$ be the maximal dyadic cubes
with average of $|H|$ above $\lambda>0$.
For $T\in\mathcal P$ and $Q\in\D_j$ contained in $T$,
\[
 j\ge k(T)+l+3\quad\Longrightarrow\quad
 2^{-j}|\nu_j|_\infty\le\ell(T)/4,\qquad Q+2^{-j}\nu_j\subset3T.
\]
At each earlier generation, the translated cubes are disjoint. Hence
\[
 |\{\mathcal M_\nu H>\lambda\}|\le
 \sum_{T\in\mathcal P}\left(|3T|+\sum_{j=k(T)}^{k(T)+l+2}|T|\right)
 \lesssim (1+l)\lambda^{-1}\|H\|_{L^1}.
\]
For $H\in L^r(\rn)$, we have
$\{\mathcal M_\nu H>\lambda\}\subseteq
\{\mathcal M_\nu(H\mathbf1_{\{|H|>\lambda/2\}})>\lambda/2\}$. Hence
\[
 \|\mathcal M_\nu H\|_{L^r}^r
 \lesssim r(1+l)\int_{\rn}|H(x)|\int_0^{2|H(x)|}\lambda^{r-2}\dd\lambda\dd x
 =\frac{2^{r-1}r(1+l)}{r-1}\|H\|_{L^r}^r.\qedhere
\]
\end{proof}

\begin{proposition}\label{prop:mass-small-u}
Let $0<q<p\le1$, $0<u\le\infty$, $\alpha\in\R$, $W\in\mathcal A_p$
and $u_*:=pq/(p-q)$. Let $m\in L^\infty(\rn)$ satisfy
$\mathcal K_u^{s,t}[m]<\infty$ for the pair $(s,t)$ specified below.
Then, for every $\vec f\in\dot F_p^{\alpha,q}(W)$,
\[
 \|T_m \vec f\|_{\dot F_p^{\alpha,q}(W)}
 \lesssim [W]_{\mathcal A_p}^\theta\mathcal K_u^{s,t}[m]\|\vec f\|_{\dot F_p^{\alpha,q}(W)},
 \quad (s,t,\theta)=
 \begin{cases}
 (n/p,\infty,1/p+1/q),&0<u<u_*,\\
 (n/q-n/u,q,1/q),&u_*\leq u\le\infty .
 \end{cases}
\]

\end{proposition}
\begin{proof}
By homogeneity, we may suppose that $\mathcal K_u^{s,t}[m]=1$.
Let $\tau:=q/p$. We first consider a finite nonempty
set $J\subset\Z$ and a Schwartz function $\vec f$ with Fourier support
compactly contained in $\rn\setminus\{0\}$. For $j\in J$, put
\[
 \vec g_j:=2^{j\alpha}\phi_j*\vec f,\qquad
 F(x):=\left(\sum_{i\in J}|W^{1/p}(x)\vec g_i(x)|^q\right)^{1/q}.
\]
By Lemma~\ref{lem:finite-window}, it suffices to prove
\begin{equation}\label{eq:q-small-target}
 \left\|\sum_{j\in J}|W^{1/p}(K_j*\vec g_j)|^q\right\|_{L^{1/\tau}}
 \lesssim [W]_{\mathcal A_p}^{q\theta}\|F\|_{L^p}^q,\qquad
 q\theta=\begin{cases}1+\tau,&u<u_*,\\1,&u\ge u_*.\end{cases}
\end{equation}

\par\smallskip
\noindent\textbf{Step 1.} We reduce \eqref{eq:q-small-target} to estimates
for the shifts in \eqref{eq:first-shifts} and the remaining shifts.
For $j\in J$, $R\in\D_j$ and $\nu\in\Lambda_l$,
let $Q:=R+2^{-j}\nu\in\D_j$.
By Lemma~\ref{lem:kernel-annuli},
\[
 \|\{a_{j\nu}\}_{\nu\in\Lambda_l}\|_{\ell^u}=2^{-ls}H_{jl},
 \qquad \sup_{j\in\Z}\|\{H_{jl}\}_{l\ge0}\|_{\ell^t}\lesssim1 .
\]
Since $\widehat K_j$ is bounded and compactly supported,
$\|\partial^\beta K_j\|_{L^\infty}\le\|(2\pi i\,\cdot)^\beta\widehat K_j\|_{L^1}<\infty$
for every multi-index $\beta$. Thus $K_j(x-\cdot)\vec g_j\in(\mathcal S(\rn))^N$.
For each fixed $x\in\rn$, since both $\widehat K_j$
and $\widehat{\vec g_j}$ are supported in $B(0,C2^j)$, we have
\[
 \supp\mathcal F_y[K_j(x-y)\vec g_j(y)]\subset B(0,C'2^j).
\]

Choose $M\in\mathbb N$ sufficiently large that $2^{-M}C'<1$.
Applying Lemma~\ref{lem:shifted-sampling} with $a=2^{-j-M}$ to each
component of $y\mapsto K_j(x-y)\vec g_j(y)$, we obtain, for every $z\in[0,2^{-j-M})^n$,
\begin{equation}\label{eq:common-shift}
 (K_j*\vec g_j)(x)=2^{-(j+M)n}
 \sum_{y\in z+2^{-j-M}\Z^n}K_j(x-y)\vec g_j(y).
\end{equation}
For $x\in R$ and $y\in Q$, by \eqref{eq:kernel-samples},
\[
 2^{-(j+M)n}|K_j(x-y)|
 \leq 2^{-(j+M)n}2^{jn}a_{j\nu}=2^{-Mn}a_{j\nu}.
\]
For $j\in J$, put
\[
 \mathcal G_j(z):=z+2^{-j-M}\Z^n,\qquad
 \mathbb E_j H:=2^{(j+M)n}\int_{[0,2^{-j-M})^n}H(z)\dd z.
\]
For every nonnegative measurable function $H$ on $\rn$, the change
of variables $y=z+2^{-j-M}k$ gives
\begin{equation}\label{eq:mesh-average}
 \begin{aligned}
 \mathbb E_j\left[2^{-Mn}\sum_{y\in Q\cap\mathcal G_j(z)}H(y)\right]
 &=2^{jn}\sum_{k\in\Z^n}\int_{[0,2^{-j-M})^n}
 (\mathbf1_Q H)(z+2^{-j-M}k)\dd z\\
 &=2^{jn}\int_Q H(y)\dd y=\fint_Q H(y)\dd y.
 \end{aligned}
\end{equation}
Fix $R\in\D_j$, $x\in R$ and a constant matrix $V$.
By \eqref{eq:common-shift}, for every $z\in[0,2^{-j-M})^n$,
\[
 |V(K_j*\vec g_j)(x)|\le 2^{-Mn}\sum_{\nu\in\Z^n}a_{j\nu}
 \sum_{y\in(R+2^{-j}\nu)\cap\mathcal G_j(z)}|V\vec g_j(y)|.
\]
Let $\Z^n=\bigsqcup_b\mathcal I_b$. Since $0<q<1$, taking the $q$th
power and averaging in $z$ gives
\[
 |V(K_j*\vec g_j)(x)|^q\le\sum_b\mathbb E_j\left[
 \left(2^{-Mn}\sum_{\nu\in\mathcal I_b}a_{j\nu}
 \sum_{y\in(R+2^{-j}\nu)\cap\mathcal G_j(z)}|V\vec g_j(y)|\right)^q\right].
\]
For $\mathcal I\subseteq\Z^n$, put
\[
 L_{j,\mathcal I}(V)(x):=\left\{\mathbb E_j\left[
 \left(2^{-Mn}\sum_{\nu\in\mathcal I}a_{j\nu}
 \sum_{y\in(R+2^{-j}\nu)\cap\mathcal G_j(z)}|V\vec g_j(y)|\right)^q\right]\right\}^{1/q}.
\]
Thus
\begin{equation}\label{eq:mesh-split}
 |V(K_j*\vec g_j)(x)|^q\le\sum_b L_{j,\mathcal I_b}(V)(x)^q.
\end{equation}
For $q\le r\le1$, the embedding $\ell^r\hookrightarrow\ell^1$,
Jensen's inequality and \eqref{eq:mesh-average} give
\begin{equation}\label{eq:mesh-power}
 \begin{aligned}
 L_{j,\mathcal I}(V)(x)^q
 &\le\left(2^{-Mnr}\sum_{\nu\in\mathcal I}a_{j\nu}^r
 \mathbb E_j\left[\sum_{y\in(R+2^{-j}\nu)\cap\mathcal G_j(z)}|V\vec g_j(y)|^r\right]\right)^{q/r}\\
 &\lesssim\left(\sum_{\nu\in\mathcal I}a_{j\nu}^r
 \fint_{R+2^{-j}\nu}|V\vec g_j(y)|^r\dd y\right)^{q/r}.
 \end{aligned}
\end{equation}

If $s>n/p$, let $\mathcal I_j:=\Z^n$ and $D:=s$. If $s=n/p$, then
$u<\infty$. Choose $\varepsilon>0$ with $\varepsilon(u-q)_+<n\tau$ and put
\[
 D:=n/p+\varepsilon,\qquad
 \mathcal I_j:=\bigcup_{l\ge0}\{\nu\in\Lambda_l:a_{j\nu}\le2^{-lD}\}.
\]
In both cases,
\begin{equation}\label{eq:first-shifts}
 a_{j\nu}\lesssim\eta_{0,D}(\nu),\qquad \nu\in\mathcal I_j,\qquad
 D>n/p,\qquad \sup_{j\in J}\sum_{\nu\in\Z^n}a_{j\nu}^q\lesssim1.
\end{equation}
Indeed, since $\#\Lambda_l\lesssim 2^{ln}$, H\"older's inequality for
$u>q$ and $\ell^u\hookrightarrow\ell^q$ for $u\le q$ give
\[
 \sum_{\nu\in\Lambda_l}a_{j\nu}^q
 \le(\#\Lambda_l)^{(1-q/u)_+}\|\{a_{j\nu}\}_{\nu\in\Lambda_l}\|_{\ell^u}^q
 \lesssim 2^{-l[sq-n(1-q/u)_+]}H_{jl}^q.
\]
For $0<u<u_*$, we have $s=n/p$ and
\[
 sq-n(1-q/u)_+=
 \begin{cases}
 nq/p,&0<u\le q,\\
 nq(1/u-1/u_*),&q<u<u_*.
 \end{cases}
\]
Both quantities are positive, so the sum over $l$ converges uniformly
in $j$ by $\sup_{j,l}H_{jl}\lesssim1$.
For $u_*\le u\le\infty$, we have $s=n/q-n/u$ and $t=q$. Hence
\[
 sq-n(1-q/u)_+=0,\qquad
 \sum_{\nu\in\Z^n}a_{j\nu}^q\lesssim\sum_{l\ge0}H_{jl}^q\lesssim1.
\]

\par\smallskip
\noindent\textbf{Step 2.}
We prove that
\begin{equation}\label{eq:first-group-cost}
 \left\|\sum_{j\in J}L_{j,\mathcal I_j}(W^{1/p})^q\right\|_{L^{1/\tau}}\lesssim [W]_{\mathcal A_p}\|F\|_{L^p}^q.
\end{equation}
Choose $\max(q,n/D)<r<p$. For $S\in\D$, $x\in R\in\D_j$ and
a constant matrix $V$, define
\[
 L_{j,S}(V)(x):=
 \begin{cases}
 L_{j,\{\nu\in\mathcal I_j:\,R+2^{-j}\nu\subseteq3S\}}(V)(x),&j\ge k(S),\\
 0,&j<k(S).
 \end{cases}
\]
Put
\[
 V:=V_{3S},\qquad b_S:=\left[\fint_{3S}
 \left(\sum_{j\in J}|V\vec g_j(y)|^q\right)^{r/q}\dd y\right]^{1/r}.
\]
For fixed $j\in J$ and $\nu\in\Z^n$, the cubes $R+2^{-j}\nu$,
$R\in\D_j$, are pairwise disjoint.
By \eqref{eq:mesh-power} with exponent $q$ and \eqref{eq:first-shifts},
\begin{equation}\label{eq:stop-local}
 \begin{aligned}
 \int_S\sum_{j\in J}L_{j,S}(V)(x)^q\dd x
 &\lesssim\sum_{j\in J}\sum_{\nu\in\mathcal I_j}a_{j\nu}^q\int_{3S}|V\vec g_j(y)|^q\dd y\\
 &\lesssim\int_{3S}\sum_{j\in J}|V\vec g_j(y)|^q\dd y\lesssim |S|b_S^q.
 \end{aligned}
\end{equation}
If $b_S=0$, the localized sum vanishes. Otherwise, let
\[
 \begin{aligned}
 E_S:={}&\left\{x\in S:\sum_{j\in J}L_{j,S}(V)(x)^q>K^qb_S^q\right\}\\
 &{}\cup\left\{x\in S:\mathcal M\left(\mathbf1_{3S}
 \left(\sum_{j\in J}|V\vec g_j|^q\right)^{r/q}\right)(x)>K^rb_S^r\right\}.
 \end{aligned}
\]
By \eqref{eq:stop-local} and the weak $(1,1)$ inequality for $\mathcal M$,
$|E_S|\lesssim(K^{-q}+K^{-r})|S|\le |S|/4$ for $K$ sufficiently large.
Let $\mathcal C(S)$ consist of the maximal dyadic $T\subset S$ with
$|T\cap E_S|>|T|/2$. Then
\[
 E_S\subseteq\bigcup_{T\in\mathcal C(S)}T\quad\text{a.e.},\qquad
 \sum_{T\in\mathcal C(S)}|T|\le2|E_S|\le |S|/2.
\]
For $T\in\mathcal C(S)$, choose $x_T\in T^{(1)}\setminus E_S$.
For $x\in T$, constancy on $T^{(1)}$ gives
\[
 \sum_{j<k(T)}L_{j,S}(V)(x)^q
 =\sum_{j<k(T)}L_{j,S}(V)(x_T)^q\le K^qb_S^q.
\]
For $j\ge k(T)$, let $R\in\D_j$ be the cube containing $x$.
For $i\in\mathbb N_0$, put
\[
 \mathcal I_{j,i}(R):=
 \left\{\nu\in\mathcal I_j:
 \begin{array}{l}
 R+2^{-j}\nu\subseteq 3S\setminus 3T,\\
 2^i\ell(T)\le\operatorname{dist}_\infty(R+2^{-j}\nu,T)<2^{i+1}\ell(T)
 \end{array}\right\}.
\]
For each $\nu\in\mathcal I_{j,i}(R)$, we have
$1+|\nu|\asymp2^{j-k(T)+i}$ and $R+2^{-j}\nu\subseteq C2^iT$.
By \eqref{eq:mesh-power}, \eqref{eq:first-shifts} and the maximal estimate at $x_T$,
\begin{equation}\label{eq:stop-tail}
 \begin{aligned}
 L_{j,\mathcal I_{j,i}(R)}(V)(x)
 &\lesssim 2^{-(j-k(T)+i)D}
 \left[2^{jn}\int_{3S\cap C2^iT}
 \left(\sum_{h\in J}|V\vec g_h(y)|^q\right)^{r/q}\dd y\right]^{1/r}\\
 &\lesssim 2^{-(j-k(T)+i)(D-n/r)}b_S .
 \end{aligned}
\end{equation}
Since $\sum_{h,i\ge0}2^{-q(h+i)(D-n/r)}<\infty$, factoring
$W^{1/p}(x)=W^{1/p}(x)V^{-1}V$ in the preceding terms yields
\[
 \mathbf1_S\sum_{j\in J}L_{j,S}(W^{1/p})^q
 \le C\mathbf1_S\|W^{1/p}V_{3S}^{-1}\|^q b_S^q
 +\sum_{T\in\mathcal C(S)}\mathbf1_T\sum_{j\in J}L_{j,T}(W^{1/p})^q.
\]
Fix $k_0\le\min J$. Starting with each $S\in\D_{k_0}$, apply the preceding
inequality recursively to each $T\in\mathcal C(S)$. Since $k(T)\ge k(S)+1$
and $L_{j,T}=0$ for $j<k(T)$, the last sum vanishes once all its
cubes satisfy $k(T)>\max J$. The resulting family $\mathcal S$ is
$1/2$-sparse, since $\sum_{T\in\mathcal C(S)}|T|\le |S|/2$.
For $\tau=q/p$, we have
\[
 b_S^q\|W^{1/p}V_{3S}^{-1}\|^q
 \le\left(b_S^p\sum_{i=1}^N|W^{1/p}V_{3S}^{-1}\vec e_i|^p\right)^\tau .
\]
Thus, summing over the initial cubes, we obtain
\[
 \sum_{S\in\D_{k_0}}\mathbf1_S\sum_{j\in J}L_{j,S}(W^{1/p})^q
 \lesssim\sum_{S\in\mathcal S}\mathbf1_S
 \left(b_S^p\sum_{i=1}^N|W^{1/p}V_{3S}^{-1}\vec e_i|^p\right)^\tau .
\]
By the reducing property and the $\mathcal A_p$ condition,
\[
 \int_S\sum_{i=1}^N|W^{1/p}(x)V_{3S}^{-1}\vec e_i|^p\dd x\lesssim |S|,
 \qquad b_S^p\lesssim [W]_{\mathcal A_p}\left(\fint_{3S}F(y)^r\dd y\right)^{p/r}.
\]
The sets $S\setminus\bigcup_{T\in\mathcal C(S)}T$ are disjoint and have
measure at least $|S|/2$. Since $p/r>1$,
\[
 \sum_{S\in\mathcal S}|S|b_S^p\lesssim [W]_{\mathcal A_p}\int_{\rn}\mathcal M(F^r)(x)^{p/r}\dd x
 \lesssim [W]_{\mathcal A_p}\|F\|_{L^p}^p.
\]
For $S,T\in\mathcal S$ with $T\subseteq S$ and measurable $E\subseteq T$
with $|E|\ge |T|/2$, \eqref{eq:direction-lower} gives
\[
 b_S^p\int_E\sum_{i=1}^N|W^{1/p}(x)V_{3S}^{-1}\vec e_i|^p\dd x
 \ge\frac{b_S^p}{2[W]_{\mathcal A_p}}\int_T\sum_{i=1}^N|W^{1/p}(x)V_{3S}^{-1}\vec e_i|^p\dd x.
\]
Thus, by Lemma~\ref{lem:sparse-synthesis} with $c_0=1/2$ and the preceding estimates,
\[
 \begin{aligned}
 &\left\|\sum_{S\in\mathcal S}\mathbf1_S
 \left(b_S^p\sum_{i=1}^N|W^{1/p}V_{3S}^{-1}\vec e_i|^p\right)^\tau
 \right\|_{L^{1/\tau}}\\
 &\quad\lesssim [W]_{\mathcal A_p}^{1-\tau}\left(\sum_{S\in\mathcal S}b_S^p
 \int_S\sum_{i=1}^N|W^{1/p}(x)V_{3S}^{-1}\vec e_i|^p\dd x\right)^\tau\\
 &\quad\lesssim [W]_{\mathcal A_p}^{1-\tau}\left(\sum_{S\in\mathcal S}|S|b_S^p\right)^\tau
 \lesssim [W]_{\mathcal A_p}^{1-\tau}\left([W]_{\mathcal A_p}\|F\|_{L^p}^p\right)^\tau=[W]_{\mathcal A_p}\|F\|_{L^p}^q.
 \end{aligned}
\]
Letting $k_0\to-\infty$ gives \eqref{eq:first-group-cost} by monotone
convergence. This proves \eqref{eq:q-small-target} when $s>n/p$.

\par\smallskip
\noindent\textbf{Step 3.}
It remains to treat $s=n/p$. Fix $C_*$ as in Lemma~\ref{lem:large-pair-sparse}.
For $j\in J$ and $l\in\mathbb N_0$, put
\[
 \mathcal L_{jl}:=\Lambda_l\setminus\mathcal I_j
 =\{\nu\in\Lambda_l:a_{j\nu}>2^{-l(n/p+\varepsilon)}\}.
\]
For the large pairs, we prove \eqref{eq:large-total} by applying
Lemma~\ref{lem:sparse-synthesis} to the families in Lemma~\ref{lem:large-pair-sparse}.
Fix $m_0\in\mathbb N_0$. For $R\in\D_j$, put
\[
 \mathcal I_R:=\{\nu\in\Z^n\setminus\mathcal I_j:(R,R+2^{-j}\nu)
 \text{ is a large pair corresponding to }m_0\}.
\]
By \eqref{eq:mesh-power} with $r=p$, for $x\in R$,
\begin{equation}\label{eq:large-pointwise}
 L_{j,\mathcal I_R}(W^{1/p}(x))(x)^q\lesssim
 \left(\sum_{\nu\in\mathcal I_R}a_{j\nu}^p
 \fint_{R+2^{-j}\nu}|W^{1/p}(x)\vec g_j(y)|^p\dd y\right)^\tau .
\end{equation}
Changing the order of integration and writing $R_\nu:=Q-2^{-j}\nu$, we get
\begin{equation}\label{eq:large-reindex}
 \begin{aligned}
 &\sum_{j\in J}\sum_{R\in\D_j}\int_R\sum_{\nu\in\mathcal I_R}a_{j\nu}^p
 \fint_{R+2^{-j}\nu}|W^{1/p}(x)\vec g_j(y)|^p\dd y\dd x\\
 &\quad=\sum_{j\in J}\sum_{Q\in\D_j}\int_Q\sum_{l\ge0}
 \sum_{\substack{\nu\in\Lambda_l\\\nu\in\mathcal I_{R_\nu}}}
 a_{j\nu}^p\frac{w_{\vec g_j(y)}(R_\nu)}{|Q|}\dd y .
 \end{aligned}
\end{equation}
Fix $j\in J$, $l\ge0$ and $y\in Q\in\D_j$ with $\vec v:=\vec g_j(y)\ne0$.
For $\nu\in\Lambda_l$, put
\[
 b_\nu:=\frac{w_{\vec v}(R_\nu)}{C_1 [W]_{\mathcal A_p}2^{ln}|Q|w_{\vec v}(y)}.
\]
Since the cubes $R_\nu$ are pairwise disjoint and contained in
$C2^lQ$, the $A_1$ condition gives, for almost every such $y$,
\[
 \sum_{\nu\in\Lambda_l}b_\nu
 \le \frac{w_{\vec v}(C2^lQ)}{C_1 [W]_{\mathcal A_p}2^{ln}|Q|w_{\vec v}(y)}\lesssim1.
\]
For each pair $(R_\nu,Q)$ with $2^{-m_0-1}<d(R_\nu,Q)\le2^{-m_0}$, we also have
\[
 b_\nu\le d(R_\nu,Q)\le\min\{2^{-m_0},2^{-cl/[W]_{\mathcal A_p}}\}.
\]
Let $\delta:=\min\{1,p/u\}$.
Restricting the sums to the shifts in \eqref{eq:large-reindex} and using
H\"older's inequality for $u>p$ and the embedding
$\ell^u\hookrightarrow\ell^p$ for $u\le p$, we have
\[
 \sum_\nu a_{j\nu}^p b_\nu
 \le\|\{a_{j\nu}\}_{\nu\in\Lambda_l}\|_{\ell^u}^p
 (\sup_\nu b_\nu)^\delta\left(\sum_\nu b_\nu\right)^{1-\delta}
 \lesssim 2^{-ln}H_{jl}^p\,2^{-m_0\delta/2}2^{-c\delta l/(2[W]_{\mathcal A_p})} .
\]
Since $w_{\vec g_j(y)}(y)=|W^{1/p}(y)\vec g_j(y)|^p$,
the left-hand side of \eqref{eq:large-reindex} is bounded by
\[
 C [W]_{\mathcal A_p}2^{-m_0\delta/2}
 \left(\sup_{j\in J}\sum_{l\ge0}H_{jl}^p2^{-c\delta l/(2[W]_{\mathcal A_p})}\right)
 \int_{\rn}\sum_{j\in J}|W^{1/p}(y)\vec g_j(y)|^p\dd y.
\]
By Lemma~\ref{lem:kernel-annuli} and $q<p$,
\[
 \sum_{j\in J}|W^{1/p}\vec g_j|^p\le F^p,\qquad
 \sum_{l\ge0}H_{jl}^p2^{-c\delta l/(2[W]_{\mathcal A_p})}
 \lesssim\begin{cases}
 (1-2^{-c\delta/(2[W]_{\mathcal A_p})})^{-1}\lesssim [W]_{\mathcal A_p},&t=\infty,\\
 (\sum_{l\ge0}H_{jl}^q)^{p/q}\lesssim1,&t=q.
 \end{cases}
\]
By \eqref{eq:direction-lower}, the sum in parentheses in
\eqref{eq:large-pointwise} satisfies the mass condition of
Lemma~\ref{lem:sparse-synthesis} with $c_0=1/2$.
Applying \eqref{eq:mass-synthesis-tl} to each sparse family in Lemma~\ref{lem:large-pair-sparse}
and summing over $m_0$, we obtain
\begin{equation}\label{eq:large-total}
 \begin{aligned}
 &\sum_{m_0\ge0}\left\|\sum_{j\in J}\sum_{R\in\D_j}\mathbf1_R
 L_{j,\mathcal I_R}(W^{1/p})^q\right\|_{L^{1/\tau}}\\
 &\quad\lesssim [W]_{\mathcal A_p}^{1-\tau}\sum_{m_0\ge0}(1+m_0)2^{-m_0\delta\tau/2}
 \begin{cases}
 [W]_{\mathcal A_p}^{2\tau}\|F\|_{L^p}^q,&t=\infty,\\
 [W]_{\mathcal A_p}^\tau\|F\|_{L^p}^q,&t=q
 \end{cases}
 \lesssim [W]_{\mathcal A_p}^{q\theta}\|F\|_{L^p}^q.
 \end{aligned}
\end{equation}

\noindent\textbf{Step 4.}
We now estimate the contribution of the small pairs with $\nu\in\mathcal L_{jl}$.
For $u\le q$, the embedding $\ell^u\hookrightarrow\ell^q$ gives
$\sum_{\nu\in\mathcal L_{jl}}a_{j\nu}^q\lesssim2^{-lnq/p}$.
For $u>q$, Lemma~\ref{lem:kernel-annuli} gives
\[
 \sum_{\nu\in\mathcal L_{jl}}a_{j\nu}^q
 \le 2^{l(n/p+\varepsilon)(u-q)}
       \sum_{\nu\in\Lambda_l}a_{j\nu}^u
 \lesssim 2^{-l[nq/p-\varepsilon(u-q)]}.
\]
Thus in both cases, the sum is $O(2^{-\kappa l})$ with
$\kappa:=n\tau-\varepsilon(u-q)_+>0$.
For $j\in J$ and $x\in\rn$, let
\[
 \mathcal I_{jl}(x):=\{\nu\in\mathcal L_{jl}:
 (Q_j(x),Q_j(x)+2^{-j}\nu)\text{ is a small pair}\}.
\]
Put $\mathcal B_l(x):=\sum_{j\in J}L_{j,\mathcal I_{jl}(x)}(W^{1/p}(x))(x)^q$.
We claim that
\begin{equation}\label{eq:tl-small-target}
 \|\mathcal B_l\|_{L^{1/\tau}}\lesssim [W]_{\mathcal A_p}2^{-\kappa l}(1+l)^{1-\tau}\|F\|_{L^p}^q.
\end{equation}
For $G\ge0$ with $\|G\|_{L^{1/(1-\tau)}}=1$, \eqref{eq:mesh-power} with $r=q$ gives
\begin{equation}\label{eq:small-pair-test}
 \int_{\rn} \mathcal B_l(x)G(x)\dd x\lesssim\sum_{j\in J}\sum_{\nu\in\mathcal L_{jl}}a_{j\nu}^q
 \sum_{\substack{Q\in\D_j,\ R=Q-2^{-j}\nu\\(R,Q)\ {\rm small}}}
 \int_Q\left(\fint_R w_{\vec g_j(y)}(x)^\tau G(x)\dd x\right)\dd y.
\end{equation}
For each small pair $(R,Q)$ in \eqref{eq:small-pair-test},
$d(R,Q)\le2^{-m_0}<C_*2^{-ln}$. Thus, for almost every $y\in Q$,
\[
 \fint_R w_{\vec g_j(y)}(x)\dd x\le C_1 [W]_{\mathcal A_p}2^{ln}d(R,Q)|W^{1/p}(y)\vec g_j(y)|^p
 \lesssim [W]_{\mathcal A_p}|W^{1/p}(y)\vec g_j(y)|^p.
\]
With $\rho=1+c/[W]_{\mathcal A_p}$ as in \eqref{eq:direction} and $a:=(\rho/\tau)'$, we have
\[
 \begin{aligned}
 \fint_R w_{\vec g_j(y)}(x)^\tau G(x)\dd x
 &\le\left(\fint_R w_{\vec g_j(y)}(x)^\rho\dd x\right)^{\tau/\rho}
 \left(\fint_R G(x)^a\dd x\right)^{1/a}\\
 &\lesssim [W]_{\mathcal A_p}^\tau |W^{1/p}(y)\vec g_j(y)|^q\left(\fint_R G(x)^a\dd x\right)^{1/a}.
 \end{aligned}
\]
After dropping the small-pair indicator, put
\[
 B_{j\nu}:=\int_{\rn}|W^{1/p}(y)\vec g_j(y)|^q
 \left(\fint_{Q_j(y)-2^{-j}\nu}G(x)^a\dd x\right)^{1/a}\dd y.
\]
For fixed $l$ and each $j$, choose $\nu_j\in\Lambda_l$ maximizing $B_{j\nu}$.
By \eqref{eq:small-pair-test} and the bound for $\sum_{\nu\in\mathcal L_{jl}}a_{j\nu}^q$,
\[
 \int_{\rn}\mathcal B_l(x)G(x)\dd x\lesssim [W]_{\mathcal A_p}^\tau\sum_{j\in J}\sum_{\nu\in\mathcal L_{jl}}a_{j\nu}^q B_{j\nu}
 \lesssim [W]_{\mathcal A_p}^\tau 2^{-\kappa l}\sum_{j\in J}B_{j\nu_j}.
\]
Let $\nu:=(\nu_j)_{j\in J}$ and let $\mathcal M_\nu$ be as in Lemma~\ref{lem:tl-shift-max}.
Since $\sum_{j\in J}|W^{1/p}\vec g_j|^q=F^q$,
\begin{equation}\label{eq:small-shift-test}
 \sum_{j\in J}B_{j\nu_j}\le\int_{\rn}F(y)^q(\mathcal M_\nu G^a)(y)^{1/a}\dd y
 \le\|F\|_{L^p}^q\|(\mathcal M_\nu G^a)^{1/a}\|_{L^{1/(1-\tau)}}.
\end{equation}
Taking $r:=1/[a(1-\tau)]$, we have
\[
 r-1=\frac{\tau(\rho-1)}{\rho(1-\tau)}\asymp [W]_{\mathcal A_p}^{-1},\qquad
 \|G^a\|_{L^r}^r=1.
\]
By Lemma~\ref{lem:tl-shift-max},
\[
 \|(\mathcal M_\nu G^a)^{1/a}\|_{L^{1/(1-\tau)}}
 =\|\mathcal M_\nu G^a\|_{L^r}^{1/a}
 \lesssim [[W]_{\mathcal A_p}(1+l)]^{1-\tau}.
\]
Thus \eqref{eq:small-shift-test} and duality in $L^{1/\tau}$ give
\eqref{eq:tl-small-target}. Since $\kappa>0$,
\[
 \sum_{l\ge0}\|\mathcal B_l\|_{L^{1/\tau}}
 \lesssim [W]_{\mathcal A_p}^{\tau+1-\tau}\|F\|_{L^p}^q\sum_{l\ge0}2^{-\kappa l}(1+l)^{1-\tau}
 \lesssim [W]_{\mathcal A_p}\|F\|_{L^p}^q.
\]
Taking $V=W^{1/p}(x)$ in \eqref{eq:mesh-split} and combining the preceding bound with \eqref{eq:first-group-cost}
and \eqref{eq:large-total} proves \eqref{eq:q-small-target}.
Taking the $q$th root and applying Lemma~\ref{lem:finite-window} completes the proof.
\end{proof}

\begin{corollary}\label{cor:small-q-extrap}
Let $1<p<\infty$, $W\in\mathcal A_p$, $0<q<1$, $q/(1-q)\leq u\le\infty$
and $\alpha\in\R$. If $m\in L^\infty(\rn)$ and
$\mathcal K_u^{n/q-n/u,q}[m]<\infty$, then, for every $\vec f\in\dot F_p^{\alpha,q}(W)$,
\[
 \|T_m \vec f\|_{\dot F_p^{\alpha,q}(W)}
 \lesssim [W]_{\mathcal A_p}^{1/q}\mathcal K_u^{n/q-n/u,q}[m]
 \|\vec f\|_{\dot F_p^{\alpha,q}(W)} .
\]
\end{corollary}
\begin{proof}
By homogeneity, we may suppose that $\mathcal K_u^{n/q-n/u,q}[m]=1$.
Let $J$ and $\vec g_j$ be as in the proof of Proposition~\ref{prop:mass-small-u}.
By \eqref{eq:q-small-target} with $p=1$, for every $V\in\mathcal A_1$,
\[
 \|\{K_j*\vec g_j\}_{j\in J}\|_{L^1(V;\ell^q)}
 \lesssim [V]_{\mathcal A_1}^{1/q}\|\{\vec g_j\}_{j\in J}\|_{L^1(V;\ell^q)}.
\]
The assertion follows by applying Lemma~\ref{lem:list-extrapolation}
with $p_0=1$ and $\theta=1/q$, followed by Lemma~\ref{lem:finite-window}.
\end{proof}

\section{Boundedness for \texorpdfstring{$1<p<\infty$ with $(u=\infty,\ q\ge1)$ or $q>p$}{1 < p < infinity with (u infinite, q >= 1) or q > p}}\label{sec:large}
In this section, we prove the upper estimates in Theorem~\ref{th:weight}
for $1<p<\infty$ when either $u=\infty$ and $1\le q\le\infty$, or
$0<u<\infty$ and $p<q\le\infty$.

\subsection{The case \texorpdfstring{$u=\infty$}{u infinite}}
\begin{proposition}\label{th:quant-uniform}
Let $1<p<\infty$, $1\le q\le\infty$, $\alpha\in\R$ and $W\in\mathcal A_p$.
Suppose that $m\in L^\infty(\rn)$ and $\mathcal K_\infty^{n,1}[m]<\infty$.
Put $\beta(p,q):=\max\{1/q,(1-1/q)/(p-1)\}$. Then for every
$\vec f\in\dot F_p^{\alpha,q}(W)$,
\[
 \|T_m \vec f\|_{\dot F_p^{\alpha,q}(W)}
 \lesssim [W]_{\mathcal A_p}^{\beta(p,q)}\mathcal K_\infty^{n,1}[m]
 \|\vec f\|_{\dot F_p^{\alpha,q}(W)}.
\]
\end{proposition}
\begin{proof}
By homogeneity, we may assume $\mathcal K_\infty^{n,1}[m]=1$.
Let $I\subset\Z$ be finite and nonempty. Denote by $C_q$ the norm of
$\{\vec v_j\}_{j\in I}\mapsto\{K_j*\vec v_j\}_{j\in I}$ on $L^p(W;\ell^q)$.
For the annuli $B_l$ in Definition~\ref{def:herz}, put
$c_{jl}:=2^{ln}\|k_j\|_{L^\infty(B_l)}$.
Then by the definition of the Herz norm, we obtain
\begin{equation}\label{eq:sec5-ball}
 \begin{aligned}
 |K_j(z)|&\le 2^{jn}\sum_{l\ge0}\|k_j\|_{L^\infty(B_l)}\mathbf1_{B_l}(2^jz)
 \le\sum_{l\ge0}2^{(j-l)n}c_{jl}\mathbf1_{B(0,2^{l+1-j})}(z)\\
 &\lesssim\sum_{l\ge0}c_{jl}
 \frac{\mathbf1_{B(0,2^{l+1-j})}(z)}{|B(0,2^{l+1-j})|},
 \end{aligned}
\end{equation}
and
\[
 \sup_{j\in I}\sum_{l\ge0}c_{jl}\le\mathcal K_\infty^{n,1}[m]=1.
\]

\par\smallskip
\noindent\textbf{Case 1.} $q=\infty$. Put
\[
 H(y):=\max_{j\in I}|W^{1/p}(y)\vec v_j(y)|,\qquad
 \mathcal M_W\vec v(x):=\sup_{Q\ni x}\fint_Q|W^{1/p}(x)\vec v(y)|\dd y.
\]
For the standard basis $\{\vec e_i\}_{i=1}^N$ of $\mathbb C^N$,
\[
 |W^{1/p}(x)\vec v_j(y)|
 \le H(y)\sum_{i=1}^N|W^{1/p}(x)W^{-1/p}(y)\vec e_i|.
\]
By \eqref{eq:sec5-ball} and \cite[(3.7)]{KSG},
\[
 \left\|\max_{j\in I}|W^{1/p}(K_j*\vec v_j)|\right\|_{L^p}
 \lesssim\sum_{i=1}^N\|\mathcal M_W(W^{-1/p}\vec e_i H)\|_{L^p}
 \lesssim [W]_{\mathcal A_p}^{1/(p-1)}\|H\|_{L^p}.
\]

\par\smallskip
\noindent\textbf{Case 2.} $q=1$. Since $K_j^*(z):=\overline{K_j(-z)}$
also satisfies \eqref{eq:sec5-ball}, duality between $L^p(W;\ell^1)$
and $L^{p'}(\widetilde W;\ell^\infty)$ and Case~1 give
\[
 C_1\lesssim [\widetilde W]_{\mathcal A_{p'}}^{1/(p'-1)}
 \asymp [W]_{\mathcal A_p},\qquad \widetilde W=W^{-1/(p-1)}.
\]

\par\smallskip
\noindent\textbf{Case 3.} $q=p$. Applying \cite[Lemma~6.1 (i)]{BGX}
to $k_j$, $\vec v_j(2^{-j}\cdot)$ and $W(2^{-j}\cdot)$, and using
$[W(2^{-j}\cdot)]_{\mathcal A_p}=[W]_{\mathcal A_p}$, we obtain
\[
 \sum_{j\in I}\|K_j*\vec v_j\|_{L^p(W)}^p
 \lesssim [W]_{\mathcal A_p}\sum_{j\in I}\|k_j\|_{K_\infty^{n,1}}^p\|\vec v_j\|_{L^p(W)}^p
 \le [W]_{\mathcal A_p}\sum_{j\in I}\|\vec v_j\|_{L^p(W)}^p.
\]
For $\vec h=(\vec h_j)_{j\in I}$, put
\[
 \mathcal T_W\vec h:=\{W^{1/p}[K_j*(W^{-1/p}\vec h_j)]\}_{j\in I}.
\]
Since $\vec h_j:=W^{1/p}\vec v_j$ gives
$\|\vec h\|_{L^p(\ell^q)}=\|\vec v\|_{L^p(W;\ell^q)}$, we have
$C_q=\|\mathcal T_W\|_{L^p(\ell^q)\to L^p(\ell^q)}$.
Applying the Riesz--Thorin interpolation theorem for mixed norms
\cite[Theorem~2, p.~316]{BP} to $\mathcal T_W$, with counting measure
on $I$ and the Euclidean norm on $\mathbb C^N$, we obtain for
$1<q<p$ and $p<q<\infty$, respectively,
\[
 \begin{aligned}
 C_q&\leq C_1^{1-\lambda}C_p^\lambda
 \lesssim [W]_{\mathcal A_p}^{1-\lambda+\lambda/p}=[W]_{\mathcal A_p}^{1/q},
 &&\frac1q=1-\lambda+\frac{\lambda}{p},\\
 C_q&\leq C_p^{1-\lambda}C_\infty^\lambda
 \lesssim [W]_{\mathcal A_p}^{(1-\lambda)/p+\lambda/(p-1)}
 =[W]_{\mathcal A_p}^{(1-1/q)/(p-1)},
 &&\frac1q=\frac{1-\lambda}{p}.
 \end{aligned}
\]
Taking $\vec v_j:=2^{j\alpha}\phi_j*\vec f$ and applying
Lemma~\ref{lem:finite-window} completes the proof.
\end{proof}

\subsection{Localized estimates for \texorpdfstring{$u<\infty$}{finite u}}
Let $1<p<\infty$, $0<u<\infty$ and $W\in\mathcal A_p$.
To prove Propositions~\ref{prop:banach-mass} and~\ref{prop:infty-band},
we first estimate the contribution of cubes with small directional mass
ratios and then establish a sparse decomposition for the remaining
cubes at large distances.

Fix $j\in\Z$. For $i,k\in\Z^n$, we have $Q_{j,k}=Q_{j,i}+2^{-j}(k-i)$.
For each $l\ge1$, let $a^{(l)}_\nu\ge0$ satisfy
$\|\{a^{(l)}_\nu\}_{\nu\in\Z^n}\|_{\ell^u}\le2^{-ln}$.
For $F\ge0$ and $x\in Q_{j,i}$, define
\begin{equation}\label{eq:localized-operator}
 T_{jl}F(x):=\sum_{k\in\Z^n} a^{(l)}_{i-k}
 \fint_{Q_{j,k}}\|W^{1/p}(x)W^{-1/p}(y)\|F(y)\dd y,
\end{equation}
where $a^{(l)}_{i-k}=0$ unless
\[
 (Q_{j,i}\times Q_{j,k})\cap
 \{(x,y)\in\rn\times\rn:2^{l-j-1}\le|x-y|<2^{l-j}\}\ne\varnothing.
\]
The coefficients may depend on $j$.
Fix a sufficiently large integer $d$ depending only on $n$.
For $R\in\D$ and $l>d+2$, put
\begin{equation}\label{eq:directional-mass-ratio}
 c_l(R):=\sup_{\vec v\ne0}\frac{w_{\vec v}(R)}{w_{\vec v}(2^{l-d}R)},
 \qquad w_{\vec v}(x):=|W^{1/p}(x)\vec v|^p.
\end{equation}
\begin{lemma}\label{lem:one-level}
Let $1<p<\infty$, $0<u<\infty$, $W\in\mathcal A_p$ and $j\in\Z$.
Let $T_{jl}$ be as in \eqref{eq:localized-operator}, with nonnegative coefficients
satisfying $\|a^{(l)}\|_{\ell^u}\le2^{-ln}$ for each $l>d+2$.
Let $d$ and $c_l(R)$ be as in \eqref{eq:directional-mass-ratio}.
Let $0<b\le1$. For each $l>d+2$, let
\[
 \mathcal E_l\subseteq\{R\in\D_j^{\,0}:c_l(R)\le b\},
 \qquad E_l:=\bigcup_{R\in\mathcal E_l}R.
\]
There exists $\epsilon>0$, depending only on $n,p,N,u$, such that for every nonnegative $F\in L^p(\rn)$,
\[
 \left\|\sum_{l>d+2}\mathbf1_{E_l}T_{jl}F\right\|_{L^p}
 \lesssim [W]_{\mathcal A_p}^{2/p}b^\epsilon\|F\|_{L^p},\qquad
 \|\mathbf1_{E_l}T_{jl}F\|_{L^p}\lesssim [W]_{\mathcal A_p}^{1/p}b^\epsilon\|F\|_{L^p} .
\]
\end{lemma}
\begin{proof}
We follow \cite[Theorem~2.15~(i)]{BGX}. For $F,H\ge0$ with
$\|F\|_{L^p}=\|H\|_{L^{p'}}=1$, it suffices to prove, uniformly in $M>L+d+2$,
\[
 \sum_{d+2<l\le M-L}\int_{E_l}T_{jl}F(x)H(x)\dd x
 \lesssim [W]_{\mathcal A_p}^{2/p}b^\epsilon,
\]
where $L$ is a sufficiently large fixed integer.

\par\smallskip
\noindent\textbf{Step 1.} For $a^{(l)}_{i-k}>0$, we seek a least common
ancestor $P$ in a translated dyadic grid such that
\[
 Q_{j,i}\cup Q_{j,k}\subseteq P,\qquad
 \ell(P)\asymp2^{l-j},\qquad 2^{l-d}Q_{j,i}\subseteq P.
\]
Choose $\omega$ uniformly in $\{0,\ldots,2^M-1\}^n$ once for all $l$.
Here $\mathbb P$ and $\mathbb E_\omega$ denote the uniform probability
measure and the corresponding expectation, respectively. Put
\[
 \D_\omega:=\D^{\,0}+2^{-j}\omega,\qquad
 \partial\D_\omega(s):=\bigcup_{\substack{Q\in\D_\omega\\\ell(Q)=2^{s-j}}}\partial Q,
 \qquad 0\le s\le M.
\]
Since $\mathbb P\{\omega_a\equiv b\pmod{2^s}\}=2^{-s}$ for
$1\le a\le n$ and $0\le b<2^s$,
\[
 \mathbb P\{\operatorname{dist}(Q_{j,i},\partial\D_\omega(s))\le t2^{-j}\}
 \le n(2\lceil t\rceil+2)2^{-s},\qquad t\ge0.
\]
Let $P$ be the least common ancestor of $Q_{j,i},Q_{j,k}$ in $\D_\omega$,
with $\ell(P):=\infty$ if none exists. Since
$a^{(l)}_{i-k}>0$ implies $\sqrt n\,\ell(P)\ge2^{l-j-1}$, we have
\[
 \begin{aligned}
 \mathbb P\{\ell(P)>2^{l+L-j}\}
 &\le\mathbb P\{\operatorname{dist}(Q_{j,i},\partial\D_\omega(l+L))\le2^{l-j}\}
 \lesssim2^{-L},\\
 \mathbb P\{\ell(P)\le2^{l+L-j},\ 2^{l-d}Q_{j,i}\nsubseteq P\}
 &\lesssim\sum_{s=l-C_n}^{l+L}(1+2^{l-d})2^{-s}\lesssim2^{-d}.
 \end{aligned}
\]
Choosing $L$ and $d$ sufficiently large, we obtain
\begin{equation}\label{eq:sec5-retain}
 \mathbb P\{\ell(P)\le2^{l+L-j},\ 2^{l-d}Q_{j,i}\subseteq P\}
 \ge1-C_n(2^{-L}+2^{-d})\ge1/2.
\end{equation}
Consequently,
\[
 a^{(l)}_{i-k}\le 2\,\mathbb E_\omega\!\left[
 a^{(l)}_{i-k}\mathbf1_{\{\ell(P)\le2^{l+L-j},\ 2^{l-d}Q_{j,i}\subseteq P\}}\right].
\]
By positivity, it suffices to retain these pairs and obtain a bound uniform in $\omega$.

\par\smallskip
\noindent\textbf{Step 2.} Fix $\omega\in\{0,\ldots,2^M-1\}^n$. Put $r:=\min\{p,p'\}$ and
\[
 (U,f,g):=
 \begin{cases}
 (W,F,H),&p\le2,\\
 (\widetilde W,H,F),&p>2.
 \end{cases}
\]
For $p>2$, we interchange $x$ and $y$, since
\begin{equation}\label{eq:sec5-transpose}
 \|W^{1/p}(x)W^{-1/p}(y)\|
 =\|\widetilde W^{1/p'}(y)\widetilde W^{-1/p'}(x)\|.
\end{equation}
In either case $[U]_{\mathcal A_r}^{1/r}\asymp [W]_{\mathcal A_p}^{1/p}$.
Put
\[
 d_{ik}:=2^{ln}\begin{cases}a^{(l)}_{i-k},&p\le2,\\
 a^{(l)}_{k-i},&p>2.\end{cases}
\]
Then
\[
 \sup_i\|\{d_{ik}\}_k\|_{\ell^u}\le1,\qquad
 \sup_k\|\{d_{ik}\}_i\|_{\ell^u}\le1.
\]
Let $V_P$ be a reducing operator for $U$ on $P$. For $Q_{j,i},Q_{j,k}\subset P$, put
\[
 B_i:=\frac{\int_{Q_{j,i}}\|U^{1/r}(x)V_P^{-1}\|^r\dd x}
             {\int_P\|U^{1/r}(x)V_P^{-1}\|^r\dd x},\qquad
 C_k:=\frac{\int_{Q_{j,k}}\|V_P U^{-1/r}(y)\|^{r'}\dd y}
             {\int_P\|V_P U^{-1/r}(y)\|^{r'}\dd y}.
\]
By \eqref{eq:direction} applied to the columns of $U^{1/r}V_P^{-1}$,
\[
 B_i\lesssim (|Q_{j,i}|/|P|)^{c/[U]_{\mathcal A_r}}\lesssim 2^{-cl/[U]_{\mathcal A_r}}.
\]
For $R\in\mathcal E_l$, $2^{l-d}R\subseteq P$ and any nonzero constant matrix $V$,
\[
 \frac{\int_R\|W^{1/p}(x)V\|^p\dd x}{\int_P\|W^{1/p}(x)V\|^p\dd x}
 \lesssim\frac{\sum_{a=1}^N w_{V\vec e_a}(R)}
 {\sum_{a=1}^N w_{V\vec e_a}(2^{l-d}R)}\le b .
\]
Let $P_1,P_2$ be distinct children of $P$ and let $\mathcal P$ consist
of the retained pairs $(i,k)$ with $Q_{j,i}\subseteq P_1$, $Q_{j,k}\subseteq P_2$
and $Q_{j,i}\in\mathcal E_l$ for $p\le2$ or $Q_{j,k}\in\mathcal E_l$ for $p>2$.
Since $\|V_PW^{1/p}\|=\|W^{1/p}V_P^*\|$, the preceding estimate gives
\[
 \begin{cases}
 B_i\lesssim b,&p\le2,\quad V=V_P^{-1},\\
 C_k\lesssim b,&p>2,\quad V=V_P^*.
 \end{cases}
\]
Put $v:=\max\{1,2u/r'\}$. For each $k$, H\"older's inequality gives
\[
 \sum_{i:(i,k)\in\mathcal P} B_i d_{ik}^{r'/2}
 \le\|\{B_i\}_{i:(i,k)\in\mathcal P}\|_{\ell^{v'}}
 \|\{d_{ik}^{r'/2}\}_i\|_{\ell^v}
 \le\left(\sup_{i:(i,k)\in\mathcal P}B_i\right)^{1/v}.
\]
Since $\sum_i B_i=\sum_k C_k=1$ on $P$, summing first in $i$ or first
in $k$ yields
\[
 \sum_{(i,k)\in\mathcal P} B_i C_k d_{ik}^{r'/2}
 \le\min\left\{\sup_{(i,k)\in\mathcal P}B_i^{1/v},
               \sup_{(i,k)\in\mathcal P}C_k^{1/v}\right\}
 \lesssim\min\{2^{-cl/[U]_{\mathcal A_r}},b^{1/v}\}.
\]
Using $\min\{s,t\}\le(st)^{1/2}$, we obtain
\begin{equation}\label{eq:sec5-massfactor}
 \left(\sum_{(i,k)\in\mathcal P}B_iC_k d_{ik}^{r'/2}\right)^{1/r'}
 \lesssim b^\epsilon 2^{-cl/[U]_{\mathcal A_r}},\qquad \epsilon:=1/(2vr').
\end{equation}

\par\smallskip
\noindent\textbf{Step 3.} We prove \eqref{eq:sec5-increment} with a
nonnegative difference $\Delta(P)$ satisfying $\sum_P\Delta(P)\le2$
over the distinct cubes of the translated grid under consideration.
For each $Q_{j,i}$ and each ancestor $P$, put
\[
 \lambda_i:=\int_{Q_{j,i}}(f(x)^r+g(x)^{r'})\dd x,\qquad
 \lambda(P):=\sum_{Q_{j,i}\subseteq P}\lambda_i,\qquad
 \sum_{i\in\Z^n}\lambda_i=2.
\]
By H\"older's inequality, the reducing property and \eqref{eq:dual-average},
\[
 \begin{aligned}
 \int_{Q_{j,i}}\|U^{1/r}(x)V_P^{-1}\|g(x)\dd x
 &\lesssim (|P|B_i)^{1/r}\lambda_i^{1/r'},\\
 \int_{Q_{j,k}}\|V_PU^{-1/r}(y)\|f(y)\dd y
 &\lesssim [U]_{\mathcal A_r}^{1/r}(|P|C_k)^{1/r'}\lambda_k^{1/r}.
 \end{aligned}
\]
Since $|P|\asymp2^{ln}|Q_{j,k}|$ and
\[
 \|U^{1/r}(x)U^{-1/r}(y)\|
 \le\|U^{1/r}(x)V_P^{-1}\|\|V_PU^{-1/r}(y)\|,
\]
we obtain
\begin{equation}\label{eq:sec5-pair-integral}
 \begin{aligned}
 &\sum_{(i,k)\in\mathcal P}\frac{d_{ik}}{2^{ln}|Q_{j,k}|}
 \int_{Q_{j,i}}\int_{Q_{j,k}}\|U^{1/r}(x)U^{-1/r}(y)\|f(y)g(x)\dd y\dd x\\
 &\quad\lesssim [W]_{\mathcal A_p}^{1/p}\sum_{(i,k)\in\mathcal P}
 d_{ik}B_i^{1/r}C_k^{1/r'}\lambda_i^{1/r'}\lambda_k^{1/r}.
 \end{aligned}
\end{equation}
Applying H\"older's inequality first in $k$ and then in $i$ gives
\begin{equation}\label{eq:sec5-two-factors}
 \begin{aligned}
 &\sum_{(i,k)\in\mathcal P}d_{ik} B_i^{1/r}C_k^{1/r'}\lambda_i^{1/r'}\lambda_k^{1/r}\\
 &\le\sum_{Q_{j,i}\subseteq P_1}
 \left(B_i\sum_{k:(i,k)\in\mathcal P}C_k d_{ik}^{r'/2}\right)^{1/r'}
 B_i^{1/r-1/r'}\lambda_i^{1/r'}
 \left(\sum_{Q_{j,k}\subseteq P_2}d_{ik}^{r/2}\lambda_k\right)^{1/r}\\
 &\le\left(\sum_{(i,k)\in\mathcal P}B_iC_kd_{ik}^{r'/2}\right)^{1/r'}
 \left[\sum_{Q_{j,i}\subseteq P_1}\lambda_i
 \left(\sum_{Q_{j,k}\subseteq P_2}d_{ik}^{r/2}\lambda_k\right)^{r'/r}\right]^{1/r'}.
 \end{aligned}
\end{equation}
Here $1/r-1/r'\ge0$ and $\sum_i B_i=1$, with the sum over $Q_{j,i}\subseteq P$.
To estimate the second factor, choose $\sigma$ by
$2/\sigma+r/\max\{r,2u\}=2$ and put
\[
 E(P):=\lambda(P)^{1-\sigma}\sum_{Q_{j,i}\subseteq P}\lambda_i^\sigma,\qquad
 \Delta(P):=\sum_{T\in{\rm ch}(P)}E(T)-E(P),
\]
where $E(P):=0$ if $\lambda(P)=0$. Since $E(Q_{j,i})=\lambda_i$,
the sum of $\Delta(P)$ telescopes from the largest cubes down to
generation $j$. For $\lambda(P)>0$,
\[
 \Delta(P)=\sum_{T\in{\rm ch}(P)}
 [1-(\lambda(T)/\lambda(P))^{\sigma-1}]E(T)
 \gtrsim\frac{\lambda(P_2)E(P_1)+\lambda(P_1)E(P_2)}{\lambda(P)}.
\]
Since $\|\{(2^{ln}a^{(l)}_\nu)^{r/2}\}_\nu\|_{\ell^{\max\{1,2u/r\}}}\le1$
and $E(P_a)\le\lambda(P_a)$, Young's convolution inequality and $1<\sigma\le2$ give
\[
 \sum_{\substack{Q_{j,i}\subseteq P_1\\Q_{j,k}\subseteq P_2}}d_{ik}^{r/2}\lambda_i\lambda_k
 \le\prod_{a=1}^2\left(\sum_{Q_{j,i}\subseteq P_a}\lambda_i^\sigma\right)^{1/\sigma}
 \le\prod_{a=1}^2[\lambda(P_a)E(P_a)]^{1/2}
 \lesssim\lambda(P)\Delta(P).
\]
Since $d_{ik}\le1$ and $r'/r\ge1$, we obtain
\begin{equation}\label{eq:sec5-increment}
 \left[\sum_{Q_{j,i}\subseteq P_1}\lambda_i
 \left(\sum_{Q_{j,k}\subseteq P_2}d_{ik}^{r/2}\lambda_k\right)^{r'/r}\right]^{1/r'}
 \le\lambda(P)^{1/r-1/r'}
 \left(\sum_{\substack{Q_{j,i}\subseteq P_1\\Q_{j,k}\subseteq P_2}}
 d_{ik}^{r/2}\lambda_i\lambda_k\right)^{1/r'}
 \lesssim\lambda(P)^{1/r}\Delta(P)^{1/r'}.
\end{equation}

\par\smallskip
\noindent\textbf{Step 4.} Summing \eqref{eq:sec5-pair-integral} over distinct
children of $P$ and applying \eqref{eq:sec5-retain}, \eqref{eq:sec5-massfactor},
\eqref{eq:sec5-two-factors} and \eqref{eq:sec5-increment}, we obtain
\[
 \sum_{d+2<l\le M-L}\int_{E_l}T_{jl}F(x)H(x)\dd x
 \lesssim [W]_{\mathcal A_p}^{1/p}b^\epsilon\,
 \mathbb E_\omega\left[\sum_{l,P}2^{-cl/[U]_{\mathcal A_r}}\lambda(P)^{1/r}\Delta(P)^{1/r'}\right].
\]
Since $|\log_2(2^j\ell(P))-l|\le C_n+L$ and $\lambda_i$ does not depend on $l$, we have
\[
 \begin{aligned}
 \sum_{l,P}\Delta(P)
 &\lesssim\sum_{2^{-j}<\ell(P)\le2^{M-j}}\Delta(P)
 =\sum_i E(Q_{j,i})-\sum_{\ell(P)=2^{M-j}}E(P)\le2,\\
 \sup_l\sum_{P:\,\ell(P)\asymp2^{l-j}}\lambda(P)
 &\lesssim\sup_{0\le s\le M}\sum_{\ell(P)=2^{s-j}}\lambda(P)=2.
 \end{aligned}
\]
By H\"older's inequality,
\[
 \sum_{l,P}2^{-cl/[U]_{\mathcal A_r}}\lambda(P)^{1/r}\Delta(P)^{1/r'}
 \le\left(\sum_{l,P}2^{-crl/[U]_{\mathcal A_r}}\lambda(P)\right)^{1/r}
 \left(\sum_{l,P}\Delta(P)\right)^{1/r'}
 \lesssim [U]_{\mathcal A_r}^{1/r}\asymp [W]_{\mathcal A_p}^{1/p}.
\]
For fixed $l$, we have
\[
 \left(\sum_{P:\,\ell(P)\asymp2^{l-j}}2^{-crl/[U]_{\mathcal A_r}}\lambda(P)\right)^{1/r}
 \lesssim 2^{-cl/[U]_{\mathcal A_r}}\le1.
\]
The bounds are uniform in $\omega$. Letting $M\to\infty$ and applying
monotone convergence and duality completes the proof.
\end{proof}

\begin{lemma}\label{lem:mass-selection}
Let $1<p<\infty$, $W\in\mathcal A_p$ and $m\in\mathbb N_0$.
Let $d$ and $c_l(R)$ be as in \eqref{eq:directional-mass-ratio}.
Denote by $\mathcal R_m$ the family of all
$R\in\D$ for which there exists $l>d+2$ satisfying
\begin{equation}\label{eq:mass-selection}
 2^{-m-1}<c_l(R)\le2^{-m},\qquad l\ge C_2(1+m+\log_2 [W]_{\mathcal A_p}).
\end{equation}
For $C_2$ sufficiently large, $\mathcal R_m$ is the disjoint union of
at most $C(1+m)$ families satisfying the covering condition of
Lemma~\ref{lem:sparse-synthesis}.
\end{lemma}
\begin{proof}
As in Lemma~\ref{lem:large-pair-sparse}, choose $D\asymp1+m$ and put
\[
 \mathcal S_a:=\{R\in\mathcal R_m:k(R)\equiv a\pmod D\},
 \qquad a\in\{0,\ldots,D-1\}.
\]
Fix $S\in\mathcal S_a$ and write $\mathcal C(S)=\{R_i\}_i$.
We show that $\sum_i|R_i|\le |S|/2$.
For each $i$, choose $l_i$ satisfying \eqref{eq:mass-selection} for $R_i$
and put $R_i^*:=2^{l_i-d}R_i$. As $k(R_i)-k(S)\in D\mathbb N$,
\[
 |R_i|=2^{-n[k(R_i)-k(S)]}|S|\le2^{-nD}|S|.
\]

Let $I:=\{i:\ell(R_i^*)\ge4\ell(S)\}$. For $i\in I$, $S\subseteq R_i^*$.
By \eqref{eq:mass-pack-tl},
\[
 \sum_{i\in I}|R_i|\le2^{-nD}|S|\# I
 \le 2^{m+1-nD}|S|\sum_{i\in I}\sup_{\vec v\ne0}
 \frac{w_{\vec v}(R_i)}{w_{\vec v}(S)}\le |S|/8
\]
if $D$ is sufficiently large. For $i\notin I$, we have $R_i^*\subseteq10S$.
Fix $\eta>0$ and put
\[
 J:=\left\{i\notin I:\fint_{R_i^*}w_{\vec v}(x)\dd x
 <\eta\fint_{10S}w_{\vec v}(x)\dd x
 \text{ for some }\vec v\text{ with }|V_{10S}\vec v|=1\right\}.
\]
For $i\in J$, H\"older's inequality and the reducing property yield
\[
 1\le\left(\fint_{R_i^*}\|V_{10S}W^{-1/p}(x)\|^{p'}\dd x\right)^{1/p'}
 \left(\fint_{R_i^*}w_{\vec v}(x)\dd x\right)^{1/p}
 \lesssim\eta^{1/p}\left(\fint_{R_i^*}\|V_{10S}W^{-1/p}(x)\|^{p'}\dd x\right)^{1/p'}.
\]
By the weak $(1,1)$ estimate for $\mathcal M$ and \eqref{eq:dual-average},
\[
 \sum_{i\in J}|R_i|\le\left|\bigcup_{i\in J}R_i^*\right|
 \lesssim\eta^{1/(p-1)}\int_{10S}\|V_{10S}W^{-1/p}(x)\|^{p'}\dd x
 \lesssim(\eta [W]_{\mathcal A_p})^{1/(p-1)}|S|\le |S|/8
\]
if $\eta:=c_0/[W]_{\mathcal A_p}$ with $c_0$ sufficiently small.
For $i\notin I\cup J$, by homogeneity in $\vec v$,
\[
 \sup_{\vec v\ne0}\frac{w_{\vec v}(R_i)}{w_{\vec v}(10S)}
 \ge c_{l_i}(R_i)\eta\frac{|R_i^*|}{|10S|}
 \gtrsim 2^{-m}\eta\,2^{n(l_i-d)}\frac{|R_i|}{|S|}.
\]
Thus \eqref{eq:mass-pack-tl} and \eqref{eq:mass-selection} give
\[
 \sum_{i\notin I\cup J}|R_i|
 \lesssim [W]_{\mathcal A_p}2^{m+nd-nC_2(1+m+\log_2 [W]_{\mathcal A_p})}|S|\le |S|/4
\]
for $C_2$ sufficiently large. Hence
\[
 \sum_i|R_i|=\sum_{i\in I}|R_i|+\sum_{i\in J}|R_i|
 +\sum_{i\notin I\cup J}|R_i|\le |S|/2.\qedhere
\]
\end{proof}

\begin{proposition}\label{prop:banach-mass}
Let $1<p,q<\infty$, $0<u<\infty$, $\alpha\in\R$ and $W\in\mathcal A_p$.
Suppose that $m\in L^\infty(\rn)$ and $\mathcal K_u^{n,\infty}[m]<\infty$.
With $\beta(p,q)$ as in Proposition~\ref{th:quant-uniform}, we have
for every $\vec f\in\dot F_p^{\alpha,q}(W)$,
\[
 \|T_m\vec f\|_{\dot F_p^{\alpha,q}(W)}
 \lesssim [W]_{\mathcal A_p}^{1/p+\beta(p,q)}\mathcal K_u^{n,\infty}[m]
 \|\vec f\|_{\dot F_p^{\alpha,q}(W)}.
\]
\end{proposition}
\begin{proof}
By homogeneity, we may suppose that $\mathcal K_u^{n,\infty}[m]=1$.
Let $I\subset\Z$ be finite and nonempty. For $1<q<p$, we prove
\begin{equation}\label{eq:sec5-list}
 \|\{K_j*\vec g_j\}_{j\in I}\|_{L^p(W;\ell^q)}
 \lesssim [W]_{\mathcal A_p}^{1/p+1/q}\|\{\vec g_j\}_{j\in I}\|_{L^p(W;\ell^q)}
\end{equation}
for arbitrary $\vec g_j\in L^p(W)$. For $l>d+2$, define
\[
 a^{(l)}_{i-k}:=C^{-1}a_{j,k-i}
 \mathbf1_{\{(Q_{j,i}\times Q_{j,k})\cap\Omega_{jl}\ne\varnothing\}},\qquad
 \Omega_{jl}:=\{(x,y):2^{l-j-1}\le |x-y|<2^{l-j}\},
\]
Since $1+|i-k|_\infty\asymp2^l$ whenever $(Q_{j,i}\times Q_{j,k})\cap\Omega_{jl}\ne\varnothing$,
Lemma~\ref{lem:kernel-annuli} gives, for $C$ sufficiently large,
\[
 \|a^{(l)}\|_{\ell^u}\le2^{-ln},\qquad
 |K_j(x-y)|\mathbf1_{\Omega_{jl}}(x,y)
 \le C\,a^{(l)}_{i-k}/|Q_{j,k}|,\qquad (x,y)\in Q_{j,i}\times Q_{j,k}.
\]

\par\smallskip
\noindent\textbf{Step 1.} Fix $m\in\mathbb N_0$ and $R=Q_{j,i}\in\mathcal R_m\cap\D^{\,0}_j$.
Let $\mathcal L_m(R)$ consist of the $l>d+2$ satisfying \eqref{eq:mass-selection}.
For $x\in R$, put
\[
 L_R(x):=\sum_{l\in\mathcal L_m(R)}\sum_{k\in\Z^n}a^{(l)}_{i-k}
 \fint_{Q_{j,k}}|W^{1/p}(x)\vec g_j(y)|\dd y.
\]
For any cube $T\subseteq R$ and measurable $E\subseteq T$ with $|E|\ge |T|/2$,
Minkowski's inequality and \eqref{eq:dual-average} give
\[
 \begin{aligned}
 \|L_R\|_{L^p(T)}
 &\lesssim |T|^{1/p}\sum_{l\in\mathcal L_m(R)}\sum_{k\in\Z^n}a^{(l)}_{i-k}
 \fint_{Q_{j,k}}|V_T\vec g_j(y)|\dd y\\
 &\le |T|^{1/p}\fint_E\|V_TW^{-1/p}(x)\|L_R(x)\dd x
 \lesssim [W]_{\mathcal A_p}^{1/p}\|L_R\|_{L^p(E)}.
 \end{aligned}
\]
Consequently,
\[
 \int_E L_R(x)^p\dd x
 \gtrsim\frac{1}{[W]_{\mathcal A_p}}\int_T L_R(x)^p\dd x.
\]
For each family $\mathcal S$ in Lemma~\ref{lem:mass-selection}, restricted
to $k(R)\in I$, Lemma~\ref{lem:sparse-synthesis} with $f_R=L_R^p$
and $\tau=q/p$ gives
\[
 \left\|\left(\sum_{R\in\mathcal S}\mathbf1_R L_R^q\right)^{1/q}\right\|_{L^p}
 \lesssim [W]_{\mathcal A_p}^{1/q-1/p}\left(\sum_{R\in\mathcal S}\int_R L_R(x)^p\dd x\right)^{1/p}.
\]
By Lemma~\ref{lem:one-level} with $b=2^{-m}$ and $\ell^q\hookrightarrow\ell^p$,
\[
 \left(\sum_{R\in\mathcal S}\int_R L_R(x)^p\dd x\right)^{1/p}
 \lesssim [W]_{\mathcal A_p}^{2/p}2^{-\epsilon m}\left(\sum_{j\in I}\|\vec g_j\|_{L^p(W)}^p\right)^{1/p}
 \le [W]_{\mathcal A_p}^{2/p}2^{-\epsilon m}\|\{\vec g_j\}_{j\in I}\|_{L^p(W;\ell^q)}.
\]
Summing over the families in Lemma~\ref{lem:mass-selection} and then over $m$, we obtain
\[
 \begin{aligned}
 &\sum_{m\ge0}\left\|\left(\sum_{j\in I}\sum_{R\in\mathcal R_m\cap\D_j^{\,0}}
 \mathbf1_R L_R^q\right)^{1/q}\right\|_{L^p}\\
 &\quad\lesssim [W]_{\mathcal A_p}^{1/q-1/p+2/p}
 \sum_{m\ge0}(1+m)2^{-\epsilon m}\|\{\vec g_j\}_{j\in I}\|_{L^p(W;\ell^q)}
 \lesssim [W]_{\mathcal A_p}^{1/p+1/q}\|\{\vec g_j\}_{j\in I}\|_{L^p(W;\ell^q)}.
 \end{aligned}
\]

\par\smallskip
\noindent\textbf{Step 2.} For $j\in I$ and $l>d+2$, put
\[
 E_{jl}:=\rn\setminus
 \bigcup_{m\ge0}\ \bigcup_{\substack{R\in\mathcal R_m\cap\D_j^{\,0}\\
 l\in\mathcal L_m(R)}}R.
\]
For $0\le l\le d+2$, put $E_{jl}:=\rn$. Since $\sup_{j\in I}\|k_j\|_{L^\infty}\lesssim1$,
we may use the ball averages
\[
 T_{jl}F(x):=\fint_{B(x,2^{l-j})}
 \|W^{1/p}(x)W^{-1/p}(y)\|F(y)\dd y,\qquad 0\le l\le d+2.
\]
For $l\in\mathbb N_0$ and $1\le q\le p$, define
\[
 C_l(q):=\sup_{\|\{f_j\}_{j\in I}\|_{L^p(\ell^q)}=1}
 \left\|\{\mathbf1_{E_{jl}}T_{jl}f_j\}_{j\in I}\right\|_{L^p(\ell^q)}.
\]
By \eqref{eq:sec5-transpose} and $a^{(l)}_{i-k}\le2^{-ln}$ for $l>d+2$,
we have, for $H\ge0$,
\[
 T_{jl}^*(\mathbf1_{E_{jl}}H)(y)\lesssim
 \fint_{B(y,C_n2^{l-j})}\|\widetilde W^{1/p'}(y)\widetilde W^{-1/p'}(x)\|H(x)\dd x
 \lesssim\sum_{a=1}^N \mathcal M_{\widetilde W}(\widetilde W^{-1/p'}\vec e_a H)(y).
\]
By duality and Case~1 of Proposition~\ref{th:quant-uniform},
\[
 C_l(1)\lesssim [\widetilde W]_{\mathcal A_{p'}}^{1/(p'-1)}
 \asymp [W]_{\mathcal A_p}.
\]

Put $L:=2C_2(1+\log_2[W]_{\mathcal A_p})$. For $l>L$ and
$R\in\D_j^{\,0}$ with $R\subseteq E_{jl}$ and $2^{-m-1}<c_l(R)\le2^{-m}$, we have
\[
 l<C_2(1+m+\log_2[W]_{\mathcal A_p})=C_2m+L/2
 \quad\Longrightarrow\quad m>l/(2C_2).
\]
Hence
\[
 c_l(R)\le 2^{-l/(2C_2)},\qquad
 C_l(p)\lesssim [W]_{\mathcal A_p}^{1/p}2^{-\epsilon l/(2C_2)}
\]
by the single annulus estimate in Lemma~\ref{lem:one-level}.
For $l\le L$, we have $C_l(p)\lesssim [W]_{\mathcal A_p}^{1/p}$.
By \cite[Theorem~2, p.~316]{BP}, with $1/q=1-\lambda+\lambda/p$ and $0<\lambda<1$,
\[
 \sum_{l\ge0}C_l(q)
 \le\sum_{l\ge0}C_l(1)^{1-\lambda}C_l(p)^\lambda
 \lesssim [W]_{\mathcal A_p}^{1/q}\left(1+L+\sum_{l>L}2^{-\lambda\epsilon l/(2C_2)}\right)
 \lesssim [W]_{\mathcal A_p}^{1/q+1/p}.
\]
This proves \eqref{eq:sec5-list}. For $q>p$, apply \eqref{eq:sec5-list}
to the adjoint kernels at $(p',q')$ with weight $\widetilde W$.
By duality the exponent is
\[
 \frac{1/p'+1/q'}{p-1}=\frac1p+\frac{1-1/q}{p-1}.
\]
Lemma~\ref{lem:finite-window} now gives the result for $q\ne p$.
For $q=p$, the assertion follows from \cite[Theorem~2.15~(i)]{BGX}.
\end{proof}

\subsection{The case \texorpdfstring{$p<q\le\infty$ with $u<\infty$}{p < q <= infinity with finite u}}
To prove Proposition~\ref{prop:infty-band}, we first establish a maximal
inequality and a local estimate for functions with compact Fourier support.

\begin{lemma}\label{lem:mixed-maximal}
Let $1<p<\infty$, $p/2\le b<p$ and $W\in\mathcal A_p$. Then for every $F\in L^p(\rn)$,
\[
 \left\|\sup_{P\ni x}
 \left(\fint_P\|W^{1/p}(x)W^{-1/p}(y)\|^{p'}\dd y\right)^{1/p'}
  \left(\fint_P |F(y)|^b\dd y\right)^{1/b}\right\|_{L^p_x}
 \lesssim [W]_{\mathcal A_p}^{1/p}\|\mathcal M(|F|^b)^{1/b}\|_{L^p},
\]
with a constant independent of $b$.
\end{lemma}
\begin{proof}
We may assume $F\ge0$. By Lemma~\ref{lem:adjacent-grids}, for each cube
$P$ there is a cube $Q$ in one of $3^n$ dyadic grids such that
\[
 P\subseteq Q,\qquad |Q|\le C_n|P|,\qquad
 \left(\frac{|Q|}{|P|}\right)^{1/p'+1/b}\le C_n^{1/p'+2/p}.
\]
It therefore suffices to consider $P\in\D$ with $|k(P)|\le K$ for a
fixed grid $\D$ and $K\in\mathbb N$, uniformly in $K$.

Starting with each $S\in\D_{-K}$, let $\mathcal C(S)$
consist of the maximal dyadic cubes $T\subsetneq S$ satisfying
\[
 \fint_T\|V_SW^{-1/p}(y)\|^{p'}\dd y>4\fint_S\|V_SW^{-1/p}(y)\|^{p'}\dd y
 \quad\text{or}\quad
 \fint_T F(y)^b\dd y>4\fint_S F(y)^b\dd y .
\]
Repeat on each $T\in\mathcal C(S)$ with $V_T$ in place of $V_S$.
By disjointness, each stopping condition accounts for at most $|S|/4$.
Thus the resulting family $\mathcal S$ satisfies
\[
 \sum_{T\in\mathcal C(S)}|T|\le |S|/4+|S|/4=|S|/2,\qquad
 E_S:=S\setminus\bigcup_{T\in\mathcal C(S)}T,\qquad |E_S|\ge |S|/2.
\]
For $x\in P$, let $S$ be the smallest cube in $\mathcal S$ containing $P$.
Since $P\not\subseteq T$ for all $T\in\mathcal C(S)$, \eqref{eq:dual-average} gives
\[
 \begin{aligned}
 &\left(\fint_P\|W^{1/p}(x)W^{-1/p}(y)\|^{p'}\dd y\right)^{1/p'}
 \left(\fint_P F(y)^b\dd y\right)^{1/b}\\
 &\quad\lesssim\|W^{1/p}(x)V_S^{-1}\|
 \left(\fint_S\|V_SW^{-1/p}(y)\|^{p'}\dd y\right)^{1/p'}
 \left(\fint_S F(y)^b\dd y\right)^{1/b}\\
 &\quad\lesssim [W]_{\mathcal A_p}^{1/p}\|W^{1/p}(x)V_S^{-1}\|
 \left(\fint_S F(y)^b\dd y\right)^{1/b}.
 \end{aligned}
\]
By \eqref{eq:reducing-property} and the disjointness of the sets $E_S$,
\[
 \begin{aligned}
 &\int_{\rn}\sup_{\substack{x\in P\in\D\\|k(P)|\le K}}
 \left(\fint_P\|W^{1/p}(x)W^{-1/p}(y)\|^{p'}\dd y\right)^{p/p'}
 \left(\fint_P F(y)^b\dd y\right)^{p/b}\dd x\\
 &\quad\lesssim [W]_{\mathcal A_p}\sum_{S\in\mathcal S}
 \left(\fint_S F(y)^b\dd y\right)^{p/b}\int_S\|W^{1/p}(x)V_S^{-1}\|^p\dd x\\
 &\quad\lesssim [W]_{\mathcal A_p}\sum_{S\in\mathcal S}\int_{E_S}\mathcal M(F^b)(x)^{p/b}\dd x
 \le [W]_{\mathcal A_p}\|\mathcal M(F^b)\|_{L^{p/b}}^{p/b}.
 \end{aligned}
\]
Letting $K\to\infty$, we obtain the assertion by the monotone convergence theorem.
\end{proof}

\begin{lemma}\label{lem:sec5-density}
Let $j\in\Z$ and $M>n$.
Suppose that $\vec g_j$ is a $\mathbb C^N$-valued Schwartz function with
$\supp\widehat{\vec g_j}\subset B(0,3\cdot2^j)$.
There exists $\delta>0$, depending only on $n,M$, such that if
$E\subseteq\rn$ is measurable and $|Q\setminus E|\le\delta |Q|$
for every $Q\in\D_j$, then for every constant matrix $V$,
\[
 |V\vec g_j(x)|\lesssim\eta_{j,M}*(\mathbf1_E|V\vec g_j|)(x),\qquad x\in\rn.
\]
\end{lemma}
\begin{proof}
Since $\sup_{z\in Q}\eta_{j,M}(x-z)\lesssim\inf_{z\in Q}\eta_{j,M}(x-z)$ for $Q\in\D_j$,
\[
 \int_{E^c}\eta_{j,M}(x-z)\dd z
 \le\delta\sum_{Q\in\D_j}|Q|\sup_{z\in Q}\eta_{j,M}(x-z)
 \lesssim\delta\int_{\rn}\eta_{j,M}(x-z)\dd z\lesssim\delta.
\]
Since $\max\{|x-z|,|z-y|\}\ge |x-y|/2$, we have
\[
 \begin{aligned}
 \int_{E^c}\eta_{j,M}(x-z)\eta_{j,M}(z-y)\dd z
 &\lesssim\eta_{j,M}(x-y)\int_{E^c}[\eta_{j,M}(x-z)+\eta_{j,M}(z-y)]\dd z\\
 &\lesssim\delta\eta_{j,M}(x-y).
 \end{aligned}
\]
By Lemma~\ref{lem:local-submean} with $r=1$ and $D=M$, and Fubini's theorem,
\[
 \begin{aligned}
 \eta_{j,M}*|V\vec g_j|
 &\le\eta_{j,M}*(\mathbf1_E|V\vec g_j|)
 +C\eta_{j,M}*(\mathbf1_{E^c}(\eta_{j,M}*|V\vec g_j|))\\
 &\le\eta_{j,M}*(\mathbf1_E|V\vec g_j|)+C'\delta\,\eta_{j,M}*|V\vec g_j|.
 \end{aligned}
\]
Choosing $C'\delta\le1/2$, we obtain
\[
 |V\vec g_j|\lesssim\eta_{j,M}*|V\vec g_j|
 \le2\eta_{j,M}*(\mathbf1_E|V\vec g_j|).\qedhere
\]
\end{proof}

\begin{proposition}\label{prop:infty-band}
Let $1<p<\infty$, $p<q\le\infty$, $0<u<\infty$, $\alpha\in\R$
and $W\in\mathcal A_p$. Suppose that $m\in L^\infty(\rn)$ and
$\mathcal K_u^{n,\infty}[m]<\infty$. Then for every
$\vec f\in\dot F_p^{\alpha,q}(W)$,
\[
 \|T_m \vec f\|_{\dot F_p^{\alpha,q}(W)}
 \lesssim [W]_{\mathcal A_p}^{2/p}\mathcal K_u^{n,\infty}[m]
 \|\vec f\|_{\dot F_p^{\alpha,q}(W)} .
\]

\end{proposition}
\begin{proof}
We first prove the estimate for $q=\infty$.
By homogeneity, we may suppose that
$\mathcal K_u^{n,\infty}[m]=1$. Let $I\subset\Z$ be finite and nonempty.
For $j\in I$, let $\vec g_j$ be a $\mathbb C^N$-valued Schwartz function
with $\supp\widehat{\vec g_j}\subset B(0,3\cdot2^j)$, and put
\[
 F(x):=\max_{j\in I}|W^{1/p}(x)\vec g_j(x)|.
\]
We shall prove that
\begin{equation}\label{eq:sec5-sup}
 \left\|\max_{j\in I}|W^{1/p}(K_j*\vec g_j)|\right\|_{L^p}
 \lesssim [W]_{\mathcal A_p}^{2/p}\|F\|_{L^p}.
\end{equation}
For the dual weight $\widetilde W=W^{-1/(p-1)}$, the ratio in
\eqref{eq:directional-mass-ratio} takes the following form for
$Q\in\D^{\,0}$ and $l>d+2$,
\[
 d_l(Q):=\sup_{\vec v\ne0}
 \frac{\int_Q|W^{-1/p}(y)\vec v|^{p'}\dd y}
 {\int_{2^{l-d}Q}|W^{-1/p}(y)\vec v|^{p'}\dd y}.
\]
For $m_0\in\mathbb N_0$, let $\mathcal R_{m_0}$ consist of the cubes $Q\in\D^{\,0}$
for which some $l>d+2$ satisfies
\begin{equation}\label{eq:sec5-dual-selection}
 2^{-m_0-1}<d_l(Q)\le2^{-m_0},\qquad
 l\ge C_2(1+m_0+\log_2[\widetilde W]_{\mathcal A_{p'}}).
\end{equation}
Choose $C_3$ so that
\[
 2C_2(1+\log_2[\widetilde W]_{\mathcal A_{p'}})
 \le C_3(1+\log_2[W]_{\mathcal A_p})=:L,\qquad L>d+2.
\]
If $l>L$ and $(Q,l)$ fails to satisfy \eqref{eq:sec5-dual-selection}
for every $m_0\in\mathbb N_0$, choose $m_0$ such that
$2^{-m_0-1}<d_l(Q)\le2^{-m_0}$. Then
\begin{equation}\label{eq:sec5-remainder}
 l<C_2m_0+L/2\quad\Longrightarrow\quad
 m_0>l/(2C_2),\qquad d_l(Q)\le2^{-\gamma l},\quad\gamma:=1/(2C_2).
\end{equation}

\par\smallskip
\noindent\textbf{Step 1.} We construct the sets $E_j$ satisfying
\eqref{eq:sec5-overlap} below. By Lemma~\ref{lem:mass-selection}
applied to $\widetilde W$ at exponent $p'$,
\[
 \mathcal R_{m_0}=\bigcup_{a=1}^{s_{m_0}}\mathcal S_{m_0,a},\qquad
 s_{m_0}\lesssim1+m_0,\qquad
 \sum_{T\in\mathcal C(Q)}|T|\le |Q|/2,\qquad Q\in\mathcal S_{m_0,a},
\]
where $\mathcal C(Q)$ is taken in $\mathcal S_{m_0,a}$.
Fix $M>n+n/u$ and take
$\delta$ as in Lemma~\ref{lem:sec5-density}. Choose $D_0\in\mathbb N$ so that
\[
 D_{m_0}:=D_0+2m_0,\qquad \sum_{m_0\ge0}s_{m_0}2^{-D_{m_0}}\le\delta.
\]
Within each family $\mathcal S_{m_0,a}$, let $N_Q(x)$ count its
strict subcubes of $Q$ containing $x$, as in Lemma~\ref{lem:sparse-synthesis}.
For $j\in I$, put
\[
 I_{j,m_0}:=\bigcup_{Q\in\mathcal R_{m_0}\cap\D_j^{\,0}}Q,
\]
\[
 E_j^c:=\bigcup_{m_0\ge0}\bigcup_{a=1}^{s_{m_0}}
 \bigcup_{Q\in\mathcal S_{m_0,a}\cap\D_j^{\,0}}\{x\in Q:N_Q(x)\ge D_{m_0}\}.
\]
As in Lemma~\ref{lem:sparse-synthesis}, for $Q\in\mathcal S_{m_0,a}$,
\[
 |\{x\in Q:N_Q(x)\ge D_{m_0}\}|\le2^{-D_{m_0}}|Q|.
\]
For fixed $x,m_0,a$, the cubes containing $x$ form a chain. Hence
\[
 \#\{Q\in\mathcal S_{m_0,a}:x\in Q,\ N_Q(x)<D_{m_0}\}\le D_{m_0}.
\]
Since $x$ belongs to exactly one cube of each generation,
\begin{equation}\label{eq:sec5-overlap}
 \begin{aligned}
 |Q\setminus E_j|&\le |Q|\sum_{m_0\ge0}s_{m_0}2^{-D_{m_0}}\le\delta|Q|,
 \qquad Q\in\D_j^{\,0},\\
 \sum_{j\in I}\mathbf1_{E_j\cap I_{j,m_0}}&\le s_{m_0}D_{m_0}\lesssim(1+m_0)D_{m_0}.
 \end{aligned}
\end{equation}
For fixed $x$, apply Lemma~\ref{lem:sec5-density} with $V:=W^{1/p}(x)$.
By Fubini's theorem,
\begin{equation}\label{eq:sec5-smooth}
 \begin{aligned}
 |W^{1/p}(x)(K_j*\vec g_j)(x)|
 &\le\int_{\rn}|K_j(x-z)|\,|V\vec g_j(z)|\dd z\\
 &\lesssim\int_{E_j}(|K_j|*\eta_{j,M})(x-y)|V\vec g_j(y)|\dd y .
 \end{aligned}
\end{equation}
Since $(|K_j|*\eta_{j,M})(z)=2^{jn}(|k_j|*\eta_{0,M})(2^jz)$, put
\[
 \widetilde a_{j\nu}:=\sup_{z\in[-1,1]^n-\nu}(|k_j|*\eta_{0,M})(z).
\]
By \eqref{eq:kernel-samples},
\[
 \widetilde a_{j\nu}\lesssim\sum_{\mu\in\Z^n}a_{j\mu}\eta_{0,M}(\nu-\mu).
\]
For $|l-s|\le2$, we use Young's inequality for $u\ge1$ and the
$u$-triangle inequality for $u<1$. For $|l-s|>2$, we have
$|\nu-\mu|\asymp2^{\max\{l,s\}}$ on $\Lambda_l\times\Lambda_s$.
Thus, by Lemma~\ref{lem:kernel-annuli},
\[
 \left\|\left\{\sum_{\mu\in\Lambda_s}a_{j\mu}\eta_{0,M}(\nu-\mu)
 \right\}_{\nu\in\Lambda_l}\right\|_{\ell^u}
 \lesssim\begin{cases}
 2^{-sn},&|l-s|\le2,\\
 2^{ln/u-M\max\{l,s\}},&|l-s|>2.
 \end{cases}
\]
Since $M>n+n/u$, summing with exponent $\min\{1,u\}$ gives
\begin{equation}\label{eq:sec5-smoothed-annuli}
 \|\{\widetilde a_{j\nu}\}_{\nu\in\Lambda_l}\|_{\ell^u}\lesssim2^{-ln}.
\end{equation}

\par\smallskip
\noindent\textbf{Step 2.} We use the overlap estimate \eqref{eq:sec5-overlap}
to prove \eqref{eq:sec5-selected}. For $j\in I$, $m_0\in\mathbb N_0$ and $H\ge0$, put
\[
 S_{j,m_0}H(x):=\sum_{(Q,l)}\int_Q
 \mathbf1_{\{2^{l-j-1}\le|x-y|<2^{l-j}\}}
 (|K_j|*\eta_{j,M})(x-y)\|W^{1/p}(x)W^{-1/p}(y)\|H(y)\dd y,
\]
where the sum is over $Q\in\D_j^{\,0}$ and $l>d+2$ satisfying
\eqref{eq:sec5-dual-selection} for this $m_0$.
For $x\in Q_{j,i}$ and $y\in Q_{j,k}$ with $2^{l-j-1}\le|x-y|<2^{l-j}$,
\[
 (|K_j|*\eta_{j,M})(x-y)\le2^{jn}\widetilde a_{j,k-i},
 \qquad 1+|k-i|_\infty\asymp2^l.
\]
By Fubini's theorem and \eqref{eq:sec5-transpose}, the adjoint of
$S_{j,m_0}$ is given by
\[
 S_{j,m_0}^*H(y)=\sum_{(Q,l)}\mathbf1_Q(y)
 \int_{2^{l-j-1}\le|x-y|<2^{l-j}}
 (|K_j|*\eta_{j,M})(x-y)
 \|\widetilde W^{1/p'}(y)\widetilde W^{-1/p'}(x)\|H(x)\dd x.
\]
Since $d_l(Q)\le2^{-m_0}$, by \eqref{eq:sec5-smoothed-annuli} and
Lemma~\ref{lem:one-level} applied to $S_{j,m_0}^*$ with $(p',\widetilde W)$
and $b=2^{-m_0}$, we obtain
\[
 \|S_{j,m_0}\|_{L^p\to L^p}=\|S_{j,m_0}^*\|_{L^{p'}\to L^{p'}}
 \lesssim [\widetilde W]_{\mathcal A_{p'}}^{2/p'}2^{-\epsilon m_0}
 \asymp [W]_{\mathcal A_p}^{2/p}2^{-\epsilon m_0}.
\]
By \eqref{eq:sec5-overlap},
\[
 \begin{aligned}
 \left\|\max_{j\in I}S_{j,m_0}(\mathbf1_{E_j}F)\right\|_{L^p}
 &\le\left(\sum_{j\in I}\|S_{j,m_0}(\mathbf1_{E_j\cap I_{j,m_0}}F)\|_{L^p}^p\right)^{1/p}\\
 &\lesssim [W]_{\mathcal A_p}^{2/p}2^{-\epsilon m_0}
 \left(\int_{\rn}F(y)^p\sum_{j\in I}\mathbf1_{E_j\cap I_{j,m_0}}(y)\dd y\right)^{1/p}\\
 &\lesssim [W]_{\mathcal A_p}^{2/p}2^{-\epsilon m_0}[(1+m_0)D_{m_0}]^{1/p}\|F\|_{L^p}.
 \end{aligned}
\]
Since $D_{m_0}=D_0+2m_0$, we obtain
\begin{equation}\label{eq:sec5-selected}
 \left\|\max_{j\in I}\sum_{m_0\ge0} S_{j,m_0}(\mathbf1_{E_j}F)\right\|_{L^p}
 \lesssim [W]_{\mathcal A_p}^{2/p}\|F\|_{L^p}
 \sum_{m_0\ge0}2^{-\epsilon m_0}[(1+m_0)D_{m_0}]^{1/p}
 \lesssim [W]_{\mathcal A_p}^{2/p}\|F\|_{L^p}.
\end{equation}

\par\smallskip
\noindent\textbf{Step 3.} For the remaining terms in \eqref{eq:sec5-smooth},
we may enlarge $E_j$ to $\rn$ by positivity.
Fix $j\in I$, $x\in Q_{j,i}$ and $l\in\mathbb N_0$.
Throughout this step, $Q$ ranges over the cubes $Q_{j,k}$ satisfying
\[
 \begin{cases}
 Q\cap B(x,2^{-j})\ne\varnothing,&l=0,\\
 Q\cap\{y:2^{l-j-1}\le |x-y|<2^{l-j}\}\ne\varnothing,&l\ge1.
 \end{cases}
\]
For $l\le L$, we may include all such cubes by positivity.
For $l>L$, \eqref{eq:sec5-remainder} allows us to restrict the sum to
$d_l(Q)\le2^{-\gamma l}$.
Let $P_0$ be the cube centered at $x$ of side length $C_n2^{l-j}$
such that $Q\cup 2^{l-d}Q\subseteq P_0$ for every such $Q$.
With $\gamma$ and $C_3$ fixed, put $\zeta:=1/\max\{1,u\}$.
For $p/2<b<p$, let
\[
 \frac1r:=\frac1b+\frac1{p'},\qquad
 d_l^*:=\begin{cases}1,&l\le L,\\
 2^{-\gamma l},&l>L.\end{cases}
\]
For a constant matrix $V$ and $s\in\mathbb N_0$, put
\[
 B_s(V):=\left(\fint_{2^sP_0}\|VW^{-1/p}(y)\|^{p'}\dd y\right)^{1/p'}
 \left(\fint_{2^sP_0}F(y)^b\dd y\right)^{1/b}.
\]
Since $\|VW^{-1/p}(y)\|=\|W^{-1/p}(y)V^*\|$, \eqref{eq:sec5-remainder} gives
\[
 \int_Q \|VW^{-1/p}(y)\|^{p'}\dd y
 \lesssim\sum_{i=1}^N\int_Q|W^{-1/p}(y)V^*\vec e_i|^{p'}\dd y
 \lesssim d_l^*\int_{P_0}\|VW^{-1/p}(y)\|^{p'}\dd y.
\]
By $|V\vec g_j(y)|\le\|VW^{-1/p}(y)\|F(y)$ and H\"older's inequality,
\[
 \begin{aligned}
 \frac1{|P_0|}\sum_Q\int_Q |V\vec g_j(y)|^r\dd y
 &\le\fint_{P_0}\|VW^{-1/p}(y)\|^r F(y)^r\dd y\le B_0(V)^r,\\
 \frac1{|P_0|}\int_Q |V\vec g_j(y)|^r\dd y
 &\le\left(\frac1{|P_0|}\int_Q \|VW^{-1/p}(y)\|^{p'}\dd y\right)^{r/p'}
 \left(\fint_{P_0}F(y)^b\dd y\right)^{r/b}\\
 &\lesssim(d_l^*)^{r/p'}B_0(V)^r.
 \end{aligned}
\]
For $Q=Q_{j,k}$, put $a_Q:=2^{ln}\widetilde a_{j,k-i}$. By
\eqref{eq:sec5-smoothed-annuli} and $Q_{j,k}=Q_{j,i}+2^{-j}(k-i)$,
\[
 \|\{a_Q\}_Q\|_{\ell^u}\lesssim1,\qquad
 \sup_{y\in Q}(|K_j|*\eta_{j,M})(x-y)\lesssim\frac{a_Q}{|P_0|}.
\]
H\"older's inequality for $u>1$ and $\ell^u\hookrightarrow\ell^1$ for
$u\le1$ yield
\[
 \begin{aligned}
 &\frac1{|P_0|}\sum_Q a_Q\int_Q |V\vec g_j(y)|^r\dd y\\
 &\quad\lesssim\frac1{|P_0|}
 \left(\sup_Q\int_Q |V\vec g_j(y)|^r\dd y\right)^\zeta
 \left(\sum_Q\int_Q |V\vec g_j(y)|^r\dd y\right)^{1-\zeta}
 \lesssim(d_l^*)^{\zeta r/p'}B_0(V)^r.
 \end{aligned}
\]
Choose $D>n+r$. Applying \eqref{eq:local-submean} on $2P_0$ and
$2^sP_0\setminus 2^{s-1}P_0$ for $s\ge2$, we obtain
\[
 \begin{aligned}
 \sup_{P_0}|V\vec g_j|^r
 &\lesssim 2^{jn}\sum_{s\ge1}2^{-sD}\int_{2^sP_0}|V\vec g_j(y)|^r\dd y\\
 &\lesssim 2^{ln}\sum_{s\ge1}2^{-s(D-n)}B_s(V)^r
 \lesssim 2^{ln}\left(\sum_{s\ge1}2^{-s}B_s(V)\right)^r.
 \end{aligned}
\]
Here the last inequality follows from H\"older's inequality with exponents
$1/r$ and $1/(1-r)$. Since $0<r<1$,
\[
 \begin{aligned}
 \sum_Q\int_Q(|K_j|*\eta_{j,M})(x-y)|V\vec g_j(y)|\dd y
 &\lesssim\frac{(\sup_{P_0}|V\vec g_j|)^{1-r}}{|P_0|}
 \sum_Q a_Q\int_Q |V\vec g_j(y)|^r\dd y\\
 &\lesssim 2^{ln(1/r-1)}(d_l^*)^{\zeta r/p'}
 \left(\sum_{s\ge1}2^{-s}B_s(V)\right)^{1-r}B_0(V)^r\\
 &\lesssim 2^{ln(1/r-1)}(d_l^*)^{\zeta r/p'}\sum_{s\ge0}2^{-s}B_s(V).
 \end{aligned}
\]
Taking $V=W^{1/p}(x)$ and applying Lemmas~\ref{lem:mixed-maximal} and~\ref{lem:hl-norm} with $r=p/b$ in the latter, we have
\[
 \left\|\sup_{j\in I,\,l,s\ge0}B_s(W^{1/p}(\cdot))\right\|_{L^p}
 \lesssim [W]_{\mathcal A_p}^{1/p}\|\mathcal M(F^b)^{1/b}\|_{L^p}\lesssim_b [W]_{\mathcal A_p}^{1/p}\|F\|_{L^p}.
\]
Since $r\to1^-$ as $b\to p^-$, we may now fix $b$ independently of $W$ so that
\[
 0<\eta:=n(1/r-1)=n(1/b-1/p)<\min\{\gamma\zeta r/p',1/(pC_3)\}.
\]
Consequently,
\[
 \sum_{l\ge0}2^{l\eta}(d_l^*)^{\zeta r/p'}
 \le\sum_{l\le L}2^{l\eta}+\sum_{l>L}2^{-l(\gamma\zeta r/p'-\eta)}
 \lesssim [W]_{\mathcal A_p}^{C_3\eta}+1\lesssim [W]_{\mathcal A_p}^{1/p}.
\]
Summing over $l$ and using \eqref{eq:sec5-selected} in \eqref{eq:sec5-smooth},
we obtain \eqref{eq:sec5-sup}.

For $p<q<\infty$, apply \eqref{eq:sec5-sup} to $\{a_j\vec g_j\}_{j\in I}$
for arbitrary $a_j\ge0$. Lemma~\ref{lem:random} with
$F_j=|W^{1/p}(K_j*\vec g_j)|$ and $G_j=|W^{1/p}\vec g_j|$ gives
\[
 \|\{K_j*\vec g_j\}_{j\in I}\|_{L^p(W;\ell^q)}
 \le C [W]_{\mathcal A_p}^{2/p}\|\{\vec g_j\}_{j\in I}\|_{L^p(W;\ell^q)}.
\]
Taking $\vec g_j=2^{j\alpha}\phi_j*\vec f$ and
applying Lemma~\ref{lem:finite-window} gives the assertion.
\end{proof}

\section{The remaining case \texorpdfstring{$0<q<p$}{0 < q < p}}\label{sec:count}
Let $1<p<\infty$, $0<q<p$ and $0<u<\infty$.
For $1<p\le2$, we first prove a positive kernel estimate at $q=1$
in Proposition~\ref{prop:tree}. For $0<q<1$ and $1/q<1+1/u$,
we combine it with Lemma~\ref{prop:small-q-banach-mass} in
Proposition~\ref{prop:count}. Interpolation and extrapolation give
Corollary~\ref{cor:off-diagonal-infima}. The case $1/q\ge1+1/u$
was settled in Corollary~\ref{cor:small-q-extrap}.
\subsection{A packing estimate for intervals of integers}
We shall use the following lemma in the proof of Lemma~\ref{lem:tree-counting}.

\begin{lemma}\label{lem:packing}
Let $\mathcal J$ be a finite indexed family of intervals of
consecutive integers of length at least two. Repetitions are
allowed. Let $d_i\geq0$ for $i\in\Z$ and $M\subset\Z$.
Suppose that each $J\in\mathcal J$ contains an integer $i_J$,
distinct for different $J$, and that
\begin{equation}\label{eq:pack-hyp}
 \#(M\cap J)\geq \#J/2,\qquad
 \sum_{i\in J}d_i\leq C_2\log \#J,\qquad
 d_{i_J}\geq\gamma\log\#J
\end{equation}
for fixed $C_2,\gamma>0$. Then
$\sum_{J\in\mathcal J}\#J\leq C(C_2,\gamma)\#M$.
\end{lemma}
\begin{proof}
Choose a longest interval $J_0$ and fix $0<\beta<1/3$.
Let $\mathcal F:=\{J\in\mathcal J:J\cap J_0\ne\varnothing\}$ and put
\[
\mathcal F_1:=\{J\in\mathcal F:\#J\ge (\#J_0)^\beta\},\qquad
\mathcal F_2:=\mathcal F\setminus\mathcal F_1.
\]
Figure~\ref{fig:interval-packing} illustrates this decomposition.
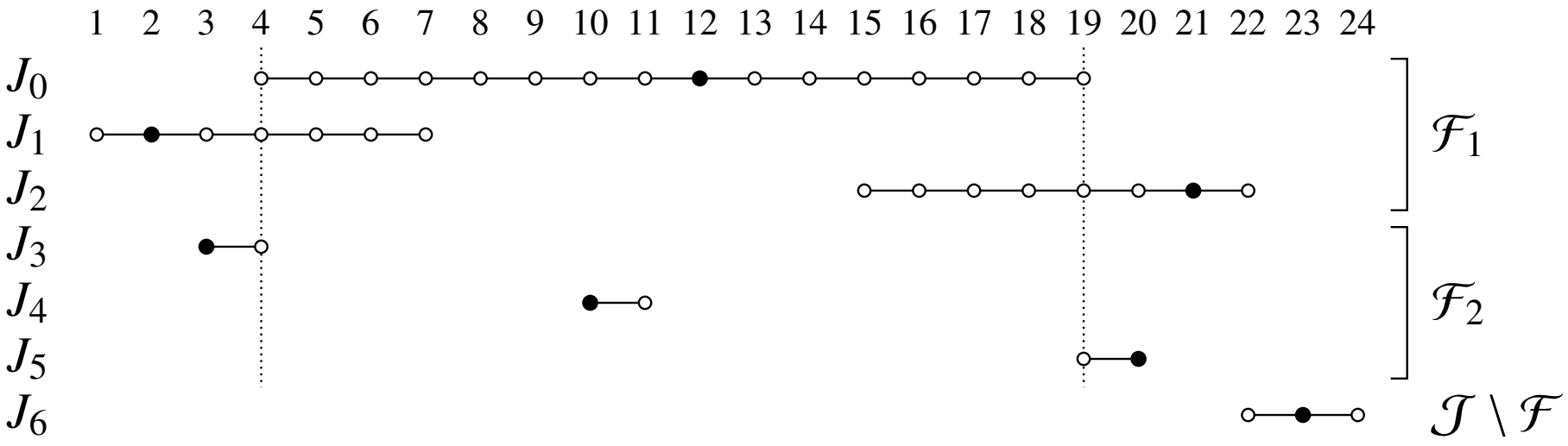
\begin{figure}[H]
\centering
\begin{tikzpicture}[x=.42cm,y=.43cm,font=\small,line width=.45pt]
 \foreach \i in {1,...,24}
   \node[font=\scriptsize] at (\i,1) {$\i$};
 \foreach \i in {4,19}
   \draw[densely dotted] (\i,.55)--(\i,-5.5);
 \foreach \row/\lo/\hi/\pt in {0/4/19/12,1/1/7/2,2/15/22/21,3/3/4/3,4/10/11/10,5/19/20/20,6/22/24/23}{
   \draw (\lo,-\row)--(\hi,-\row);
   \foreach \i in {\lo,...,\hi}
     \draw[fill=white] (\i,-\row) circle (1.35pt);
   \fill (\pt,-\row) circle (1.75pt);
   \node[left] at (.5,-\row) {$J_{\row}$};
 }
 \foreach \top/\bot/\mid/\idx in {.35/-2.35/-1/1,-2.65/-5.35/-4/2}{
   \draw (24.6,\top)--(24.9,\top)--(24.9,\bot)--(24.6,\bot);
   \node[right] at (25,\mid) {$\mathcal F_{\idx}$};
 }
 \node[right] at (25,-6) {$\mathcal J\setminus\mathcal F$};
\end{tikzpicture}
\caption{The first decomposition for $\#J_0=16$ and $\beta=3/10$.
Since $2<16^{3/10}<3$, the intervals meeting $J_0$ belong to $\mathcal F_1$
if they contain at least three integers and to $\mathcal F_2$ otherwise.
The filled dots denote $i_J$. Only $J_6$ remains for the next step.}
\label{fig:interval-packing}
\end{figure}
Since the integers $i_J$ are distinct, \eqref{eq:pack-hyp} gives
\[
\gamma\beta\log(\#J_0)\,\#\{J\in\mathcal F_1:i_J\in J_0\}
\le\sum_{i\in J_0}d_i\le C_2\log(\#J_0).
\]
If $i_J<\min J_0$ for some $J\in\mathcal F_1$, choose such an interval
with $i_J$ minimal. It contains all the integers $i_{J'}<\min J_0$
with $J'\in\mathcal F_1$. Applying \eqref{eq:pack-hyp} to this interval
and arguing similarly for $i_J>\max J_0$, we obtain
\[
\#\mathcal F_1\le 3C_2/(\gamma\beta),\qquad
\sum_{J\in\mathcal F_1}\#J\lesssim \#J_0.
\]
If $J\in\mathcal F_2$ crosses an endpoint of $J_0$, then $i_J$ lies within $(\#J_0)^\beta$ of that endpoint. Otherwise $d_{i_J}\ge\gamma\log2$ and $i_J\in J_0$. Thus
\[
\sum_{J\in\mathcal F_2}\#J\le (\#J_0)^\beta
\left(4((\#J_0)^\beta+1)+\frac{C_2\log(\#J_0)}{\gamma\log2}\right)\lesssim \#J_0.
\]

Repeat this construction on $\mathcal J\setminus\mathcal F$ until no intervals remain.
The family $\mathcal J_0$ of successive longest intervals is pairwise disjoint. Thus
\[
 \sum_{J\in\mathcal J}\#J\lesssim\sum_{J_0\in\mathcal J_0}\#J_0
 \le 2\sum_{J_0\in\mathcal J_0}\#(M\cap J_0)\le 2\#M.\qedhere
\]
\end{proof}

\subsection{Dyadic decomposition and mass estimates}
We first estimate the variation of dyadic averages over $2\kappa$ successive
steps. Until the end of the proof of Proposition~\ref{prop:tree}, marking
refers to the mass $\nu_b$ in Lemma~\ref{lem:window-increments}.

\begin{lemma}\label{lem:window-increments}
Let $\D$ be a dyadic grid, $A\ge2$, $\kappa\in\mathbb N$ and $r>1$ sufficiently
close to $1$ with $r-1\asymp A^{-1}$. Let $H\ge0$ and $\|H\|_{L^r(\rn)}=1$.
For $P\in\D$, put
\[
 \mu(P):=|P|\left(\fint_P H(x)\dd x\right)^r.
\]
For $b\in\kappa\Z$, let
\[
 \mathcal T_b:=\{P\in\D:b\le k(P)\le b+2\kappa\},\qquad
 \nu_b(P):=\sum_{\substack{T\in\D_{b+2\kappa}\\T\subseteq P}}\mu(T),\quad P\in\mathcal T_b.
\]
Then
\begin{equation}
 \nu_b(P)\ge\mu(P),\qquad
 \sum_{b\in \kappa\Z}\sum_{P\in\mathcal T_b}(\nu_b(P)-\mu(P))
 \lesssim \kappa. \label{e:tr4}
\end{equation}
For $S,U\in\mathcal T_b$ with $U\in{\rm ch}(S)$,
we say that the edge $S\to U$ is \emph{marked} if
\[
 \nu_b(U)\ge 2^{-n/2}\nu_b(S).
\]
Then
\begin{equation}
 \sum_{b\in \kappa\Z}\sum_{\substack{S,U\in\mathcal T_b\\ S\to U\ {\rm marked}}}\nu_b(U)\lesssim A+\kappa.
 \label{e:tr5}
\end{equation}
\end{lemma}
\begin{proof}
By Jensen's inequality, $\Delta(P):=\sum_{U\in{\rm ch}(P)}\mu(U)-\mu(P)\ge0$.
For integers $a<b$, we have
\[
 \sum_{a\le k(P)<b}\Delta(P)
 =\sum_{P\in\D_b}\mu(P)-\sum_{P\in\D_a}\mu(P)\le\int_{\rn}H(x)^r\dd x=1.
\]
Thus $\sum_{P\in\D}\Delta(P)\le1$. For $P\in\mathcal T_b$,
\[
 \nu_b(P)-\mu(P)=\sum_{\substack{S\subseteq P\\ k(S)<b+2\kappa}}\Delta(S).
\]
For each $S$, there are at most two choices of $b$ with $b\le k(S)<b+2\kappa$
and at most $2\kappa$ ancestors $P$ in each sum, including $S$. This proves \eqref{e:tr4}.
Choose $2^{-n}<\theta<2^{-n/2}$.
Fix a marked edge $S\to U$. If $\mu(S)=0$, then $\nu_b(S)=0$.
If $\mu(U)<\theta\mu(S)$, then
\[
 \mu(U)\le\theta\nu_b(S)\le\theta 2^{n/2}\nu_b(U),\qquad
 \nu_b(U)\le (1-\theta 2^{n/2})^{-1}(\nu_b(U)-\mu(U)).
\]
Otherwise, for $\mu(S)>0$, put $s_V:=\int_V H(x)\dd x/\int_S H(x)\dd x$
for $V\in{\rm ch}(S)$. Since $r$ is sufficiently close to $1$,
\[
 \theta\le\frac{\mu(U)}{\mu(S)}=2^{n(r-1)}s_U^r,\qquad
 s_U\ge(\theta 2^{n(1-r)})^{1/r}\ge 2^{-n}+c_n.
\]
By Pinsker's inequality \cite[Theorem~7.10]{PW}, with $0\log0:=0$,
\[
 \sum_{V\in{\rm ch}(S)}s_V\log(2^n s_V)
 \ge\frac12\left(\sum_{V\in{\rm ch}(S)}|s_V-2^{-n}|\right)^2
 \ge\frac{c_n^2}{2}.
\]
Since $e^t\ge1+t$ and $r-1\asymp A^{-1}$, we obtain
\[
 \frac{\Delta(S)}{\mu(S)}=\sum_{V\in{\rm ch}(S)}s_V[(2^n s_V)^{r-1}-1]
 \ge (r-1)\sum_{V\in{\rm ch}(S)}s_V\log(2^n s_V)\gtrsim A^{-1}.
\]
Thus $\mu(U)\le 2^{n(r-1)}\mu(S)\lesssim A\Delta(S)$.
Summing both estimates and using \eqref{e:tr4}, we obtain
\[
 \sum_{b\in \kappa\Z}\sum_{\substack{S,U\in\mathcal T_b\\ S\to U\ {\rm marked}}}\nu_b(U)
 \lesssim \kappa+A\sum_{S\in\D}\Delta(S)\lesssim \kappa+A.\qedhere
\]
\end{proof}

We prepare three lemmas for Proposition~\ref{prop:tree}.

\begin{lemma}\label{lem:tree-grid}
Let $0<u<\infty$ and $j\in\Z$. Let
$K_j:\rn\times\rn\to[0,\infty)$ be measurable. On the region
$2^{l-j-1}\le |x-y|_\infty<2^{l-j}$, $l\in\mathbb N$, assume
\[
 K_j(x,y)\leq C2^{(j-l)n}c_{j,l,i-k},
 \qquad \|\{c_{j,l,d}\}_{d\in\mathbb Z^n}\|_{\ell^u}\leq C,
\]
where $x\in Q_{j,i}$, $y\in Q_{j,k}$, $c_{j,l,d}\ge0$ and $C$ is independent of $j,l$.
For $|x-y|_\infty<2^{-j}$, assume $K_j(x,y)\le C2^{jn}$.
Let $\D^{(1)},\ldots,\D^{(3^n)}$ be the dyadic grids of Lemma~\ref{lem:adjacent-grids}.
There exists a measurable map $a_j:\rn\times\rn\to\{1,\ldots,3^n\}$
with the following property. For each $a\in\{1,\ldots,3^n\}$, put $\D:=\D^{(a)}$.
If $a_j(x,y)=a$, let $Q,R\in\D_j$ contain $y,x$, respectively.
If $2^{l-j-1}\le|x-y|_\infty<2^{l-j}$ with $l\ge2$, then $Q,R$ have
a smallest common ancestor $P$ with $|m-l|\le4$, where $m:=j-k(P)$.
There are nonnegative coefficients such that
\begin{equation}\label{eq:tree-coefficients}
K_j(x,y)\le\frac{c_{P,j,Q,R}}{|P|},\qquad
\sup_{\substack{Q\in\D_j\\Q\subseteq P}}\sum_{\substack{R\in\D_j\\R\subseteq P}}c_{P,j,Q,R}^u
+\sup_{\substack{R\in\D_j\\R\subseteq P}}\sum_{\substack{Q\in\D_j\\Q\subseteq P}}c_{P,j,Q,R}^u\lesssim1.
\end{equation}
If $|x-y|_\infty<2^{1-j}$, the same estimates hold for a common
ancestor $P$ with $m=5$, allowing $Q=R$.
\end{lemma}
\begin{proof}
For fixed $(x,y)\in\rn\times\rn$, apply Lemma~\ref{lem:adjacent-grids}
to the cube centered at $(x+y)/2$ of side length $2\max\{2^{-j},|x-y|_\infty\}$.
At least one of the $3^n$ grids contains a cube $T$ satisfying
\begin{equation}\label{eq:tree-grid-choice}
 x,y\in T,\qquad 2^{-j}\le\ell(T)\le12\max\{2^{-j},|x-y|_\infty\}.
\end{equation}
Choose the least such grid index, i.e.,
\[
 a_j(x,y):=\min\{a\in\{1,\ldots,3^n\}:\text{some }T\in\D^{(a)}
 \text{ satisfies \eqref{eq:tree-grid-choice}}\}.
\]
The map $a_j$ is measurable since each grid is countable.

Fix $a\in\{1,\ldots,3^n\}$ and put $\D:=\D^{(a)}$.
For all $(x,y)$ with $a_j(x,y)=a$, choose $T\in\D$ as in \eqref{eq:tree-grid-choice}.
Since $\ell(T)\ge2^{-j}$, the unique cubes $Q,R\in\D_j$ containing
$y,x$, respectively, satisfy $Q\cup R\subseteq T$.
For $l\ge2$, the smallest common ancestor $P$ of $Q$ and $R$ satisfies
\[
 2^{l-j-1}\le|x-y|_\infty\le\ell(P)\le\ell(T)\le12\cdot2^{l-j},
 \qquad m:=j-k(P),\quad |l-m|\le4.
\]
By minimality, $Q\subseteq U$, $R\subseteq V$ for distinct $U,V\in{\rm ch}(P)$.
Comparing $\D_j$ with the standard dyadic cubes $Q_{j,i}$, we have, for $S\in\D_j$ and $i\in\Z^n$,
\[
 \#\{k:Q_{j,k}\cap S\ne\varnothing\}\le2^n,\qquad
 \#\{R\in\D_j:R\cap Q_{j,i}\ne\varnothing\}\le2^n.
\]
Since $|P|2^{(j-l)n}=2^{(m-l)n}\le2^{4n}$, putting
\[
 c_{P,j,Q,R}:=C2^{4n}\max_{\substack{l\ge2,\ |l-m|\le4\\
 Q_{j,i}\cap R\ne\varnothing,\ Q_{j,k}\cap Q\ne\varnothing}}c_{j,l,i-k},
\]
we have $K_j(x,y)\le c_{P,j,Q,R}/|P|$.
For fixed $Q\in\D_j$ with $Q\subseteq P$, we have
\[
 \begin{aligned}
 \sum_{\substack{R\in\D_j\\R\subseteq P}} c_{P,j,Q,R}^u
 &\lesssim\sum_{\substack{l\ge2\\|l-m|\le4}}\sum_{k:\,Q_{j,k}\cap Q\ne\varnothing}
 \sum_{i\in\Z^n} c_{j,l,i-k}^u\,\#\{R\in\D_j:R\cap Q_{j,i}\ne\varnothing\}
 \\&\lesssim 2^{2n}\sum_{\substack{l\ge2\\|l-m|\le4}}\|\{c_{j,l,d}\}_d\|_{\ell^u}^u\lesssim1.
 \end{aligned}
\]
Similarly, for fixed $R\in\D_j$ with $R\subseteq P$, we have
\[
 \sum_{\substack{Q\in\D_j\\Q\subseteq P}}c_{P,j,Q,R}^u\lesssim1.
\]
For $|x-y|_\infty<2^{1-j}$, by \eqref{eq:tree-grid-choice},
\[
 \ell(T)\le24\cdot2^{-j}<2^{5-j},\qquad
 Q\cup R\subseteq T\subseteq P,\quad P\in\D_{j-5}.
\]
By the kernel bounds for $|x-y|_\infty<2^{-j}$ and $l=1$,
\[
 K_j(x,y)\le C_0 2^{jn}=\frac{C_0 2^{5n}}{|P|},\qquad
 \#\{S\in\D_j:S\subseteq P\}=\frac{|P|}{2^{-jn}}=2^{5n}.
\]
Thus, with $c_{P,j,Q,R}:=C_0 2^{5n}$, we obtain
\[
 \sum_{\substack{R\in\D_j\\R\subseteq P}}c_{P,j,Q,R}^u
 =\sum_{\substack{Q\in\D_j\\Q\subseteq P}}c_{P,j,Q,R}^u
 =2^{5n}(C_0 2^{5n})^u\lesssim1.\qedhere
\]
\end{proof}

\begin{lemma}\label{lem:tree-weight}
Let $1<p\le2$, $0<u<\infty$, $W\in\mathcal A_p$ and $\D$ be a dyadic grid.
Let $\mathcal J\subset\Z$ be finite, let $E_j$, $j\in\mathcal J$, be pairwise
disjoint measurable sets and let $F,G\ge0$ satisfy $\|F\|_{L^p}=\|G\|_{L^{p'}}=1$.
For each $m\in\mathbb N$, $j\in\mathcal J$, $P\in\D_{j-m}$ and
$Q,R\in\D_j$ contained in $P$, let $c:=c_{P,j,Q,R}\ge0$ satisfy the
coefficient bounds in \eqref{eq:tree-coefficients}.
For sufficiently small $\epsilon>0$, put
\[
 a':=p+\frac{\epsilon}{[W]_{\mathcal A_p}},\qquad a:=(a')',\qquad
 r:=\frac{p'}a,\qquad r-1=\frac{p'\epsilon}{p a'[W]_{\mathcal A_p}}.
\]
Then there exists $c_1>0$, depending only on $n,p,u$ and $\epsilon$,
such that for every $m,j,P,Q$ as above,
\begin{equation}
 \frac1{|P|}\sum_{\substack{R\in\D_j\\R\subseteq P}} c^{a'}\int_R \|W^{1/p}(x)V_P^{-1}\|^{a'}\dd x
 \lesssim e^{-c_1m/[W]_{\mathcal A_p}}.
 \label{e:tr1}
\end{equation}
Moreover,
\begin{equation}
 \left\|\sup_{P\ni y} \|V_P W^{-1/p}(y)\|\left(\fint_P G(x)^a\dd x\right)^{1/a}\right\|_{L^{p'}_y}
 \lesssim [W]_{\mathcal A_p}. \label{e:tr2}
\end{equation}
For each $m\in\mathbb N$, we also have
\begin{equation}\label{eq:tree-fixed-m}
 \begin{aligned}
 &\sum_{j\in\mathcal J}\sum_{P\in\D_{j-m}}\sum_{\substack{Q,R\in\D_j\\Q,R\subseteq P}}
 \frac{c}{|P|}\int_{Q\cap E_j}F(y)\|V_P W^{-1/p}(y)\|\dd y\int_R G(x)\|W^{1/p}(x)V_P^{-1}\|\dd x\\
 &\quad\lesssim e^{-c_1m/[W]_{\mathcal A_p}}\int_{\rn}F(y)
 \sup_{P\ni y}\|V_P W^{-1/p}(y)\|\left(\fint_P G(x)^a\dd x\right)^{1/a}\dd y\\
 &\quad\lesssim [W]_{\mathcal A_p}e^{-c_1m/[W]_{\mathcal A_p}} .
 \end{aligned}
\end{equation}
\end{lemma}
\begin{proof}
By \eqref{eq:dual-average},
\begin{equation}\label{eq:tree-dual-average}
 \left(\fint_P \|V_P W^{-1/p}(y)\|^{p'}\dd y\right)^{1/p'}
 \asymp\|\widetilde V_P V_P\|\lesssim [W]_{\mathcal A_p}^{1/p}.
\end{equation}
Put $\rho:=1+2\epsilon/(p[W]_{\mathcal A_p})$.
By \eqref{eq:direction} with $\vec v=V_P^{-1}\vec e_i$ and the reducing property of $V_P$,
\begin{equation}\label{eq:tree-column-rh}
 \begin{aligned}
 \fint_P\|W^{1/p}(x)V_P^{-1}\|^{p\rho}\dd x
 &\lesssim\sum_{i=1}^N\fint_P|W^{1/p}(x)V_P^{-1}\vec e_i|^{p\rho}\dd x\\
 &\lesssim\sum_{i=1}^N\left(\fint_P|W^{1/p}(x)V_P^{-1}\vec e_i|^p\dd x\right)^\rho\\
 &\asymp\sum_{i=1}^N|V_P V_P^{-1}\vec e_i|^{p\rho}=N\lesssim1.
 \end{aligned}
\end{equation}
Since $p\rho=p+2\epsilon/[W]_{\mathcal A_p}>a'$ and $|R|/|P|=2^{-mn}$,
H\"older's inequality with exponent $p\rho/a'$ and \eqref{eq:tree-column-rh} give
\[
 \begin{aligned}
 \frac1{|P|}\int_R\|W^{1/p}(x)V_P^{-1}\|^{a'}\dd x
 &\le\left(\fint_P\|W^{1/p}(x)V_P^{-1}\|^{p\rho}\dd x\right)^{a'/(p\rho)}
 \left(\frac{|R|}{|P|}\right)^{1-a'/(p\rho)}\\
 &\lesssim\left(\frac{|R|}{|P|}\right)^{\epsilon/(p[W]_{\mathcal A_p}+2\epsilon)}
 =2^{-mn\epsilon/(p[W]_{\mathcal A_p}+2\epsilon)}\\
 &\le e^{-c_0m/[W]_{\mathcal A_p}},
 \end{aligned}
\]
where $c_0:=n\epsilon\log 2/(p+2\epsilon)$ since $[W]_{\mathcal A_p}\ge1$.
The sum of the left-hand sides over $R\subseteq P$ in $\D_j$ is bounded by a constant.
For fixed $P,j,Q$, applying H\"older's inequality with exponent
$\max\{1,u/a'\}$ and using \eqref{eq:tree-coefficients}, we obtain
\[
 \left(\frac1{|P|}\sum_{\substack{R\in\D_j\\R\subseteq P}}c^{a'}
 \int_R\|W^{1/p}(x)V_P^{-1}\|^{a'}\dd x\right)^{1/a'}
 \lesssim e^{-c_0m/(\max\{a',u\}[W]_{\mathcal A_p})}
 \le e^{-c_1m/[W]_{\mathcal A_p}},
\]
where $c_1:=c_0/\max\{p+\epsilon,u\}$. Since $a'>1$, this implies \eqref{e:tr1}.
By the reducing property applied to the columns,
\[
 \|V_P W^{-1/p}(y)\|\asymp\left(\fint_P
 \|W^{1/p}(x)W^{-1/p}(y)\|^p\dd x\right)^{1/p}.
\]
By Lemma~\ref{lem:mixed-maximal} with $(p',\widetilde W,a)$,
the left-hand side of \eqref{e:tr2} is at most
\[
 C [W]_{\mathcal A_p}^{1/p}\|\mathcal M(G^a)\|_{L^r}^{1/a}.
\]
Since $ar=p'$ and $r-1\asymp[W]_{\mathcal A_p}^{-1}$, Lemma~\ref{lem:hl-norm} gives
\[
 \|\mathcal M(G^a)\|_{L^r}^{1/a}
 \lesssim_n\left(\frac r{r-1}\right)^{1/a}\|G^a\|_{L^r}^{1/a}
 \lesssim(r-1)^{-1/a}\|G\|_{L^{p'}}
 \lesssim[W]_{\mathcal A_p}^{1/a}.
\]
Since $\sup_{t\ge1}(\log t)/t=1/e$, we have
\[
 [W]_{\mathcal A_p}^{1/a-1/p'}
 =[W]_{\mathcal A_p}^{\epsilon/(pa'[W]_{\mathcal A_p})}
 \le e^{\epsilon/(ep^2)}.
\]
Hence $[W]_{\mathcal A_p}^{1/p}\|\mathcal M(G^a)\|_{L^r}^{1/a}
\lesssim[W]_{\mathcal A_p}^{1/p+1/p'}=[W]_{\mathcal A_p}$, proving \eqref{e:tr2}.
For fixed $m$ and $y\in E_j$, there is exactly one $P\in\D_{j-m}$ containing $y$.
Hence \eqref{eq:tree-fixed-m} follows from H\"older's inequality,
the preceding estimate for the $a'$th root and \eqref{e:tr2}.
\end{proof}

For the next lemma, use the notation of Lemma~\ref{lem:window-increments}.
We call $[b,b+2\kappa]$ a window for each $b\in\kappa\Z$.
Let $T\subseteq S$ in $\mathcal T_b$, $h:=k(T)-k(S)\ge D$ and
$\nu_b(T)\ge D^{-C_*}\nu_b(S)>0$. If $s$ edges on this path are unmarked, then
\[
 D^{-C_*}\le\frac{\nu_b(T)}{\nu_b(S)}\le 2^{-ns/2},
 \qquad s\le 2C_*\log_2 D/n\le h/2
\]
for sufficiently large $D$. Suppose that on each chain ending at
$T_0\in\D_{b+2\kappa}$ every edge belongs to at most $J$ such paths with $T_0\subseteq T$.
Summing first over $T_0$ and using \eqref{e:tr5}, we obtain
\begin{equation}\label{e:tr6}
 \sum_{b\in \kappa\Z}\sum_{(S,T)} h\,\nu_b(T)
 \le 2J\sum_{b\in \kappa\Z}\sum_{\substack{S',U\in\mathcal T_b\\ S'\to U\ {\rm marked}}}
 \nu_b(U)\lesssim J(A+\kappa).
\end{equation}

\subsection{A counting lemma}
\begin{lemma}\label{lem:tree-counting}
Fix $\kappa\in\mathbb N$, $b\in\kappa\Z$ and let $\nu_b$ be a nonnegative
additive mass on $\mathcal T_b$ as in Lemma~\ref{lem:window-increments}.
Let $K>1$, $C_0>4(2K+2)$ and let $m_*$ be sufficiently large in terms of $n,K,C_0$.
For each $P$ with $b\le k(P)<b+\kappa$ and $\nu_b(P)>0$, fix distinct
children $U,V$ of $P$. Consider pairs
\[
 Q,R\in\D_j,\qquad Q\subseteq U,\quad R\subseteq V,\qquad
 m_*\le m:=j-k(P)\le\kappa.
\]
Suppose that for some positive numbers $b_j(Q)$ independent of $P$,
\begin{equation}\label{e:tr8}
 m^{-K}\nu_b(P)\le b_j(Q)\le m^K\nu_b(P),\qquad
 \nu_b(R)\ge m^{-K}\nu_b(P).
\end{equation}
If $\nu_b(U)\ge m^{-(2K+2)}\nu_b(P)$, assume that no ancestor
$S\in\mathcal T_b$ of $P$ satisfies
\begin{equation}\label{e:tr9}
 h:=k(P)-k(S)\ge m^{C_0},\qquad \nu_b(P)\ge h^{-3K}\nu_b(S).
\end{equation}

Let $\mathcal R(P,j,Q)$ consist of the cubes $R$ paired with $Q$.
For $T_0\in\D_{b+2\kappa}$ with $\nu_b(T_0)>0$, let $M(T_0)$ be the set
of generations $k(S)$ of marked edges $S\to S'$ in $\mathcal T_b$ with $T_0\subseteq S'$.
There exist numbers $w(P,j)>0$ satisfying the following estimates.

\noindent\textup{(i)} For fixed $j\in\Z$ and $Q\in\D_j$,
\begin{equation}\label{eq:tree-Q-count}
 \sum_{P:\,\mathcal R(P,j,Q)\ne\varnothing}\frac1{w(P,j)}\lesssim1.
\end{equation}

\noindent\textup{(ii)} For each $P$ admitting a pair, choose any nonempty
$\mathcal R_P:=\mathcal R(P,j_P,Q_P)$. Then for each $T_0$ as above,
\begin{equation}\label{eq:tree-R-count}
 \sum_{P:\,T_0\subseteq R\text{ for some }R\in\mathcal R_P}w(P,j_P)
 \lesssim\#M(T_0).
\end{equation}
\end{lemma}
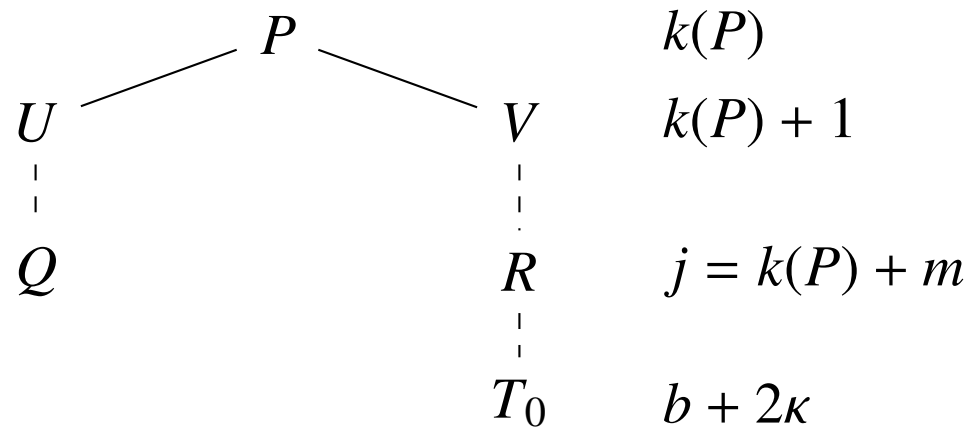
\begin{figure}[H]
\centering
\begin{tikzpicture}[x=1cm,y=.58cm,font=\small]
\node (P) at (0,0) {$P$};
\node (U) at (-1.6,-1) {$U$};
\node (V) at (1.6,-1) {$V$};
\node (Q) at (-1.6,-2.7) {$Q$};
\node (R) at (1.6,-2.7) {$R$};
\node (T) at (1.6,-4.2) {$T_0$};
\draw (P)--(U) (P)--(V);
\draw[dashed] (U)--(Q) (V)--(R) (R)--(T);
\node[right] at (2.4,0) {$k(P)$};
\node[right] at (2.4,-1) {$k(P)+1$};
\node[right] at (2.4,-2.7) {$j=k(P)+m$};
\node[right] at (2.4,-4.2) {$b+2\kappa$};
\end{tikzpicture}
\caption{Cubes in Lemma~\ref{lem:tree-counting}. Solid lines join $P$ to two
distinct children. Dashed lines indicate inclusion. In \textup{(i)} we fix
$Q$ and $j$, and in \textup{(ii)} we fix $T_0\subseteq R$.}
\end{figure}
\begin{proof}
Put $C_1:=C_0+2$.
Let $S(P,m)$ be the largest cube $S\in\mathcal T_b$ containing $P$ such that
\[
 j-k(S)\le m^{C_1},\qquad \nu_b(P)\ge m^{-2KC_1}\nu_b(S),
\]
and $\nu_b(S')>m^{-1/4}\nu_b(S'')$ whenever
$P\subseteq S'$, $S'\in{\rm ch}(S'')$ and $S''\subseteq S$.
Since $S=P$ is admissible, $S(P,m)$ is well defined.
First compare $\nu_b(U)$ with $m^{-1/4}\nu_b(P)$. If $\nu_b(U)>m^{-1/4}\nu_b(P)$,
we further distinguish whether $\nu_b(V)>m^{-1/4}\nu_b(P)$ or $\nu_b(V)\le m^{-1/4}\nu_b(P)$.
Accordingly, put
\[
 w(P,j):=\begin{cases}
 1,&\nu_b(U)\le m^{-1/4}\nu_b(P),\\
 m^{1/2},&\min\{\nu_b(U),\nu_b(V)\}>m^{-1/4}\nu_b(P),\\
 j-k(S(P,m)),&\nu_b(V)\le m^{-1/4}\nu_b(P)<\nu_b(U).
 \end{cases}
\]

\par\smallskip
\noindent\textup{(i)} Fix $j,Q$ and consider two cubes $P_0\supsetneq P$
in \eqref{eq:tree-Q-count}. Put $m_0:=j-k(P_0)>m$. By \eqref{e:tr8},
\begin{equation}\label{e:tr10}
 \nu_b(P)\ge m^{-K}b_j(Q)\ge m_0^{-2K}\nu_b(P_0).
\end{equation}
Thus $\nu_b(U)<m^{-(2K+2)}\nu_b(P)$ is possible only for the smallest
cube in this sum. Indeed, the child of $P_0$ containing $Q$ contains $P$.
If $\nu_b(U)\ge m^{-(2K+2)}\nu_b(P)$, then
\begin{equation}\label{e:tr11}
 m_0\le m^{C_1}.
\end{equation}
Otherwise $h:=m_0-m\ge m_0/2\ge m^{C_0}$ and
$\nu_b(P)\ge m_0^{-2K}\nu_b(P_0)\ge h^{-3K}\nu_b(P_0)$,
contrary to the exclusion of \eqref{e:tr9}.
We estimate the sum in \eqref{eq:tree-Q-count} in each case.

\par\smallskip
\noindent\textbf{Case 1.} $\nu_b(U)\le m^{-1/4}\nu_b(P)$.
Omit the smallest cube, if necessary, so that
\eqref{e:tr11} holds. Order the remaining cubes as $P_1\supsetneq\cdots\supsetneq P_s$
and put $m_i:=j-k(P_i)$. If $s\ge1$, then by \eqref{e:tr10} and \eqref{e:tr11},
\[
 m_s^{-2KC_1}\le m_1^{-2K}\le\frac{\nu_b(P_s)}{\nu_b(P_1)}
 \le\prod_{i=1}^{s-1}m_i^{-1/4}\le m_s^{-(s-1)/4}.
\]
Thus the sum in this case in \eqref{eq:tree-Q-count} is at most $s+1\le 2+8KC_1$.

\par\smallskip
\noindent\textbf{Case 2.} $\min\{\nu_b(U),\nu_b(V)\}>m^{-1/4}\nu_b(P)$.
For $D=2^d$, $d\in\mathbb N_0$, restrict the sum
to $D\le m<2D$. Since $U,V$ are disjoint,
\begin{equation}\label{eq:count-child-decay}
 \max\{\nu_b(U),\nu_b(V)\}\le(1-(2D)^{-1/4})\nu_b(P).
\end{equation}
If $s\ge1$ cubes occur in this range, applying
\eqref{e:tr10} to the largest and smallest cubes gives
\[
 (2D)^{-2K}\le(1-(2D)^{-1/4})^{s-1},
 \qquad s\lesssim D^{1/4}\log(2D).
\]
Hence the sum in \eqref{eq:tree-Q-count} is bounded by
$C\sum_D D^{-1/4}\log(2D)\lesssim1$.

\par\smallskip
\noindent\textbf{Case 3.} $\nu_b(V)\le m^{-1/4}\nu_b(P)<\nu_b(U)$.
Let $P_1\supsetneq\cdots\supsetneq P_s$ be the cubes
in \eqref{eq:tree-Q-count} in this case, with $s\ge1$ and $m_i:=j-k(P_i)$.
On the path from $P_1$ to $P_s$, remove every edge $S''\to S'$ with
$\nu_b(S')\le m_s^{-1/4}\nu_b(S'')$. If $t$ edges are removed,
\eqref{e:tr10} and \eqref{e:tr11} yield
\[
 m_s^{-2KC_1}\le m_1^{-2K}\le\frac{\nu_b(P_s)}{\nu_b(P_1)}
 \le m_s^{-t/4},\qquad t\le8KC_1.
\]
For each of the resulting $t+1$ subchains, let $\mathcal P$ be the family
of $P_i$ on it. If $\mathcal P\ne\varnothing$, let $P_*$ be its largest cube.
For $P\in\mathcal P$, \eqref{e:tr10} and \eqref{e:tr11} give
\[
 j-k(P_*)\le m^{C_1},\qquad \nu_b(P)\ge m^{-2KC_1}\nu_b(P_*),\qquad
 m_s^{-1/4}\ge m^{-1/4}.
\]
Thus $P_*\subseteq S(P,m)$ and
\[
 \sum_{P\in\mathcal P}\frac1{w(P,j)}
 \le\frac{\#\mathcal P}{j-k(P_*)}\le1.
\]
Summing over the subchains proves \eqref{eq:tree-Q-count} in this case.
Adding the three estimates proves \eqref{eq:tree-Q-count}.

\par\smallskip
\noindent\textup{(ii)} Fix $T_0$. For each $P$ in \eqref{eq:tree-R-count},
there is a unique $R\in\mathcal R_P$ containing $T_0$. Put
$I_P:=[k(P),j_P)\cap\Z$ and $m:=j_P-k(P)$. By \eqref{e:tr8},
\begin{equation}\label{eq:tree-half}
 m^{-K}\le\frac{\nu_b(R)}{\nu_b(P)}
 \le 2^{-n\#(I_P\setminus M(T_0))/2},
 \qquad \#(I_P\cap M(T_0))\ge m/2
\end{equation}
for sufficiently large $m_*$. In each case below, we sum over the corresponding
cubes in \eqref{eq:tree-R-count}.

\par\smallskip
\noindent\textbf{Case 1.} $\nu_b(U)\le m^{-1/4}\nu_b(P)$.
Choose $I_P$ with least left endpoint, delete all intervals
whose left endpoints belong to $I_P$ and repeat. The chosen intervals form
a disjoint family $\mathcal I$. Since the left endpoints are distinct, \eqref{eq:tree-half} gives
\[
 \sum_P w(P,j_P)\le\sum_{I\in\mathcal I}\#I
 \le2\sum_{I\in\mathcal I}\#(I\cap M(T_0))\le2\#M(T_0).
\]

\par\smallskip
\noindent\textbf{Case 2.} $\min\{\nu_b(U),\nu_b(V)\}>m^{-1/4}\nu_b(P)$.
For $D=2^d$, $d\in\mathbb N_0$, restrict the sum
to $D\le m<2D$.
Fix $i\in\Z$ and order the cubes with $i\in I_P$
in this range as $P_1\supsetneq\cdots\supsetneq P_s$. If $s\ge1$, take
$R_1\in\mathcal R_{P_1}$ containing $T_0$. Since $k(P_s)\le i<j_{P_1}$,
we have $R_1\subseteq P_s$. By \eqref{eq:count-child-decay},
\[
 (2D)^{-K}\le\frac{\nu_b(R_1)}{\nu_b(P_1)}
 \le\frac{\nu_b(P_s)}{\nu_b(P_1)}
 \le(1-(2D)^{-1/4})^{s-1},
 \qquad s\lesssim D^{1/4}\log(2D).
\]
By \eqref{eq:tree-half} and $\sum_D D^{-1/4}\log(2D)<\infty$, we obtain
\[
 \sum_P w(P,j_P)
 \le2\sum_D D^{-1/2}\sum_{i\in M(T_0)}
 \#\{P:i\in I_P,\,D\le\#I_P<2D\}
 \lesssim\#M(T_0).
\]

\par\smallskip
\noindent\textbf{Case 3.} $\nu_b(V)\le m^{-1/4}\nu_b(P)<\nu_b(U)$.
For $b\le i\le b+2\kappa$, let $S_{i}\in\D_i$ contain $T_0$.
For $b\le i<b+2\kappa$, put $d_i:=-\log(\nu_b(S_{i+1})/\nu_b(S_{i}))$.
For each $P$ in \eqref{eq:tree-R-count}, put
\[
 J_P:=[k(S(P,m)),j_P)\cap\Z,\qquad i_{J_P}:=k(P),\qquad
 m\le h:=\#J_P=w(P,j_P)\le m^{C_1}.
\]
Since $S_{j_P}=R$ and $S_{k(P)+1}=V$, \eqref{e:tr8} gives
\begin{equation}\label{e:tr13}
 \begin{aligned}
 \sum_{i\in J_P}d_i&=\log\frac{\nu_b(S(P,m))}{\nu_b(R)}
 \le (2KC_1+K)\log m\le(2KC_1+K)\log h,\\
 d_{i_{J_P}}&=\log\frac{\nu_b(P)}{\nu_b(V)}
 \ge\tfrac14\log m\ge(4C_1)^{-1}\log h.
 \end{aligned}
\end{equation}
Each unmarked edge has $d_i>(n/2)\log 2$. Thus for sufficiently large $m_*$,
\[
 \#(J_P\setminus M(T_0))\le\frac{2(2KC_1+K)\log h}{n\log 2}\le h/2.
\]
Since the integers $k(P)$ are distinct, Lemma~\ref{lem:packing} gives
\[
 \sum_P w(P,j_P)=\sum_P\#J_P\lesssim\#M(T_0).\qedhere
\]
\end{proof}

\subsection{The endpoint \texorpdfstring{$q=1$}{q = 1}}
\begin{proposition}\label{prop:tree}
Let $1<p\le2$, $0<u<\infty$ and $W\in\mathcal A_p$.
Let $\mathcal J\subset\Z$ be finite and nonempty. For each $j\in \mathcal J$, let
$K_j$ satisfy the assumptions of Lemma~\ref{lem:tree-grid} uniformly in $j$.
Then for every finite
sequence of nonnegative functions $\{f_j\}_{j\in \mathcal J}$ in $L^p(\rn)$,
\[
 \left\|\sum_{j\in\mathcal J}\int_{\rn}K_j(x,y)\|W^{1/p}(x)W^{-1/p}(y)\|f_j(y)\dd y\right\|_{L^p_x}
 \lesssim [W]_{\mathcal A_p}^{2/p}\left\|\sum_{j\in \mathcal J} f_j\right\|_{L^p}.
\]
\end{proposition}

\begin{proof}
By monotone convergence, we may truncate the sum over $l$ and assume
that $K_j(x,y)\|W^{1/p}(x)W^{-1/p}(y)\|$ is bounded and the functions $f_j$ are bounded
and compactly supported. By homogeneity, we may suppose that
$F:=\sum_{j\in\mathcal J}f_j$ satisfies $\|F\|_{L^p}=1$.
Let $G\ge0$ be bounded and compactly supported with $\|G\|_{L^{p'}}=1$.
For $j\in\mathcal J$, put
\[
 H_j(y):=\int_{\rn}K_j(x,y)\|W^{1/p}(x)W^{-1/p}(y)\|G(x)\dd x.
\]
Let
$j(y)$ be the least index attaining $\max_{i\in \mathcal J}H_i(y)$.
Then the sets $E_j:=\{y:j(y)=j\}$ are pairwise disjoint and
\[
 \sum_{j\in\mathcal J}\int_{\rn} f_j(y)H_j(y)\dd y
 \le\int_{\rn}F(y)\max_{j\in\mathcal J}H_j(y)\dd y
 =\sum_{j\in\mathcal J}\int_{E_j}F(y)H_j(y)\dd y.
\]
By duality, it suffices to bound the last sum by $C[W]_{\mathcal A_p}^{2/p}$.

\par\smallskip
\noindent\textbf{Step 1.}
We reduce the sum to the pairs satisfying \eqref{eq:tree-selection}
with $m\le [W]_{\mathcal A_p}^2$.
Apply Lemma~\ref{lem:tree-grid} and fix one of the $3^n$ grids.
Write $c:=c_{P,j,Q,R}$ and extend each integral to $R\times Q$ by positivity.
Inserting $V_P^{-1}V_P$, we have
\[
 \|W^{1/p}(x)W^{-1/p}(y)\|\le \|W^{1/p}(x)V_P^{-1}\|\|V_P W^{-1/p}(y)\|.
\]
By Lemma~\ref{lem:tree-weight}, with $a,a',r$ as there, it suffices to sum
the left-hand side of \eqref{eq:tree-fixed-m} over $m\ge1$.
The central region is covered by the estimate for $m=5$.
In particular,
\[
 [W]_{\mathcal A_p}\sum_{m>[W]_{\mathcal A_p}^2}e^{-c_1m/[W]_{\mathcal A_p}}
 \le \frac{[W]_{\mathcal A_p}e^{-c_1[W]_{\mathcal A_p}}}{1-e^{-c_1/[W]_{\mathcal A_p}}}\lesssim [W]_{\mathcal A_p}.
\]

For $m\leq [W]_{\mathcal A_p}^2$, we use the additive measure
$\lambda(E):=\int_E G(x)^a\dd x$. Omit cubes $P$ with $\lambda(P)=0$.
Fix $M>2p'\max\{1,u\}$. We distinguish two cases according to whether
the pairs $(Q,R)$ satisfy both inequalities
\begin{equation}\label{eq:tree-selection}
 c_{P,j,Q,R}\geq m^{-M},\qquad
 \lambda(R)\geq m^{-M/r}\lambda(P).
\end{equation}
For fixed $P,j,Q$, write $c_R:=c_{P,j,Q,R}$. By H\"older,
\[
 \frac1{|P|}\sum_{\substack{R\in\D_j\\R\subseteq P\\c_R<m^{-M}}} c_R\int_R G(x)\|W^{1/p}(x)V_P^{-1}\|\dd x
\le m^{-M}\left(\fint_P G(x)^a\dd x\right)^{1/a}\left(\fint_P \|W^{1/p}(x)V_P^{-1}\|^{a'}\dd x\right)^{1/a'}.
\]

Let $\mathcal R_{P,j}^{-}:=\{R\in\D_j:R\subseteq P,\ \lambda(R)<m^{-M/r}\lambda(P)\}$.
Put $\theta_R:=\lambda(R)/\lambda(P)$ and $v:=\max\{1,u/a\}$. Disjointness gives
\[
 \sum_{R\in\mathcal R_{P,j}^{-}}\theta_R\leq1,\qquad
 \sup_{R\in\mathcal R_{P,j}^{-}}\theta_R\leq m^{-M/r}.
\]
As $av\geq u$ and $ar=p'$, we obtain
\[
 \begin{aligned}
 \left(\sum_{R\in\mathcal R_{P,j}^{-}}c_R^a\theta_R\right)^{1/a}
 &\leq \|\{c_R\}\|_{\ell^{av}}
        \|\{\theta_R\}\|_{\ell^{v'}(\mathcal R_{P,j}^{-})}^{1/a}
 \lesssim m^{-M/(p'v)} .
 \end{aligned}
\]
Here $v'=\infty$ when $v=1$. Consequently,
\[
 \begin{aligned}
 &\frac1{|P|}\sum_{R\in\mathcal R_{P,j}^{-}}c_R\int_R G(x)\|W^{1/p}(x)V_P^{-1}\|\dd x\\
 &\quad\leq\left(\fint_P \|W^{1/p}(x)V_P^{-1}\|^{a'}\dd x\right)^{1/a'}
 \left(\fint_P G(x)^a\dd x\right)^{1/a}
 \left(\sum_{R\in\mathcal R_{P,j}^{-}}c_R^a\theta_R\right)^{1/a}.
 \end{aligned}
\]
Arguing as in \eqref{eq:tree-fixed-m} and summing over $m$,
we bound the sum over pairs failing \eqref{eq:tree-selection} by
\[
 C [W]_{\mathcal A_p}\sum_{m\geq1}\left(m^{-M}
       +m^{-M/(p'\max\{1,u\})}\right)\lesssim [W]_{\mathcal A_p} .
\]

\par\smallskip
\noindent\textbf{Step 2.}
Fix a sufficiently large integer $m_*>5$, to be specified below.
By \eqref{eq:tree-fixed-m}, the sum over $m<m_*$ is at most $C[W]_{\mathcal A_p}$.
For $m_*\le m\le [W]_{\mathcal A_p}^2$, consider $m\in(L,\kappa]\cap\mathbb N$, where
\[
 \kappa_0:=\lceil[W]_{\mathcal A_p}\rceil,\qquad
 (L,\kappa)=(0,\kappa_0)\quad\text{or}\quad (L,\kappa)=(2^{i-1}\kappa_0,2^i\kappa_0),\quad i\in\mathbb N.
\]
We shall prove that the sum in \eqref{eq:tree-fixed-m} over these $m$
and the pairs satisfying \eqref{eq:tree-selection} is at most
\begin{equation}
 C [W]_{\mathcal A_p}^{1/p} \kappa^{2/p-1}([W]_{\mathcal A_p}+\kappa)^{1/p'} e^{-c_2 L/(2[W]_{\mathcal A_p})}. \label{e:tr3}
\end{equation}
For $b\in \kappa\Z$, consider the cubes $P$ with $b\le k(P)<b+\kappa$.
Since $b\le k(P)<j=k(P)+m\le b+2\kappa$, the path from $P$ to $R$
lies in $\mathcal T_b$.
Since $ar=p'$ and $\|G^a\|_{L^r}=\|G\|_{L^{p'}}^a=1$,
we apply Lemma~\ref{lem:window-increments} with $H:=G^a$ and $A:=\max\{2,[W]_{\mathcal A_p}\}$.
For $b\in\kappa\Z$ and $P\in\mathcal T_b$, put
\[
 \mu(P):=|P|\left(\fint_P G(x)^a\dd x\right)^r,\qquad
 \nu_b(P):=\sum_{\substack{T\in\D_{b+2\kappa}\\T\subseteq P}}\mu(T).
\]
Then \eqref{e:tr4} and \eqref{e:tr5} give
\begin{equation}\label{eq:tree-mass-difference}
 \mu(P)\le\nu_b(P),\qquad
 \sum_{b\in\kappa\Z}\sum_{P\in\mathcal T_b}(\nu_b(P)-\mu(P))\lesssim\kappa,
\end{equation}
and
\begin{equation}\label{eq:tree-marked-bound}
 \sum_{b\in\kappa\Z}\sum_{\substack{S,U\in\mathcal T_b\\ S\to U\ {\rm marked}}}
 \nu_b(U)\lesssim[W]_{\mathcal A_p}+\kappa.
\end{equation}
Let
\[
 b_j(Q):=[W]_{\mathcal A_p}\int_{Q\cap E_j} F(y)^p\dd y,\qquad
 \eta:=e^{-c_2 L/[W]_{\mathcal A_p}}.
\]
For each pair $(Q,R)$, we claim that
\begin{equation}\label{e:tr7}
 \frac{c}{|P|}\int_{Q\cap E_j} F(y)\|V_P W^{-1/p}(y)\|\dd y
 \int_R G(x)\|W^{1/p}(x)V_P^{-1}\|\dd x\lesssim\eta b_j(Q)^{1/p}\mu(R)^{1/p'}.
\end{equation}
Indeed, choose $0<c_2<c_1/(p+\epsilon)$ in \eqref{e:tr1}. Since
$m\ge L$ and $ar=p'$, we have
\[
 \begin{aligned}
 \int_{Q\cap E_j} F(y)\|V_P W^{-1/p}(y)\|\dd y
 &\lesssim |P|^{1/p'} b_j(Q)^{1/p},\\
 c\int_R G(x)\|W^{1/p}(x)V_P^{-1}\|\dd x
 &\le \left(c^{a'}\int_R \|W^{1/p}(x)V_P^{-1}\|^{a'}\dd x\right)^{1/a'}
       \lambda(R)^{1/a}\\
 &\lesssim \eta |P|^{1/p}
       (|R|/|P|)^{1/a-1/p'}\mu(R)^{1/p'}.
 \end{aligned}
\]
The product divided by $|P|$ gives \eqref{e:tr7}.

For fixed $P,m$, we have $j=k(P)+m$. By \eqref{eq:tree-coefficients}
and \eqref{eq:tree-selection},
\[
 \#\{R:\lambda(R)\ge m^{-M/r}\lambda(P)\}\le m^{M/r},\qquad
 \sup_R\#\{Q:c_{P,j,Q,R}\ge m^{-M}\}\lesssim m^{Mu}.
\]
Hence at most $Cm^{M(1+u)}$ pairs remain. Since $\mu(R)=|R|^{1-r}\lambda(R)^r$,
each such $R$ satisfies
\begin{equation}\label{eq:tree-retained-mass}
 \frac{\mu(R)}{\mu(P)}
 =2^{nm(r-1)}\left(\frac{\lambda(R)}{\lambda(P)}\right)^r
 \geq 2^{nm(r-1)}m^{-M}\geq m^{-M}.
\end{equation}
Also $\sum_{\rm pairs} b_j(Q)\lesssim [W]_{\mathcal A_p} m^{Mu}$ for fixed $m$,
since $j$ and $Q$ determine the unique ancestor and $E_j$ are
disjoint. We claim
\[
 \sum_{\rm pairs}\nu_b(P)\lesssim m^d([W]_{\mathcal A_p}+\kappa),\quad d=M(2+u),
 \qquad\text{for each fixed }m.
\]
If $\nu_b(P)>2\mu(P)$, then $\nu_b(P)\le2(\nu_b(P)-\mu(P))$ and
\eqref{eq:tree-mass-difference} applies. Otherwise
\eqref{eq:tree-retained-mass} gives
\[
\nu_b(R)\geq\mu(R)\geq \frac12 m^{-M}\nu_b(P).
\]
Choose one such $R$ per $P$. Since the paths have length $m$,
each edge on a chain belongs to at most $m$ of them. By \eqref{e:tr6},
\[
 \sum_P\nu_b(P)\le2m^M\sum_P\nu_b(R)\lesssim m^M([W]_{\mathcal A_p}+\kappa).
\]
Multiplying by the bound $Cm^{M(1+u)}$ for the number of pairs gives the claim.

Choose $K>4p'(d+10)$. We first estimate the sum over the pairs $(Q,R)$
for which at least one inequality in \eqref{e:tr8} fails.
Since $\mu(R)\le\nu_b(R)\le\nu_b(P)$, Young's inequality gives
\[
 b_j(Q)^{1/p}\mu(R)^{1/p'}\le
 \begin{cases}
 m^{-K/p}\nu_b(P),& b_j(Q)<m^{-K}\nu_b(P),\\
 m^{-K/p'}b_j(Q),& b_j(Q)>m^K\nu_b(P),\\
 m^{-K/p'}(b_j(Q)+\nu_b(P)),& \nu_b(R)<m^{-K}\nu_b(P).
 \end{cases}
\]
Since $p\le p'$ and $Mu\le d$, summing \eqref{e:tr7} over these pairs gives
\[
 \eta\sum_{m\ge m_*}m^{-K/p'}\sum_{\rm pairs}(b_j(Q)+\nu_b(P))
 \lesssim\eta([W]_{\mathcal A_p}+\kappa)\sum_{m\ge m_*}m^{d-K/p'}
 \lesssim\eta([W]_{\mathcal A_p}+\kappa).
\]
For $L=0$, $\kappa=\lceil[W]_{\mathcal A_p}\rceil$, while for $L>0$, $\kappa=2L$.
Hence $[W]_{\mathcal A_p}\le\kappa\le2([W]_{\mathcal A_p}+L)$.
Using $(1+t)e^{-c_2t}\lesssim e^{-c_2t/2}$ for $t\ge0$ and $2/p-1\ge0$, we obtain
\begin{equation}\label{eq:tree-error-bound}
 \begin{aligned}
 \eta([W]_{\mathcal A_p}+\kappa)
 &\lesssim [W]_{\mathcal A_p}\left(1+\frac L{[W]_{\mathcal A_p}}\right)e^{-c_2L/[W]_{\mathcal A_p}}
 \lesssim [W]_{\mathcal A_p}e^{-c_2L/(2[W]_{\mathcal A_p})}\\
 &\le [W]_{\mathcal A_p}^{1/p}\kappa^{2/p-1}([W]_{\mathcal A_p}+\kappa)^{1/p'}
 e^{-c_2L/(2[W]_{\mathcal A_p})}.
 \end{aligned}
\end{equation}

\par\smallskip
\noindent\textbf{Step 3.}
We estimate the pairs excluded by the ancestor condition in Lemma~\ref{lem:tree-counting}.
Since $m\ge m_*>5$, $P$ is the smallest common ancestor of $Q,R$.
Number the children of each $P$ from $1$ to $2^n$ in lexicographic
order of their centers. For the rest of the proof, fix distinct
indices $i_1,i_2$ and consider only pairs with
$Q\subseteq U:=P_{i_1}$ and $R\subseteq V:=P_{i_2}$, where $P_i$
is the $i$th child of $P$. We sum over the $2^n(2^n-1)$ choices at the end.
If $\nu_b(U)<m^{-(2K+2)}\nu_b(P)$, then $\nu_b(U)\le m^{-1/4}\nu_b(P)$
and Case~1 of Lemma~\ref{lem:tree-counting} applies without excluding \eqref{e:tr9}.
Otherwise, since $R\subseteq V$, \eqref{e:tr8} gives
\[
 \nu_b(U)\ge m^{-(2K+2)}\nu_b(P),\qquad
 \nu_b(V)\ge\nu_b(R)\ge m^{-K}\nu_b(P).
\]
Since $U\ne V$, additivity gives, for every $P'\in{\rm ch}(P)$,
\begin{equation}\label{eq:tree-all-children}
 \nu_b(P')=\nu_b(P)-\sum_{\substack{S\in{\rm ch}(P)\\S\ne P'}}\nu_b(S)
 \le\nu_b(P)-\min\{\nu_b(U),\nu_b(V)\}\le(1-m^{-(2K+2)})\nu_b(P).
\end{equation}

Fix an integer $C_0>4(2K+d+12)$ and consider the latter pairs for which
some ancestor $S\in\mathcal T_b$ satisfies \eqref{e:tr9}.
For fixed $m$ and $H=2^i$ with $i\in\mathbb N_0$, choose one such $S(P)$
for each $P$ admitting an ancestor with
\[
 H\le k(P)-k(S(P))<2H.
\]
On a fixed chain, let $P_1\supsetneq\cdots\supsetneq P_s$ be all the cubes
whose paths from $S(P_i)$ to $P_i$ contain the edge at generation $t$. Then
\[
 k(S(P_s))\le t<k(P_1)<\cdots<k(P_s),\qquad
 S(P_s)\supsetneq P_1\supsetneq\cdots\supsetneq P_s.
\]
By \eqref{e:tr9} and \eqref{eq:tree-all-children},
\[
(2H)^{-3K}\le\frac{\nu_b(P_s)}{\nu_b(S(P_s))}
\le\prod_{i=1}^{s-1}\frac{\nu_b(P_{i+1})}{\nu_b(P_i)}
\le(1-m^{-(2K+2)})^{s-1}\le e^{-(s-1)m^{-(2K+2)}}.
\]
Hence $s\le1+3Km^{2K+2}\log(2H)$. Applying \eqref{e:tr6} with terminal cubes $P$ yields
\[
 \sum_{b\in\kappa\Z}\sum_{P:\,H\le k(P)-k(S(P))<2H}\nu_b(P)
 \lesssim ([W]_{\mathcal A_p}+\kappa)m^{2K+2}\frac{\log(2H)}{H}.
\]
Using \eqref{e:tr7} and \eqref{e:tr8}, the multiplicity bound $Cm^d$ and summing
$H\geq m^{C_0}/2$ gives total error at most
\[
 C\eta([W]_{\mathcal A_p}+\kappa)\sum_{m\geq m_*}
 m^{d+K/p+2K+2-C_0}\log(2m)\lesssim \eta([W]_{\mathcal A_p}+\kappa).
\]
The last expression is bounded by \eqref{e:tr3} by \eqref{eq:tree-error-bound}.

\par\smallskip
\noindent\textbf{Step 4.}
We prove \eqref{e:tr3} for the remaining pairs by estimating $X$ and $Y$
in \eqref{e:tr12} via Lemma~\ref{lem:tree-counting}~\textup{(i)} and~\textup{(ii)}, respectively.
These pairs satisfy \eqref{e:tr8}, and Step~3 excludes
\eqref{e:tr9} whenever $\nu_b(U)\ge m^{-(2K+2)}\nu_b(P)$.
For each $b\in\kappa\Z$, take $w(P,j)$ and $\mathcal R(P,j,Q)$ as in
Lemma~\ref{lem:tree-counting} and put
\[
 \Omega_P:=\bigcup_{j,Q:\,\mathcal R(P,j,Q)\ne\varnothing}(Q\cap E_j).
\]
By \eqref{e:tr1} and H\"older's inequality,
\[
 \begin{aligned}
 \sum_{R\in\mathcal R(P,j,Q)}c\int_R G(x)\|W^{1/p}(x)V_P^{-1}\|\dd x
 &\lesssim |P|^{1/a'}\eta\left(\sum_{R\in\mathcal R(P,j,Q)}\lambda(R)\right)^{1/a}\\
 &\le |P|^{1/p}\eta\left(\sum_{R\in\mathcal R(P,j,Q)}\mu(R)\right)^{1/p'}.
 \end{aligned}
\]
For the last inequality, since $r=p'/a>1$, H\"older's inequality with
exponents $r,r'$ gives
\[
 \begin{aligned}
 \left(\sum_{R\in\mathcal R(P,j,Q)}\lambda(R)\right)^{1/a}
 &=\left(\sum_{R\in\mathcal R(P,j,Q)}|R|^{1/r'}\mu(R)^{1/r}\right)^{1/a}\\
 &\le\left(\sum_{R\in\mathcal R(P,j,Q)}|R|\right)^{1/a-1/p'}
 \left(\sum_{R\in\mathcal R(P,j,Q)}\mu(R)\right)^{1/p'}.
 \end{aligned}
\]
The cubes $R$ are disjoint in $P$, and $1/a'+1/a-1/p'=1/p$.
For each $P$ admitting a pair, choose $(j_P,Q_P)$ attaining the maximum
\[
 Y_P:=\max_{j,Q:\,\mathcal R(P,j,Q)\ne\varnothing}
 w(P,j)\sum_{R\in\mathcal R(P,j,Q)}\nu_b(R)
 =w(P,j_P)\sum_{R\in\mathcal R_P}\nu_b(R),
 \qquad \mathcal R_P:=\mathcal R(P,j_P,Q_P).
\]
Since $\mu(R)\le\nu_b(R)$, by \eqref{eq:tree-dual-average} and H\"older's
inequality the sum for fixed $P$ in \eqref{eq:tree-fixed-m} over the remaining $m$ is at most
\[
 \begin{aligned}
 &C\eta |P|^{-1/p'}Y_P^{1/p'}
 \int_{\Omega_P}F(y)\|V_P W^{-1/p}(y)\|w(P,j(y))^{-1/p'}\dd y\\
 &\qquad\lesssim [W]_{\mathcal A_p}^{1/p}\eta Y_P^{1/p'}
 \left(\int_{\Omega_P}F(y)^pw(P,j(y))^{1-p}\dd y\right)^{1/p}.
 \end{aligned}
\]
Put
\begin{equation}\label{e:tr12}
 X:=\sum_P\int_{\Omega_P}F(y)^pw(P,j(y))^{1-p}\dd y,\qquad
 Y:=\sum_P Y_P.
\end{equation}
For fixed $b,y$, take $j=j(y)$ and $y\in Q\in\D_j$.
There are at most $\kappa$ cubes $P$ with $y\in\Omega_P$ and $b\le k(P)<b+\kappa$.
By $1<p\le2$, H\"older's inequality and \eqref{eq:tree-Q-count},
\[
 \sum_{\substack{P:\,y\in\Omega_P\\b\le k(P)<b+\kappa}}w(P,j)^{1-p}
 \le\kappa^{2-p}\left(\sum_{P:\,\mathcal R(P,j,Q)\ne\varnothing}
 \frac1{w(P,j)}\right)^{p-1}\lesssim\kappa^{2-p},
\]
where both sums are restricted to the same window. Thus
\[
 X\lesssim\kappa^{2-p}\int_{\rn}F(y)^p
 \sum_{b\in\kappa\Z}\mathbf1_{[b,b+2\kappa]}(j(y))\dd y
 \lesssim\kappa^{2-p}.
\]
Since the cubes in each $\mathcal R_P$ are disjoint, additivity,
\eqref{eq:tree-R-count} and \eqref{eq:tree-marked-bound} give
\[
 \begin{aligned}
 Y&=\sum_{b\in\kappa\Z}\sum_{\substack{T_0\in\D_{b+2\kappa}\\\nu_b(T_0)>0}}
 \nu_b(T_0)\sum_{\substack{P:\,b\le k(P)<b+\kappa\\T_0\subseteq R\text{ for some }R\in\mathcal R_P}}w(P,j_P)\\
 &\lesssim\sum_{b\in\kappa\Z}\sum_{\substack{T_0\in\D_{b+2\kappa}\\\nu_b(T_0)>0}}
 \nu_b(T_0)\#M(T_0)
 =\sum_{b\in\kappa\Z}\sum_{\substack{S,U\in\mathcal T_b\\ S\to U\ {\rm marked}}}
 \nu_b(U)\lesssim [W]_{\mathcal A_p}+\kappa.
 \end{aligned}
\]
Summing over $P$ by H\"older's inequality and using \eqref{e:tr12}, we obtain the bound
\[
 [W]_{\mathcal A_p}^{1/p}\eta X^{1/p}Y^{1/p'}
 \lesssim [W]_{\mathcal A_p}^{1/p}e^{-c_2L/[W]_{\mathcal A_p}}\kappa^{(2-p)/p}([W]_{\mathcal A_p}+\kappa)^{1/p'} .
\]
Combining this with \eqref{eq:tree-error-bound} proves \eqref{e:tr3}.
In particular, when $p=2$, the
estimate $X\lesssim1$ holds for the entire first block
$m_*\le m\le\lceil [W]_{\mathcal A_p}\rceil$.
For $\kappa=\lceil [W]_{\mathcal A_p}\rceil$, the bound in \eqref{e:tr3} is
\[
 C [W]_{\mathcal A_p}^{1/p}\kappa^{2/p-1}([W]_{\mathcal A_p}+\kappa)^{1/p'}
 \lesssim [W]_{\mathcal A_p}^{1/p+2/p-1+1/p'}=[W]_{\mathcal A_p}^{2/p}.
\]
For $\kappa=2^i\lceil [W]_{\mathcal A_p}\rceil$ and $i\ge1$, the sum is bounded by
\[
 C [W]_{\mathcal A_p}^{2/p}\sum_{i\ge1}2^{i/p}\exp(-c\,2^i)\lesssim [W]_{\mathcal A_p}^{2/p}.
\]
The bounds are uniform in the finite truncations. Monotone
convergence gives the assertion.
\end{proof}

\subsection{Single-annulus estimates}
For Proposition~\ref{prop:count}, we need an estimate for the samples on $\Lambda_l$.
Let $1<p<\infty$, $0<u<\infty$ and $W\in\mathcal A_p$.
Fix $l\in\mathbb N_0$ and choose $M$ as in \eqref{eq:common-shift}.
For $j\in\Z$, let $\mathcal E_j\subseteq\D_j$, $a_{j\nu}\ge0$ and
$\|\{a_{j\nu}\}_{\nu\in\Lambda_l}\|_{\ell^u}\le 2^{-ln}$.
Let $f=(f_j)_{j\in\Z}$ be a sequence of nonnegative measurable functions.
For $x\in R\in\mathcal E_j$ and $z\in[0,2^{-j-M})^n$, define
\begin{equation}\label{eq:sample-shell}
 S_l f(j,x,z):=2^{-Mn}\sum_{\nu\in\Lambda_l}a_{j\nu}
 \sum_{y\in(R+2^{-j}\nu)\cap(z+2^{-j-M}\Z^n)}
 \|W^{1/p}(x)W^{-1/p}(y)\|f_j(y).
\end{equation}
Set $S_l f(j,x,z):=0$ for $x\notin\bigcup_{R\in\mathcal E_j}R$.
We use the measure $\mu$ defined, for $H\ge0$, by
\begin{equation}\label{eq:sample-measure}
 \int H(j,z)\dd\mu(j,z):=\sum_{j\in\Z}\mathbb E_j[H(j,z)]
 :=\sum_{j\in\Z}\fint_{[0,2^{-j-M})^n}H(j,z)\dd z.
\end{equation}

\begin{lemma}\label{prop:small-q-banach-mass}
Let $1<p<\infty$, $0<q\le1$, $0<u<\infty$, $1/q<1+1/u$ and $W\in\mathcal A_p$.
Fix $l\in\mathbb N_0$ and $\mathcal E_j\subseteq\D_j$ for $j\in\Z$.
Let $S_l$ and $\mu$ be defined by \eqref{eq:sample-shell} and
\eqref{eq:sample-measure}, respectively, with $a_{j\nu}\ge0$ and
$\sup_{j\in\Z}\|\{a_{j\nu}\}_{\nu\in\Lambda_l}\|_{\ell^u}\le2^{-ln}$.
Suppose that for some $0<b_l\leq1$,
\begin{equation}\label{eq:annulus-mass}
 \sup_{\vec v\ne0}\frac{w_{\vec v}(R)}{w_{\vec v}(R^{(l)})}\leq b_l
 \quad\text{for every }R\in\mathcal E_j,\ j\in\Z .
\end{equation}
There exist $\delta>0$ and $C_0>0$, independent of $W$ and $l$,
such that for every nonnegative sequence $f=(f_j)_{j\in\Z}\in L^p(\ell^q)$,
\begin{equation}\label{eq:small-annulus}
 \|S_l f\|_{L^p_x(L^q_\mu)}
 \lesssim [W]_{\mathcal A_p}^{1/q}(1+l)^{C_0}b_l^\delta
 \|\{f_j\}\|_{L^p(\ell^q)} .
\end{equation}
\end{lemma}
\begin{proof}
By monotone convergence, it suffices to consider finitely many nonzero $f_j$.

\noindent\textbf{Case 1.} $q=1$.
By \eqref{eq:mesh-average}, for $x\in R\in\mathcal E_j$,
\begin{equation}\label{eq:annulus-average}
 \mathbb E_j[S_l f(j,x,z)]=\sum_{\nu\in\Lambda_l}a_{j\nu}
 \fint_{R+2^{-j}\nu}\|W^{1/p}(x)W^{-1/p}(y)\|f_j(y)\dd y.
\end{equation}
Let $H\ge0$ with $\|H\|_{L^{p'}}=1$. For $y\in Q\in\D_j$, put
\[
 \mathcal I_j(Q):=\{\nu\in\Lambda_l:Q-2^{-j}\nu\in\mathcal E_j\}.
\]
By Tonelli's theorem,
\begin{equation}\label{eq:annulus-pairing}
 \begin{aligned}
 &\int_{\rn}H(x)\sum_j\mathbb E_j[S_l f(j,x,z)]\dd x\\
 &\quad=\sum_j\sum_{Q\in\D_j}\int_Q f_j(y)
 \sum_{\nu\in\mathcal I_j(Q)}a_{j\nu}
 \fint_{Q-2^{-j}\nu}\|W^{1/p}(x)W^{-1/p}(y)\|H(x)\dd x\dd y .
 \end{aligned}
\end{equation}
Fix $j,Q$ and $y\in Q$. Let $P$ be the cube centered at $y$ of side
length $C_n2^{l-j}$ so that $R^{(l)}\subseteq P$ for every
$R=Q-2^{-j}\nu$, $\nu\in\mathcal I_j(Q)$. Put
\[
 \rho:=1+\frac{c}{[W]_{\mathcal A_p}},\qquad
 \rho_0:=\frac{1+\rho}2,\qquad a:=(p\rho_0)',\qquad
 v:=\max\{1,u/(p\rho_0)\}.
\]
By \eqref{eq:annulus-mass} with $\vec v=W^{-1/p}(y)\vec e_i$,
\[
 \int_R\|W^{1/p}(x)W^{-1/p}(y)\|^p\dd x
 \lesssim\sum_{i=1}^N w_{W^{-1/p}(y)\vec e_i}(R)
 \lesssim b_l\int_P\|W^{1/p}(x)W^{-1/p}(y)\|^p\dd x.
\]
Taking $c>0$ sufficiently small and applying \eqref{eq:direction} to
these vectors as in the proof of \eqref{eq:tree-column-rh}, we obtain
\[
 \fint_P\|W^{1/p}(x)W^{-1/p}(y)\|^{p\rho}\dd x
 \lesssim\left(\fint_P\|W^{1/p}(x)W^{-1/p}(y)\|^p\dd x\right)^\rho.
\]
Since $2\rho_0=1+\rho$, the Cauchy--Schwarz inequality gives
\begin{equation}\label{eq:annulus-restriction}
 \begin{aligned}
 &\frac1{|P|}\int_R\|W^{1/p}(x)W^{-1/p}(y)\|^{p\rho_0}\dd x\\
 &\quad\le\left(\frac1{|P|}\int_R\|W^{1/p}(x)W^{-1/p}(y)\|^p\dd x\right)^{1/2}
 \left(\fint_P\|W^{1/p}(x)W^{-1/p}(y)\|^{p\rho}\dd x\right)^{1/2}\\
 &\quad\lesssim b_l^{1/2}\left(\fint_P\|W^{1/p}(x)W^{-1/p}(y)\|^p\dd x\right)^{\rho_0}.
 \end{aligned}
\end{equation}
For $\nu\in\mathcal I_j(Q)$, denote the left-hand side by $I_\nu$.
Since the cubes $Q-2^{-j}\nu$ are pairwise disjoint,
\[
 \sum_{\nu\in\mathcal I_j(Q)}I_\nu
 \le\fint_P\|W^{1/p}(x)W^{-1/p}(y)\|^{p\rho_0}\dd x
 \lesssim\left(\fint_P\|W^{1/p}(x)W^{-1/p}(y)\|^p\dd x\right)^{\rho_0}.
\]
By $p\rho_0 v\ge u$, H\"older's inequality and \eqref{eq:annulus-restriction},
\[
 \begin{aligned}
 \sum_{\nu\in\mathcal I_j(Q)}(2^{ln}a_{j\nu})^{p\rho_0}I_\nu
 &\le\|\{2^{ln}a_{j\nu}\}_{\nu\in\Lambda_l}\|_{\ell^{p\rho_0v}}^{p\rho_0}
 \|\{I_\nu\}\|_{\ell^\infty}^{1/v}\|\{I_\nu\}\|_{\ell^1}^{1-1/v}\\
 &\lesssim b_l^{1/(2v)}
 \left(\fint_P\|W^{1/p}(x)W^{-1/p}(y)\|^p\dd x\right)^{\rho_0}.
 \end{aligned}
\]
Since $|P|/|Q|\asymp2^{ln}$, another application of H\"older's inequality gives
\[
 \begin{aligned}
 &\sum_{\nu\in\mathcal I_j(Q)}a_{j\nu}
 \fint_{Q-2^{-j}\nu}\|W^{1/p}(x)W^{-1/p}(y)\|H(x)\dd x\\
 &\quad\lesssim\left(\sum_{\nu\in\mathcal I_j(Q)}(2^{ln}a_{j\nu})^{p\rho_0}I_\nu\right)^{1/(p\rho_0)}
 \left(\fint_P H(x)^a\dd x\right)^{1/a}\\
 &\quad\lesssim b_l^{\delta_1}\sup_{P\ni y}
 \left(\fint_P\|W^{1/p}(x)W^{-1/p}(y)\|^p\dd x\right)^{1/p}
 \left(\fint_P H(x)^a\dd x\right)^{1/a},
 \end{aligned}
\]
where $\delta_1:=1/(2\max\{p(1+c),u\})\le1/(2p\rho_0v)$.
Taking $c$ sufficiently small gives $p'/2\le a<p'$. Since
$\|W^{1/p}(x)W^{-1/p}(y)\|=\|\widetilde W^{1/p'}(y)\widetilde W^{-1/p'}(x)\|$,
Lemma~\ref{lem:mixed-maximal} applied with $(p',\widetilde W,a)$
bounds the $L^{p'}$ norm of the supremum by
\[
 C[\widetilde W]_{\mathcal A_{p'}}^{1/p'}
 \|\mathcal M(H^a)^{1/a}\|_{L^{p'}} .
\]
Since $p'/a-1\asymp[W]_{\mathcal A_p}^{-1}$, Lemma~\ref{lem:hl-norm} gives
\[
 [\widetilde W]_{\mathcal A_{p'}}^{1/p'}\|\mathcal M(H^a)\|_{L^{p'/a}}^{1/a}
 \lesssim [W]_{\mathcal A_p}^{1/p}(p'/a-1)^{-1/a}\|H\|_{L^{p'}}
 \lesssim [W]_{\mathcal A_p}\|H\|_{L^{p'}}.
\]
Substituting into \eqref{eq:annulus-pairing} and taking the supremum over $H$, we obtain
\begin{equation}\label{eq:annulus-one}
 \|S_l f\|_{L^p_x(L^1_\mu)}\lesssim [W]_{\mathcal A_p}b_l^{\delta_1}
 \Big\|\sum_j f_j\Big\|_{L^p}.
\end{equation}

\par\smallskip
\noindent\textbf{Case 2.} $0<q<1$.
Choose $0<q_0<q$ with $1/q_0<1+1/u$.
We first estimate $S_l$ at $q_0$. By positivity, we may take $\mathcal E_j=\D_j$.
For the coordinate vectors $\vec e_i$, we have
\[
 \|W^{1/p}(x)W^{-1/p}(y)\|f_j(y)
 \le\sum_{i=1}^N|W^{1/p}(x)W^{-1/p}(y)\vec e_i f_j(y)|.
\]
Since $\#\Lambda_l\lesssim 2^{ln}$ and $1/q_0<1+1/u$,
\[
 \sum_{\nu\in\Lambda_l}a_{j\nu}^{q_0}
 \lesssim 2^{ln(1-q_0/u)_+}\|\{a_{j\nu}\}_{\nu\in\Lambda_l}\|_{\ell^u}^{q_0}
 \le 2^{-ln[q_0-(1-q_0/u)_+]}\le1.
\]
Let $J$ be the finite nonempty set of indices with $f_j\not\equiv0$.
Start the stopping argument at generation $k_0:=\min J-l-1$.
For $S\in\D_{k_0}$, $R\in\D_j$ with $R\subseteq S$ and $\nu\in\Lambda_l$,
\[
 2^{-j}|\nu|_\infty<2^{l+1-j}\le\ell(S),\qquad R+2^{-j}\nu\subseteq3S,\qquad j\in J.
\]
Apply Step~2 of the proof of Proposition~\ref{prop:mass-small-u} to each
$\vec g_j:=W^{-1/p}\vec e_i f_j$, with $\mathcal I_j=\Lambda_l$ and
\[
 r:=1-\frac{1-q_0}{4(1+l)},\qquad \frac1c:=\frac1r-\frac1{p'},\qquad
 F(x):=\left(\sum_j f_j(x)^{q_0}\right)^{1/q_0}.
\]
The estimate \eqref{eq:stop-local} follows from \eqref{eq:mesh-power} with
$r$ replaced by $q_0$. For a stopping cube $S$, put $V:=V_{3S}$ and
\[
 b_S:=\left(\fint_{3S}\|V_{3S}W^{-1/p}(x)\|^r F(x)^r\dd x\right)^{1/r}
 \lesssim [W]_{\mathcal A_p}^{1/p}\left(\fint_{3S}F(x)^c\dd x\right)^{1/c}
\]
by H\"older's inequality and \eqref{eq:dual-average}.
For $T\in\mathcal C(S)$ and $\nu\in\mathcal I_{j,i}(R)$ as in \eqref{eq:stop-tail},
$2^{j-k(T)+i}\asymp1+|\nu|\asymp2^l$. Hence, by \eqref{eq:mesh-power}
and $a_{j\nu}\le2^{-ln}$,
\[
 L_{j,\mathcal I_{j,i}(R)}(V)(x)
 \lesssim 2^{-ln}2^{(j-k(T)+i)n/r}b_S
 \lesssim 2^{ln(1/r-1)}b_S\lesssim b_S,\qquad x\in T.
\]
Since $\sum_{j\ge k(T),\,i\ge0:\,j-k(T)+i\le l+C}1\lesssim(1+l)^2$,
iteration as in Proposition~\ref{prop:mass-small-u} gives a sparse family $\mathcal S$ with
\begin{equation}\label{eq:annulus-sparse}
 \int S_l f(j,x,z)^{q_0}\dd\mu(j,z)
 \lesssim(1+l)^2\sum_{S\in\mathcal S}\mathbf1_S(x)b_S^{q_0}
 \|W^{1/p}(x)V_{3S}^{-1}\|^{q_0}.
\end{equation}
Here the same stopping cubes may be used for all coordinate vectors by
summing their localized $q_0$th powers in \eqref{eq:stop-local}.

For $\vec v\ne0$ and $E\subseteq T$ with $|E|\ge |T|/2$,
H\"older's inequality and \eqref{eq:direction-class} give
\[
 \frac{w_{\vec v}(E)}{w_{\vec v}(T)}
 \geq \frac{1}{[w_{\vec v}]_{A_p}}\left(\frac{|E|}{|T|}\right)^p
 \geq \frac{2^{-p}}{[W]_{\mathcal A_p}}.
\]
For each fixed $S$, put
\[
 f_S(x):=\sum_{i=1}^N w_{V_{3S}^{-1}\vec e_i}(x)
 \asymp\|W^{1/p}(x)V_{3S}^{-1}\|^p,\qquad
 \int_S f_S(x)\dd x\lesssim |S|.
\]
Applying Lemma~\ref{lem:sparse-synthesis} to $b_S^pf_S$ with $\tau:=q_0/p$
and using \eqref{eq:annulus-sparse}, we obtain
\[
 \|S_l f\|_{L^p_x(L^{q_0}_\mu)}^{q_0}
 \lesssim(1+l)^2[W]_{\mathcal A_p}^{1-\tau}
 \left(\sum_{S\in\mathcal S}|S|b_S^p\right)^\tau.
\]
For the pairwise disjoint sets $E_S\subseteq S$ with $|E_S|\ge |S|/2$,
\[
 \sum_{S\in\mathcal S}|S|b_S^p
 \lesssim[W]_{\mathcal A_p}\sum_{S\in\mathcal S}\int_{E_S}\mathcal M(F^c)(x)^{p/c}\dd x
 \le[W]_{\mathcal A_p}\|\mathcal M(F^c)\|_{L^{p/c}}^{p/c}.
\]
Since $p/c-1\asymp(1+l)^{-1}$, Lemma~\ref{lem:hl-norm} gives
$\|\mathcal M(F^c)\|_{L^{p/c}}^{1/c}\lesssim(1+l)^{1/c}\|F\|_{L^p}$. Consequently,
\begin{equation}\label{eq:annulus-qzero}
 \|S_l f\|_{L^p_x(L^{q_0}_\mu)}
 \lesssim [W]_{\mathcal A_p}^{1/q_0}(1+l)^{2/q_0+1/c}
 \|\{f_j\}\|_{L^p(\ell^{q_0})}.
\end{equation}
Choose $\lambda\in(0,1)$ such that $1/q=(1-\lambda)/q_0+\lambda$.
For $F_q(x):=\|\{f_j(x)\}\|_{\ell^q}$, put $u_j:=f_j/F_q$ on $\{F_q>0\}$ and
$u_j:=0$ elsewhere. Since $q(1-\lambda)/q_0+q\lambda=1$, H\"older's inequality gives
\[
 S_l f\le \big(S_l(\{F_q u_j^{q/q_0}\})\big)^{1-\lambda}
            \big(S_l(\{F_q u_j^q\})\big)^\lambda,\qquad
 \|\{F_q u_j^{q/q_0}\}\|_{\ell^{q_0}}=\|\{F_q u_j^q\}\|_{\ell^1}=F_q.
\]
Applying H\"older's inequality first in $(j,z)$ and then in $x$,
and using \eqref{eq:annulus-qzero} and \eqref{eq:annulus-one}, we obtain
\[
 \|S_l f\|_{L^p_x(L^q_\mu)}
 \lesssim [W]_{\mathcal A_p}^{1/q} (1+l)^{(1-\lambda)(2/q_0+1/c)} b_l^{\lambda\delta_1}
 \|\{f_j\}\|_{L^p(\ell^q)} .
\]
This proves \eqref{eq:small-annulus} with $\delta:=\lambda\delta_1$,
since $1/c$ is bounded.
\end{proof}

\subsection{The case \texorpdfstring{$0<q<1$}{0 < q < 1}}
In this subsection, the marking condition on the directional weights
$w_{\vec v}$ in Lemma~\ref{lem:marked} replaces the condition on $\nu_b$
in Lemma~\ref{lem:window-increments}.

\begin{lemma}\label{lem:marked}
Let $1<p<\infty$ and $W\in\mathcal A_p$. For $P\in\D$ and each dyadic child
$T$ of $P$, we say that the edge $P\to T$ is \emph{marked} if
\[
 \sup_{\vec v\ne0}\frac{w_{\vec v}(T)}{w_{\vec v}(P)}\ge 2^{-3n/4}.
\]
Then for every dyadic cube $S$ and every $\vec e\ne0$,
\begin{equation}\label{eq:marked-matrix-count}
 \sum_{\substack{P\subseteq S,\ T\in{\rm ch}(P)\\P\to T\ {\rm marked}}} w_{\vec e}(T)\lesssim [W]_{\mathcal A_p} w_{\vec e}(S).
\end{equation}
\end{lemma}
\begin{proof}
\noindent\textbf{Step 1.} Set $w_{\vec 0}:=0$ and put
\[
 Z_P:=\int_{\mathbb C^N}e^{-w_{\vec v}(P)/|P|}\dd\vec v,\qquad
 \dd\pi_P(\vec v):=Z_P^{-1}e^{-w_{\vec v}(P)/|P|}\dd\vec v.
\]
By the reducing property, $w_{\vec v}(P)/|P|\asymp|V_P\vec v|^p$.
Thus $0<Z_P<\infty$ and $\int_{\mathbb C^N}\dd\pi_P(\vec v)=1$.
For $T\in{\rm ch}(P)$, put
\[
 H_T(\vec v):=\frac{w_{\vec v}(T)}{|T|}-\frac{w_{\vec v}(P)}{|P|},\qquad
 a_T:=\int_{\mathbb C^N}H_T(\vec v)\dd\pi_P(\vec v).
\]
Since $\sum_{T\in{\rm ch}(P)}w_{\vec v}(T)=w_{\vec v}(P)$, we have
$\sum_{T\in{\rm ch}(P)}a_T=0$. We claim that
\begin{equation}\label{eq:marked-potential}
 \log\frac{Z_P}{Z_T}=-\log\int_{\mathbb C^N}e^{-H_T(\vec v)}\dd\pi_P(\vec v)
 \le a_T-c a_T^2-c\mathbf1_{\{P\to T\ {\rm marked}\}}.
\end{equation}
By the reducing property, for $\vec z:=V_P\vec v$,
\[
 \frac{w_{V_P^{-1}\vec z}(P)}{|P|}\asymp|\vec z|^p,\qquad
 0\le\frac{w_{\vec v}(T)}{|T|}\le 2^n\frac{w_{\vec v}(P)}{|P|},\qquad |a_T|\lesssim1.
\]
Put $\widetilde H_T(\vec z):=H_T(V_P^{-1}\vec z)$.
On $|\vec z|\le2$, the transformed density is bounded below and
$|H_T(\vec v)-a_T|\le C$. Using $e^{-s}\ge1-s+c_Cs^2\mathbf1_{\{|s|\le C\}}$
and $\int(H_T-a_T)\dd\pi_P=0$, we obtain
\[
 \int e^{a_T-H_T}\dd\pi_P\ge1+c\int_{|\vec z|\le2}
 |\widetilde H_T(\vec z)-a_T|^2\dd\vec z.
\]
Since $\widetilde H_T(t\vec\omega)=t^p\widetilde H_T(\vec\omega)$ and
$1,t^p$ are linearly independent in $L^2((0,2),t^{2N-1}\dd t)$,
\[
\begin{aligned}
a_T-\log\frac{Z_P}{Z_T}
&\gtrsim\int_{|\vec z|\le2}|\widetilde H_T(\vec z)-a_T|^2\dd\vec z\\
&\gtrsim a_T^2+\int_{|\vec\omega|=1}|\widetilde H_T(\vec\omega)|^2\dd\vec\omega.
\end{aligned}
\]
If $P\to T$ is marked, then
$\sup_{|\vec\omega|=1}\widetilde H_T(\vec\omega)\gtrsim2^{n/4}-1$.
For $Q\in\{P,T\}$, the norms $\vec z\mapsto(w_{V_P^{-1}\vec z}(Q)/|Q|)^{1/p}$
are uniformly Lipschitz. Thus $\widetilde H_T$ is bounded below by a
positive constant on a spherical cap of uniform radius, proving \eqref{eq:marked-potential}.

\par\smallskip
\noindent\textbf{Step 2.} Put $p_T:=w_{\vec e}(T)/w_{\vec e}(P)$.
In the next two displays the sums run over $T\in{\rm ch}(P)$.
Since $|a_T|\lesssim1$, Young's inequality and Pinsker's inequality
\cite[Theorem~7.10]{PW} give
\[
 \begin{aligned}
 \sum_T p_Ta_T&=\sum_T(p_T-2^{-n})a_T
 \le \tfrac c2\sum_T p_Ta_T^2+C\sum_T(p_T-2^{-n})^2\\
 &\le\tfrac c2\sum_T p_Ta_T^2+C'\sum_Tp_T\log(2^np_T).
 \end{aligned}
\]
For the first inequality, use Young's inequality when $p_T\ge2^{-n-1}$
and $|p_T-2^{-n}|\ge2^{-n-1}$ otherwise. Hence \eqref{eq:marked-potential} yields
\begin{equation}\label{eq:marked-entropy}
 \sum_Tp_T\log\frac{Z_P}{Z_T}+c\sum_{T:\,P\to T\ {\rm marked}}p_T
 \le C\sum_Tp_T\log(2^np_T).
\end{equation}
Fix $S\in\D$ and $J>k(S)$. For $x\in S$, let $T(x)\in\D_J$ contain $x$ and put
\[
 \dd\mu(x):=\frac{w_{\vec e}(x)}{w_{\vec e}(S)}\dd x,\qquad
 \dd\lambda(x):=\frac{\dd x}{|S|},\qquad
 D:=\int_S\log\left(\frac{\dd\mu}{\dd\lambda}\right)\dd\mu.
\]
Multiplying \eqref{eq:marked-entropy} by $\mu(P)$ and summing over
$P\subseteq S$ with $k(P)<J$, we obtain by telescoping and Jensen's inequality
\begin{equation}\label{eq:marked-telescope}
 \int_S\log\frac{Z_S}{Z_{T(x)}}\dd\mu(x)
 +c\sum_{\substack{P\subseteq S,\ k(P)<J\\ P\to T\ {\rm marked}}}\mu(T)
 \le C\sum_{\substack{T\in\D_J\\T\subseteq S}}\mu(T)\log\frac{\mu(T)}{\lambda(T)}
 \le CD.
\end{equation}
By Jensen's inequality and \eqref{eq:direction}, for $\rho:=1+c/[W]_{\mathcal A_p}$,
\[
 D\le\frac1{\rho-1}\log\int_S
 \left(\frac{\dd\mu}{\dd\lambda}\right)^\rho\dd\lambda
 \lesssim [W]_{\mathcal A_p}.
\]

\par\smallskip
\noindent\textbf{Step 3.} For $T\in\D_J$ with $T\subseteq S$, the reducing property gives
\[
 \frac{Z_T}{Z_S}\asymp|\det(V_S V_T^{-1})|^2
 \le\|V_S V_T^{-1}\|^{2N},\qquad
 \|V_S V_T^{-1}\|\lesssim\left(\fint_T\|V_SW^{-1/p}(x)\|^{p'}\dd x\right)^{1/p'}.
\]
The second inequality follows by inserting $W^{-1/p}(x)W^{1/p}(x)$,
averaging over $T$ and applying H\"older's inequality. By \eqref{eq:dual-average},
\[
 \int_S\left(\frac{Z_{T(x)}}{Z_S}\right)^{p'/(2N)}\dd\lambda(x)
 \lesssim\fint_S\|V_SW^{-1/p}(x)\|^{p'}\dd x
 \lesssim [W]_{\mathcal A_p}^{p'/p}.
\]
By Jensen's inequality,
\[
 \frac{p'}{2N}\int_S\log\frac{Z_{T(x)}}{Z_S}\dd\mu(x)-D
 \le\log\int_S\left(\frac{Z_{T(x)}}{Z_S}\right)^{p'/(2N)}\dd\lambda(x)
 \lesssim 1+\log[W]_{\mathcal A_p}.
\]
Substituting into \eqref{eq:marked-telescope} and letting $J\to\infty$
proves \eqref{eq:marked-matrix-count}.
\end{proof}

\begin{corollary}\label{cor:active-levels}
Let $1<p<\infty$ and $W\in\mathcal A_p$. Put
$m_W:=\lceil[W]_{\mathcal A_p}\rceil$.
For $j\in\Z$ and $R\in\D_j$, call $j$ \emph{active} on $R$ if some
$1\leq h\leq m_W$ satisfies
\[
 \sup_{\vec e\ne0} w_{\vec e}(R)/w_{\vec e}(R^{(h)})\geq 2^{-nh/2},
\]
where $R^{(h)}$ denotes its $h$th dyadic ancestor.
For $x\in S\in\D$, put
\[
 N_S(x):=\#\{j>k(S):j\text{ is active on the cube of }\D_j\text{ containing }x\}.
\]
There exists $K=\lceil C[W]_{\mathcal A_p}\rceil$
such that for every $\vec e\ne0$ and $k\in\mathbb N_0$,
\[
 w_{\vec e}\{x\in S:N_S(x)\geq kK\}\leq 2^{-k}w_{\vec e}(S).
\]
\end{corollary}
\begin{proof}
Let $j$ be active on $R$ and choose $h$ as above. Write
$R^{(h)}=T_0\supset\cdots\supset T_h=R$ and let $b$ count the
marked edges of this path. By the definition of a marked edge,
\[
 2^{-nh/2}\le\sup_{\vec e\ne0}\frac{w_{\vec e}(R)}{w_{\vec e}(R^{(h)})}
 \le\prod_{i=1}^h\sup_{\vec e\ne0}\frac{w_{\vec e}(T_i)}{w_{\vec e}(T_{i-1})}
 \le 2^{-3n(h-b)/4}.
\]
Thus $b\ge h/3$. Fix $x\in S$ and let $J$ be any finite set of active
levels $j>k(S)+m_W$ at $x$. For each $j\in J$, choose $h_j$ as above.
Since $h_j\le m_W$, we have
\[
 I_j:=[j-h_j+1,j]\cap\Z\subseteq(k(S),\infty),\qquad
 \# I_j=h_j\le 3\sum_{\substack{T\subsetneq S,\ T\ {\rm marked}\\ k(T)\in I_j}}\mathbf1_T(x).
\]
Starting with $J_0:=J$, put $j_i:=\max J_{i-1}$ and
$J_i:=J_{i-1}\setminus I_{j_i}$ until $J_d=\varnothing$.
Since $j_{i+1}<j_i-h_{j_i}+1$, the intervals $I_{j_i}$ are pairwise
disjoint. Hence
\[
 J\subseteq\bigsqcup_{i=1}^d I_{j_i},\qquad
 \#J\le\sum_{i=1}^d h_{j_i}\le 3\sum_{\substack{T\subsetneq S\\T\ {\rm marked}}}\mathbf1_T(x).
\]
Taking the supremum over $J$ and adding the first $m_W$ levels gives
\[
 N_S(x)\le m_W+3\sum_{\substack{T\subsetneq S\\T\ {\rm marked}}}\mathbf1_T(x).
\]
Integration and Lemma~\ref{lem:marked} give
\[
\int_S N_S(x)w_{\vec e}(x)\dd x\lesssim [W]_{\mathcal A_p} w_{\vec e}(S)
\]
for every direction $\vec e\ne0$. Choose $K=\lceil C [W]_{\mathcal A_p}\rceil$ with $C$
sufficiently large.
For $x\in S$ with $N_S(x)\ge K$, let $j_K(x)$ be the $K$th active
level strictly greater than $k(S)$ at $x$. Put
\[
 \mathcal T(S):=\{Q_{j_K(x)}(x):x\in S,\ N_S(x)\ge K\}.
\]
For $T=Q_{j_K(x)}(x)$ and $y\in T$, we have $Q_l(y)=Q_l(x)$ for
$k(S)<l\le k(T)$. Hence $j_K(y)=k(T)$ and $N_S(y)=K+N_T(y)$.
In particular,
\[
 \{x\in S:N_S(x)\ge K\}=\bigsqcup_{T\in\mathcal T(S)}T.
\]
Thus,
\[
 \sum_{T\in\mathcal T(S)}w_{\vec e}(T)
 \leq K^{-1}\int_S N_S(x)w_{\vec e}(x)\dd x
 \leq \frac{C [W]_{\mathcal A_p}}{K}w_{\vec e}(S)\le\frac12 w_{\vec e}(S).
\]
For $k\ge1$, induction gives
\begin{align*}
 w_{\vec e}(\{x\in S:N_S(x)\ge kK\})
 &=\sum_{T\in\mathcal T(S)}w_{\vec e}(\{x\in T:N_T(x)\ge(k-1)K\})\\
 &\le2^{1-k}\sum_{T\in\mathcal T(S)}w_{\vec e}(T)\le2^{-k}w_{\vec e}(S).\qedhere
\end{align*}
\end{proof}

\begin{proposition}\label{prop:count}
Let $1<p\le2$, $0<q<1$, $0<u<\infty$, $1/q<1+1/u$, $\alpha\in\R$ and
$W\in\mathcal A_p$. Let $m\in L^\infty(\rn)$ satisfy $\mathcal K_u^{n,\infty}[m]<\infty$.
Then, for every $\vec f\in\dot F_p^{\alpha,q}(W)$,
\[
 \|T_m\vec f\|_{\dot F_p^{\alpha,q}(W)}
 \lesssim [W]_{\mathcal A_p}^{2/p+1/q-1}\mathcal K_u^{n,\infty}[m]
 \|\vec f\|_{\dot F_p^{\alpha,q}(W)}.
\]
\end{proposition}
\begin{proof}
For $j\in\Z$, let $a_{j\nu}\ge0$ satisfy
$\|\{a_{j\nu}\}_{\nu\in\Lambda_l}\|_{\ell^u}\le2^{-ln}$ for every $l\in\mathbb N_0$.
For $x\in R\in\D_j$ in the standard dyadic grid, define
\[
 \mathcal H_j f_j(x):=\sum_{\nu\in\mathbb Z^n} a_{j\nu}
 \fint_{R+2^{-j}\nu}
 \|W^{1/p}(x)W^{-1/p}(y)\|f_j(y)\dd y .
\]
For $x\in Q_{j,i}$ and $y\in Q_{j,i+\nu}$,
\[
 \big|2^j|x-y|_\infty-|\nu|_\infty\big|\le1.
\]
Hence each annulus in Lemma~\ref{lem:tree-grid} meets only a bounded
number of neighboring $\Lambda_l$, and $|\nu|_\infty\le2$ on the central ball.
Thus, by Proposition~\ref{prop:tree}, for every finite sequence of
nonnegative functions $f_j\in L^p(\rn)$,
\begin{equation}\label{eq:count-positive}
 \left\|\sum_j\mathcal H_j f_j\right\|_{L^p}
 \lesssim [W]_{\mathcal A_p}^{2/p}\left\|\sum_j f_j\right\|_{L^p}.
\end{equation}

By homogeneity, we may suppose that $\mathcal K_u^{n,\infty}[m]=1$.
Fix a finite interval $I\subset\Z$. As in Lemma~\ref{lem:finite-window},
take $\vec f$ in the Schwartz class with compact Fourier support away from the origin
and put $\vec g_j:=2^{j\alpha}\phi_j*\vec f$ for $j\in I$.
Use $m_W$, $K$ and the active levels of Corollary~\ref{cor:active-levels}.

\par\smallskip
\noindent\textbf{Step 1.} We estimate the active levels using
Corollary~\ref{cor:active-levels} and \eqref{eq:count-positive}.
By Lemma~\ref{lem:kernel-annuli}, the coefficients
in \eqref{eq:kernel-samples} satisfy
$\sup_{j,l}2^{ln}\|\{a_{j\nu}\}_{\nu\in\Lambda_l}\|_{\ell^u}\le C$.
After dividing these coefficients by $C$, put $f_j:=|W^{1/p}\vec g_j|$ and
$Z_{jl}(x,z):=S_l f(j,x,z)$ with $\mathcal E_j=\D_j$ in \eqref{eq:sample-shell}.
Using the same $z$ for all $l$ in
\eqref{eq:common-shift}, Jensen's inequality and $\ell^q\hookrightarrow\ell^1$, we obtain
\begin{equation}\label{eq:count-split}
 \begin{aligned}
 |W^{1/p}(x)(K_j*\vec g_j)(x)|^q
 &\lesssim\mathbb E_j\left[\left(\sum_l Z_{jl}(x,z)\right)^q\right]\\
 &\le\begin{cases}
 (\sum_l\mathbb E_j[Z_{jl}(x,z)])^q,&\text{on active cubes},\\
 \sum_l\mathbb E_j\left[Z_{jl}(x,z)^q\right],&\text{on inactive cubes}.
 \end{cases}
 \end{aligned}
\end{equation}
Let $\mathcal E_j$ consist of the cubes of $\D_j$ on which $j$ is active. Put
\[
 H_j(x):=\mathbf1_{\bigcup_{R\in\mathcal E_j}R}(x)
 \sum_{l\ge0}\mathbb E_j[Z_{jl}(x,z)].
\]
By \eqref{eq:annulus-average}, $0\le H_j\le\mathcal H_j f_j$. Hence, by \eqref{eq:count-positive},
\begin{equation}\label{eq:count-active-one}
 \Big\|\sum_{j\in I}H_j\Big\|_{L^p}\lesssim [W]_{\mathcal A_p}^{2/p}\Big\|\sum_{j\in I}f_j\Big\|_{L^p}.
\end{equation}
Order the active indices in $I$ as $j_1(x)<j_2(x)<\cdots$ and set
\[
 V_i(x):=\sum_{(i-1)K<s\le iK}H_{j_s(x)}(x),
\]
omitting missing indices. For $i\ge1$, put
\[
 \mathcal S_i:=\bigcup_{j\in I}\{S\in\D_j:j_{iK}(x)=j\text{ for some }x\in S\}.
\]
If $S\in\mathcal S_i\cap\D_j$ and $x,y\in S$, then for every
$l\in I$ with $l\le j$, both points belong to $S^{(j-l)}\in\D_l$.
Thus $l$ is active at $x$ if and only if it is active at $y$. Hence
\[
 j_s(x)=j_s(y)\quad(1\le s\le iK),\qquad j_{iK}(x)=j_{iK}(y)=k(S).
\]
In particular, if $x\in S\cap T$ for $S,T\in\mathcal S_i$, then
$k(S)=j_{iK}(x)=k(T)$, whence $S=T$.
For $S\in\mathcal S_i$, we claim that for $E\subseteq S$,
\begin{equation}\label{eq:count-restrict}
 w_{\vec e}(E)\le b\,w_{\vec e}(S)\quad(\vec e\ne0)
 \quad\Longrightarrow\quad
 \int_E V_i(x)^p\dd x\lesssim_N b\int_S V_i(x)^p\dd x.
\end{equation}
\[
 \vec u_k(y):=W^{-1/p}(y)\vec e_k,\qquad
\|W^{1/p}(x)W^{-1/p}(y)\|
\asymp_N\sum_{k=1}^N |\vec u_k(y)|
\left|W^{1/p}(x)\frac{\vec u_k(y)}{|\vec u_k(y)|}\right|.
\]
Consequently, for $x\in S$,
\[
 V_i(x)\asymp_N\int_{|\vec e|=1}|W^{1/p}(x)\vec e|\dd\nu_S(\vec e).
\]
Here $\nu_S$ is obtained by replacing each column in the defining averages
by the point mass $|\vec u_k(y)|\delta_{\vec u_k(y)/|\vec u_k(y)|}$
and summing over $k$. By Minkowski's inequality and the hypothesis in
\eqref{eq:count-restrict},
\[
 \|V_i\|_{L^p(E)}\lesssim_N\int w_{\vec e}(E)^{1/p}\dd\nu_S(\vec e)
 \le b^{1/p}\int w_{\vec e}(S)^{1/p}\dd\nu_S(\vec e).
\]
For $\nu_S\ne0$, choose an Auerbach basis $\vec z_1,\ldots,\vec z_d$
on the span of its support for the norm
\[
B(\vec z):=\int|\langle \vec z,\vec e\rangle|\,d\nu_S(\vec e).
\]
For each coordinate vector $\vec e_k$, project $W^{1/p}(x)\vec e_k$
orthogonally onto this span. Its coefficients in this basis
have modulus at most $B(W^{1/p}(x)\vec e_k)\lesssim_N V_i(x)$
by the dual basis property. Since $W^{1/p}$ is Hermitian,
\[
 |W^{1/p}(x)\vec e|\lesssim_N V_i(x)
       \sum_{s=1}^d|\langle \vec z_s,\vec e\rangle|,
 \qquad \vec e\in\supp\nu_S .
\]
Since $B(\vec z_s)=1$, taking the $L^p(S)$ norm and integrating gives
\[
 \int w_{\vec e}(S)^{1/p}\dd\nu_S(\vec e)
 \lesssim_N\|V_i\|_{L^p(S)}\sum_{s=1}^d B(\vec z_s)
 \le N\|V_i\|_{L^p(S)}
\]
and proves \eqref{eq:count-restrict}.

Put $D(x):=\lceil\#\{s:j_s(x)\text{ exists}\}/K\rceil$.
If $D(x)=i+k$ with $k\ge1$, at least $(k-1)K+1$ active indices follow
$j_{iK}(x)$. Thus for $S\in\mathcal S_i$,
\[
 S\cap\{D=i+k\}\subseteq\{x\in S:N_S(x)\ge (k-1)K\}.
\]
By Corollary~\ref{cor:active-levels} and \eqref{eq:count-restrict},
\[
 \int_{\{D=i+k\}}V_i(x)^p\dd x
 \le \sum_{S\in\mathcal S_i}\int_{S\cap\{D=i+k\}}V_i(x)^p\dd x
 \lesssim_N 2^{1-k}\int_{\rn}V_i(x)^p\dd x.
\]
No restriction estimate is needed for an incomplete last block. Hence
\[
 \int_{\rn}\sum_i V_i(x)^p\mathbf1_{\{D=i+k\}}(x)\dd x
 \lesssim 2^{-k}\int_{\rn}\sum_i V_i(x)^p\dd x,\qquad k\ge0,
\]
where $k=0$ is immediate. For fixed $k$, the sets $\{D=i+k\}$ are disjoint in $i$.
Put $U_k:=\sum_i V_i\mathbf1_{\{D=i+k\}}$. Since each sum defining $V_i$
has at most $K$ terms, concavity gives
\[
 \sum_{j\in I}H_j^q\le K^{1-q}\sum_i V_i^q=K^{1-q}\sum_{k\ge0}U_k^q,\qquad
 \|U_k\|_{L^p}^p\lesssim 2^{-k}\Big\|\sum_{j\in I}H_j\Big\|_{L^p}^p.
\]
By the triangle inequality in $L^{p/q}$,
\[
 \begin{aligned}
 \|\{H_j\}\|_{L^p(\ell^q)}^q
 &\leq K^{1-q}\Big\|\sum_{k\ge0}U_k^q\Big\|_{L^{p/q}}\\
 &\leq K^{1-q}\sum_{k\ge0}\|U_k\|_{L^p}^q\\
 &\lesssim K^{1-q}\sum_{k\ge0}2^{-kq/p}
       \Big\|\sum_j H_j\Big\|_{L^p}^q
 \lesssim [W]_{\mathcal A_p}^{1-q+2q/p}\|\{f_j\}\|_{L^p(\ell^q)}^q .
 \end{aligned}
\]
Here we used \eqref{eq:count-active-one} and $\ell^q\hookrightarrow\ell^1$.

\par\smallskip
\noindent\textbf{Step 2.} Suppose $j$ is inactive on $R\in\D_j$.
For $l\ge1$, put $h:=\min\{l,m_W\}$. By inactivity and \eqref{eq:direction},
\[
 \frac{w_{\vec e}(R)}{w_{\vec e}(R^{(l)})}
 =\frac{w_{\vec e}(R)}{w_{\vec e}(R^{(h)})}
 \frac{w_{\vec e}(R^{(h)})}{w_{\vec e}(R^{(l)})}
 \lesssim 2^{-nh/2}2^{-c(l-h)/[W]_{\mathcal A_p}}=:b_l,\qquad \vec e\ne0.
\]
Lemma~\ref{prop:small-q-banach-mass} applies to the inactive cubes
with $\min(1,Cb_l)$ in place of $b_l$. For every $D,\epsilon>0$,
\[
 \begin{aligned}
 \sum_{l\ge1}(1+l)^D b_l^\epsilon
 &\lesssim \sum_{l\leq m_W}(1+l)^D2^{-nl\epsilon/2}
 +2^{-n m_W\epsilon/2}\sum_{k\ge1}(1+m_W+k)^D 2^{-c\epsilon k/[W]_{\mathcal A_p}}\\
 &\lesssim 1+2^{-n m_W\epsilon/2}(1+m_W)^{D+1}\lesssim1 .
 \end{aligned}
\]
Take $b_0:=1$ and restrict $S_l$ to the cubes on which $j$ is inactive.
By \eqref{eq:small-annulus},
\[
 \sum_{l\ge0}\|S_l f\|_{L^p_x(L^q_\mu)}^q
 \lesssim [W]_{\mathcal A_p}\|\{f_j\}\|_{L^p(\ell^q)}^q
 \sum_{l\ge0}(1+l)^{C_0q}b_l^{\delta q}
 \lesssim [W]_{\mathcal A_p}\|\{f_j\}\|_{L^p(\ell^q)}^q .
\]
Combining the two bounds in \eqref{eq:count-split} in $L^{p/q}$ and using
$1-q+2q/p\ge1$, we obtain
\[
 \begin{aligned}
 \|\{K_j*\vec g_j\}_{j\in I}\|_{L^p(W;\ell^q)}^q
 &\lesssim ([W]_{\mathcal A_p}^{1-q+2q/p}+[W]_{\mathcal A_p})\|\{f_j\}_{j\in I}\|_{L^p(\ell^q)}^q\\
 &\lesssim [W]_{\mathcal A_p}^{1-q+2q/p}\|\{\vec g_j\}_{j\in I}\|_{L^p(W;\ell^q)}^q.
 \end{aligned}
\]
Taking the $q$th root and applying
Lemma~\ref{lem:finite-window} completes the proof.
\end{proof}
\subsection{Interpolation and extrapolation}
\begin{corollary}\label{cor:off-diagonal-infima}
Let $1<p<\infty$, $0<q<p$, $0<u<\infty$, $\alpha\in\R$ and $1/q<1+1/u$.
For $\Phi_{p,q,u}^{n,\infty}$ defined in \eqref{eq:char}, we have
$\Phi_{p,q,u}^{n,\infty}(A)\asymp A^\theta$ for all sufficiently large $A$, where
\[
 \theta:=
 \begin{cases}
 2/p+(1/q-1)_+,&1<p\le2,\\
 1/q,&p>2,\quad 0<q<1,\\
 1/q+(1-1/q)/(p-1),&p>2,\quad 1\leq q<p.
 \end{cases}
\]
\end{corollary}
\begin{proof}
By homogeneity, suppose that $\mathcal K_u^{n,\infty}[m]=1$.
For a finite interval $I\subset\Z$, put
\[
 (\mathcal T_W\vec h)_j:=W^{1/p}\big[K_j*(W^{-1/p}\vec h_j)\big],\qquad j\in I.
\]

\noindent\textbf{Case 1.} $0<q\le1$.
For $1<p\le2$, Proposition~\ref{prop:tree} gives the estimate for $q=1$
on arbitrary finite sequences. For $q<1$, Proposition~\ref{prop:count} gives
\[
 \|\{K_j*\vec g_j\}_{j\in I}\|_{L^p(W;\ell^q)}
 \lesssim [W]_{\mathcal A_p}^{2/p+1/q-1}\|\{\vec g_j\}_{j\in I}\|_{L^p(W;\ell^q)}.
\]
At $p=2$ the exponent in both estimates is $1/q$. For $p>2$, apply
Lemma~\ref{lem:list-extrapolation} with $p_0=2$ and $\theta=1/q$ to
\[
 \big(\{\vec g_j\}_{j\in I},\{K_j*\vec g_j\}_{j\in I}\big).
\]
For $q=1$, take bounded compactly supported $\vec g_j$ and then use
density. For $q<1$, take $\vec g_j:=2^{j\alpha}\phi_j*\vec f$ as in
Proposition~\ref{prop:count} and apply Lemma~\ref{lem:finite-window}.
In both cases the resulting exponent is
\[
 \frac1q\max\left\{1,\frac{2-1}{p-1}\right\}=\frac1q.
\]

\par\smallskip
\noindent\textbf{Case 2.} $1<q<p$.
The preceding $q=1$ estimate and Lemma~\ref{lem:one-level}
give, respectively,
\[
 \|\mathcal T_W\|_{L^p(\ell^1)\to L^p(\ell^1)}
 \lesssim [W]_{\mathcal A_p}^{\max\{2/p,1\}},\qquad
 \|\mathcal T_W\|_{L^p(\ell^p)\to L^p(\ell^p)}
 \lesssim [W]_{\mathcal A_p}^{2/p}.
\]
For the latter estimate, take $b=1$, include the bounded initial
shells by the ball average estimate of Proposition~\ref{th:quant-uniform},
and sum the $p$th powers in $j$. Both constants are independent of $I$.
Choose $\lambda\in(0,1)$ with $1/q=1-\lambda+\lambda/p$.
By the mixed-norm interpolation theorem \cite[Theorem~2, p.~316]{BP},
\[
 \|\mathcal T_W\|_{L^p(\ell^q)\to L^p(\ell^q)}
 \lesssim [W]_{\mathcal A_p}^{(1-\lambda)\max\{2/p,1\}+2\lambda/p}.
\]
Since $\lambda=p'(1-1/q)$,
\[
(1-\lambda)\max\{2/p,1\}+\frac{2\lambda}{p}
=\begin{cases}
2/p,&1<p\le2,\\
1/q+(1-1/q)/(p-1),&p>2.
\end{cases}
\]
Applying Lemma~\ref{lem:finite-window} gives the desired upper bound.
The lower bounds follow from the annular and smooth tests of Section~\ref{sec:lower} and Propositions~\ref{prop:spikes} and~\ref{prop:common-ball-lower}.
\end{proof}

\subsection{Completion of the proof of Theorem~\ref{th:full}}
For $q=p$, the identity $\dot F_p^{\alpha,p}(W)=\dot B_p^{\alpha,p}(W)$
and \cite[Corollary~2.12]{BGX} give the assertion.
For $0<p\le1$, apply Proposition~\ref{prop:small-sup} when $q>p$
and Proposition~\ref{prop:mass-small-u} when $q<p$.
If $p=1<q$, $u=\infty$ and $s>n$, choose $0<v<\infty$ such that
$n/v<s-n$. By Lemma~\ref{lem:herz-embeddings}~\textup{(iii)} and~\textup{(ii)},
\[
 K_\infty^{s,t}\hookrightarrow K_v^{s-n/v,t}\hookrightarrow K_v^{n,\infty}.
\]
Hence Proposition~\ref{prop:small-sup} applies with $u=v$.
For $1<p<\infty$ and $q\ne p$, the following results give the required
powers of $[W]_{\mathcal A_p}$ at the critical pair.
\[
\begin{array}{lll}
 0<q<1,\ u\ge q/(1-q) & 1/q & \text{Corollary~\ref{cor:small-q-extrap}},\\
 q\ge1,\ u=\infty & \beta(p,q) & \text{Proposition~\ref{th:quant-uniform}},\\
 q>p,\ u<\infty & 2/p & \text{Proposition~\ref{prop:infty-band}},\\
 0<q<p,\ u<\infty,\ 1/q<1+1/u & \theta & \text{Corollary~\ref{cor:off-diagonal-infima}}.
\end{array}
\]
Here $\theta$ is the exponent given in Corollary~\ref{cor:off-diagonal-infima}.
In all cases of Table~\ref{tab:matrix-herz} except $p=1<q$ with
$u=\infty$, Lemma~\ref{lem:herz-embeddings}%
~\textup{(i)} and~\textup{(ii)} give
\[
 \mathcal K_u^{s_{\rm crit},t_{\max}}[m]\leq C\mathcal K_u^{s,t}[m]
\]
if $s=s_{\rm crit}$ and $t\leq t_{\max}$, or if $s>s_{\rm crit}$ and
$0<t\leq\infty$. This also proves the upper estimates of Theorem~\ref{th:weight}.

\section{Sharpness of the weight dependence}\label{sec:lower}
We prove the lower bounds in Theorem~\ref{th:weight}.
For $u=\infty$, we combine the smooth examples in \eqref{eq:lower-smooth}
with the fixed multiplier in \eqref{eq:lower-fixed}. For finite $u$,
the Besov examples give the power $2/p$ and the smooth examples give
$1/q$. When $q<p$, Propositions~\ref{prop:spikes} and~\ref{prop:common-ball-lower}
provide the larger powers required in Table~\ref{tab:weight-powers-finite}.
Throughout this section, $e_1$ and $\vec e_1$ denote the first coordinate
vectors in $\rn$ and $\mathbb C^N$, respectively. We take $W:=wI_N$ and
$\vec f:=f\vec e_1$, so that
\[
 \|\vec f\|_{\dot F_p^{\alpha,q}(W)}
 =\left\|\{2^{j\alpha}\phi_j*f\}_{j\in\Z}\right\|_{L^p(w;\ell^q)}.
\]
\subsection{Frequency-localized examples}
Fix an open ball $U$ centered at $e_1$ so small that
$\overline U\subset\{\xi:3/4<|\xi|<5/4\}$ and
\[
 \widehat\phi(\xi)=1,\qquad \widehat\phi(2^k\xi)=0,\quad
 \xi\in U,\quad k\in\Z\setminus\{0\}.
\]
For distinct integers $j_i$ and $\supp\widehat g_i\subseteq2^{j_i}U$,
\begin{equation}\label{eq:lower-blocks}
 f:=\sum_{i=1}^J2^{-j_i\alpha}g_i
 \quad\Longrightarrow\quad
 2^{j\alpha}\phi_j*f=
 \begin{cases}g_i,&j=j_i,\\0,&j\notin\{j_1,\ldots,j_J\}.\end{cases}
\end{equation}
The same identity holds with $f,g_i$ replaced by $T_m f,T_m g_i$.

For $0<p<\infty$, $0<q\le\infty$ and $0<u<\infty$, the annular example
in \cite[Theorem~2.15 (ii)]{BGX} and the finite frequency comparison
in the proof of Theorem~\ref{th:necessity} give
\begin{equation}\label{eq:lower-annular}
\Phi_{p,q,u}^{n/\min\{1,p\},\infty}(A)\gtrsim A^{2/p}.
\end{equation}

We next prove that for $0<p<\infty$, $0<q,u,t\le\infty$ and $s\in\R$,
\begin{equation}\label{eq:lower-smooth}
 \Phi_{p,q,u}^{s,t}(A)\gtrsim A^{\max\{1/p,1/q\}}.
\end{equation}
For a sufficiently large integer $J$, put
\[
 h_i:=2^{-5i},\quad 1\le i\le J,\qquad
 w(x):=|x|^{-n+1/J},\qquad [wI_N]_{\mathcal A_p}\asymp J.
\]
Choose nonnegative $\psi_1,\psi_2\in C_c^\infty(U)$ with disjoint supports and equal positive integrals.
Take $\zeta\in C_c^\infty(U)$ equal to one on $\supp\psi_1$ and zero on $\supp\psi_2$.
Then
\[
 \widehat g:=\psi_1-\psi_2,\qquad g(0)=0,\qquad
 G:=(\zeta\widehat g)^\vee=\psi_1^\vee,\qquad G(0)>0.
\]
Put
\[
 f:=\sum_{i=1}^J h_i^\alpha g(\cdot/h_i),\qquad
 m_J(\xi):=\sum_{i=1}^J\zeta(h_i\xi).
\]
For each $j$, at most one summand of $m_J(2^j\cdot)\varphi$ is nonzero,
and then $2^jh_i\asymp1$. Thus $\mathcal K_u^{s,t}[m_J]\lesssim1$ uniformly in $J$.
For $M>n+1/p$, the estimate $|g(y)|\lesssim_M\min\{|y|,|y|^{-M}\}$ gives
\[
 \|\{g(x/h_i)\}_{i=1}^J\|_{\ell^q}\lesssim_M\eta_{0,M}(x),\qquad
 \|\vec f\|_{\dot F_p^{\alpha,q}(W)}^p
 \lesssim\int_0^\infty(1+r)^{-Mp}r^{1/J-1}\dd r\lesssim J.
\]
Choose $c>0$ so that $|G(y)|\ge G(0)/2$ for $|y|\le c$.
By \eqref{eq:lower-blocks},
\[
 \|T_{m_J}\vec f\|_{\dot F_p^{\alpha,q}(W)}^p
 \gtrsim J^{p/q}w(B(0,ch_J))\asymp J^{1+p/q}h_J^{1/J}\asymp J^{1+p/q}.
\]
It follows that
\[
 \frac{\|T_{m_J}\vec f\|_{\dot F_p^{\alpha,q}(W)}}
 {\mathcal K_u^{s,t}[m_J]\|\vec f\|_{\dot F_p^{\alpha,q}(W)}}
 \gtrsim J^{1/q}\asymp[W]_{\mathcal A_p}^{1/q}.
\]
For the exponent $1/p$, take $f=g$ and $m=\zeta$. Then
\[
 \int_{\rn}|g(x)|^pw(x)\dd x
 \lesssim\int_0^1 r^{p+1/J-1}\dd r+\int_1^\infty r^{-Mp+1/J-1}\dd r\lesssim1,
 \qquad \int_{\rn}|G(x)|^pw(x)\dd x\gtrsim J.
\]
Taking $J\asymp A$ with $[W]_{\mathcal A_p}\le A$ proves \eqref{eq:lower-smooth}.

\subsection{Lower estimates for \texorpdfstring{$u=\infty$}{u infinite}}
Let $1<p<\infty$, $1\le q\le\infty$ and $\alpha\in\R$.
Choose a real even nonnegative Schwartz function $\psi$ with compact
Fourier support and $\psi\ge c>0$ on $B(0,2)$. For $R>0$, put
\[
 S_Rh:=R^{-n}\psi(\cdot/R)*h.
\]

\noindent\textbf{Step 1.} We construct a single multiplier $m_*$ such that
$\mathcal K_\infty^{n,1}[m_*]\lesssim1$ and, for every $w\in A_p$ and
$R_i\in\{2^{-j}:j\in\mathbb N\}$, $1\le i\le J$,
\begin{equation}\label{eq:quant-test-averages}
 \|\operatorname{diag}(S_{R_i})\|_{L^p(w;\ell^q)\to L^p(w;\ell^q)}
 \le\|T_{m_*}\|_{\dot F_p^{\alpha,q}(W)\to\dot F_p^{\alpha,q}(W)}.
\end{equation}
Choose a sequence $(r_k)_{k\ge1}$ in which each $2^{-j}$, $j\ge1$, occurs
infinitely often. Take $\lambda_k:=2^{j_k}$ with $j_{k+1}\ge j_k+5$ and
\[
 \lambda_k r_k\ge 8,\qquad e_1+(\lambda_k r_k)^{-1}\supp\widehat\psi\subset U.
\]
Define
\[
 m_*(\xi):=\sum_{k\ge1}\widehat\psi(r_k(\xi-\lambda_k e_1)).
\]
The supports are disjoint. If $m_*(2^j\cdot)\varphi\ne0$, only one $k$
occurs, $2^j\asymp\lambda_k$ and $a:=2^jr_k\ge1$. For $M>n$,
\[
 |(m_*(2^j\cdot)\varphi)^\vee(x)|
 \le (a^{-n}|\psi(\cdot/a)|*|\varphi^\vee|)(x)
 \lesssim_M a^{-n}\eta_{0,M}(x/a).
\]
Consequently,
\[
 \mathcal K_\infty^{n,1}[m_*]\lesssim
 \sup_{a\ge1}\left(\sum_{2^l\le a}(2^l/a)^n+
 \sum_{2^l>a}(2^l/a)^{n-M}\right)\lesssim1.
\]

For Schwartz functions $h_i$ with compact Fourier support, choose distinct
$k_i$ so large that $r_{k_i}=R_i$ and
$e_1+\lambda_{k_i}^{-1}\supp\widehat h_i\subset U$. Then
\[
 f(x):=\sum_{i=1}^J\lambda_{k_i}^{-\alpha}e^{2\pi i\lambda_{k_i}x_1}h_i(x),
 \qquad T_{m_*}f(x)=\sum_{i=1}^J\lambda_{k_i}^{-\alpha}
 e^{2\pi i\lambda_{k_i}x_1}S_{R_i}h_i(x).
\]
By \eqref{eq:lower-blocks},
\[
 \|\vec f\|_{\dot F_p^{\alpha,q}(W)}=\|\{h_i\}\|_{L^p(w;\ell^q)},\qquad
 \|T_{m_*}\vec f\|_{\dot F_p^{\alpha,q}(W)}=\|\{S_{R_i}h_i\}\|_{L^p(w;\ell^q)}.
\]
Since $|S_Rh|\lesssim\mathcal M h$ and the sequences are finite,
\eqref{eq:quant-test-averages} follows by density in $L^p(w)$.

\par\smallskip
\noindent\textbf{Step 2.} For $0<\varepsilon<1/2$, put
\[
 v_\varepsilon(x):=|x|^{-n+\varepsilon},\quad
 J:=\lfloor1/\varepsilon\rfloor,\quad R_i:=2^{-i},\quad
 h_i:=\mathbf1_{\{R_i/2<|x|\le R_i\}},\quad 1\le i\le J.
\]
For $x\in B:=B(0,2^{-J-2})$ and $y\in\supp h_i$, $|x-y|\le2R_i$. Hence
\[
 S_{R_i}h_i(x)\ge cR_i^{-n}\int_{\rn}h_i(y)\dd y\gtrsim1,\qquad
 v_\varepsilon(B)\asymp\varepsilon^{-1}2^{-J\varepsilon}\asymp\varepsilon^{-1}.
\]
By disjointness,
\[
\begin{aligned}
\|\{h_i\}\|_{L^p(v_\varepsilon;\ell^q)}&\lesssim\varepsilon^{-1/p},\\
\|\{S_{R_i}h_i\}\|_{L^p(v_\varepsilon;\ell^q)}
&\gtrsim J^{1/q}v_\varepsilon(B)^{1/p}\asymp\varepsilon^{-1/q-1/p}.
\end{aligned}
\]
Thus $\|\operatorname{diag}(S_{R_i})\|_{L^p(v_\varepsilon;\ell^q)\to L^p(v_\varepsilon;\ell^q)}
\gtrsim\varepsilon^{-1/q}$ and $[v_\varepsilon]_{A_p}\asymp\varepsilon^{-1}$.

For $w:=v_\varepsilon^{1-p}$, $w^{-1/(p-1)}=v_\varepsilon$ and
$[w]_{A_p}=[v_\varepsilon]_{A_{p'}}^{p-1}\asymp\varepsilon^{1-p}$.
Since $\psi$ is real and even, duality for finite sequences gives
\[
 \|\operatorname{diag}(S_{R_i})\|_{L^p(w;\ell^q)\to L^p(w;\ell^q)}
 =\|\operatorname{diag}(S_{R_i})\|_{L^{p'}(v_\varepsilon;\ell^{q'})\to L^{p'}(v_\varepsilon;\ell^{q'})}
 \gtrsim\varepsilon^{-1/q'}.
\]
Taking $\varepsilon\asymp A^{-1}$ and $\varepsilon\asymp A^{-1/(p-1)}$,
respectively, so that $[w]_{A_p}\le A$, we obtain from
\eqref{eq:quant-test-averages} and Proposition~\ref{th:quant-uniform}
\begin{equation}\label{eq:lower-fixed}
 \sup_{[w]_{A_p}\leq A}
 \|T_{m_*}\|_{\dot F_p^{\alpha,q}(wI_N)\to\dot F_p^{\alpha,q}(wI_N)}
 \asymp A^{\beta(p,q)}=\max\{A^{1/q},A^{1/(q'(p-1))}\}.
\end{equation}

\subsection{Lower estimates for finite \texorpdfstring{$u$}{u} and \texorpdfstring{$0<p\le2$}{0 < p <= 2}}

We first give a kernel estimate used in both finite-$u$ constructions.
Fix $s>0$, $0<u<\infty$ and $\zeta\in C_c^\infty(U)$.
For a finite sequence $d_{l+1}\ge16d_l$, $d_l\ge1$, and $|\omega_l|\le1$, we have
\begin{equation}\label{eq:lower-translates}
 \left\|\sum_l\omega_l d_l^{-s}\zeta^\vee(\cdot-d_le_1)\right\|_{K_u^{s,\infty}}
 \lesssim1.
\end{equation}
In fact, take $M>s+n/u$ and fix $k\ge0$. For $d_l\notin[2^{k-2},2^{k+2}]$,
\[
 2^{ks}d_l^{-s}\|\zeta^\vee(\cdot-d_le_1)\|_{L^u(B_k)}
 \lesssim2^{k(s+n/u)}d_l^{-s}(2^k+d_l)^{-M}.
\]
Let $r:=\min\{1,u\}$. Since $d_{l+1}\ge16d_l$ and $d_l\ge1$,
\[
 \sum_{d_l\notin[2^{k-2},2^{k+2}]}
 \left[2^{k(s+n/u)}d_l^{-s}(2^k+d_l)^{-M}\right]^r
 \le 2^{-kr(M-s-n/u)}\sum_l d_l^{-sr}\lesssim1.
\]
For $2^{k-2}\le d_l\le2^{k+2}$, there are at most two indices $l$, and
\[
 2^{ks}d_l^{-s}\|\zeta^\vee(\cdot-d_le_1)\|_{L^u(B_k)}
 \le 2^{2s}\|\zeta^\vee\|_{L^u(\rn)}.
\]
Taking the $\ell^r$ quasi-norm in $l$ and the supremum over $k$
gives \eqref{eq:lower-translates}. The estimate is uniform for
$\zeta(2^a\cdot)\varphi$ with $a\in\Z$, $|a|\le3$, since these
seven functions have uniformly bounded Schwartz seminorms.

\begin{proposition}\label{prop:spikes}
Let $0<p\le2$, $0<q<\min\{1,p\}$, $0<u<\infty$ and $\alpha\in\R$ with
$1/q<1/\min\{1,p\}+1/u$. For $s=n/\min\{1,p\}$ and all sufficiently large $A$,
\[
 \Phi_{p,q,u}^{s,\infty}(A)\gtrsim
 \begin{cases}
  A^{1/p+1/q},&0<p\le1,\\
  A^{1/q+2/p-1},&1<p\le2.
 \end{cases}
\]
\end{proposition}
\begin{proof}
Let $J$ be a sufficiently large integer. Put
\[
 \delta:=1/J,\quad h_i:=2^{-5i},\quad 1\le i\le J,\quad
 R_l:=16^l,\quad x_l:=R_le_1,\quad r_l:=R_l/8,\quad J\le l<2J.
\]
Choose a nonnegative Schwartz function $b$ with $b(0)>0$ and compact
Fourier support such that $e_1+\supp\widehat b\subset U$.
Take $\zeta\in C_c^\infty(U)$ equal to one on $e_1+\supp\widehat b$. Put
\[
 g_{5i}(x):=h_i^{-s}e^{2\pi i x_1/h_i}b(x/h_i),\qquad
 f:=\sum_{i=1}^J h_i^\alpha g_{5i},\qquad
 F:=\left(\sum_{i=1}^J|g_{5i}|^q\right)^{1/q}
\]
and
\[
 m_J(\xi):=\sum_{i=1}^J\zeta(h_i\xi)\sum_{l=J}^{2J-1}
 (h_i/R_l)^s e^{-2\pi i x_l\cdot(\xi-e_1/h_i)}.
\]
By \eqref{eq:lower-blocks}, $2^{5i\alpha}\phi_{5i}*f=g_{5i}$ and
$\|\vec f\|_{\dot F_p^{\alpha,q}(W)}^p=\int_{\rn}F(x)^pw(x)\dd x$.
If $m_J(2^j\cdot)\varphi\ne0$, only one $i$ occurs and $|j-5i|\le3$.
Applying \eqref{eq:lower-translates} with $d_l=2^jR_l$ gives
$\mathcal K_u^{s,\infty}[m_J]\lesssim1$.
Since $b\ge0$, for $x\in B(x_l,ch_J)$ and sufficiently small $c>0$,
\[
 |T_{m_J}g_{5i}(x)|=\sum_{k=J}^{2J-1}R_k^{-s}b((x-x_k)/h_i)
 \gtrsim R_l^{-s},\qquad 1\le i\le J.
\]
Thus for $W=wI_N$ and $\vec f=f\vec e_1$,
\begin{equation}\label{eq:lower-many-balls}
 \|T_{m_J}\vec f\|_{\dot F_p^{\alpha,q}(W)}^p
 \gtrsim J^{p/q}\sum_{l=J}^{2J-1}R_l^{-sp}w(B(x_l,ch_J)).
\end{equation}
For $M>s$, summing $h_i^{-sq}(1+|x|/h_i)^{-Mq}$ over $i$ yields
\begin{equation}\label{eq:lower-envelope}
 F(x)\lesssim_M
 \begin{cases}
 h_J^{-s},& |x|\le h_J,\\
 h_k^{-s},&h_{k+1}<|x|\le h_k,\quad 1\le k<J,\\
 |x|^{-M},&|x|>h_1.
 \end{cases}
\end{equation}

\par\smallskip
\noindent\textbf{Case 1.} $0<p\le1$. Here $s=n/p$. Put
\[
 w(x):=1+\sum_{l=J}^{2J-1}\mathbf1_{B(x_l,r_l)}(x)
 (r_l/|x-x_l|)^{n-\delta}.
\]
The balls $B(x_l,r_l)$ are pairwise disjoint. Thus, by
\cite[Lemma~5.5]{BGX} with exponent $n-\delta$,
\[
 [W]_{\mathcal A_p}=[w]_{A_1}\asymp\delta^{-1}=J.
\]
By \eqref{eq:lower-envelope}, for $Mp>n$,
\[
 \int_{\rn}F(x)^pw(x)\dd x
 \lesssim\sum_{k=1}^J h_k^{n-sp}+1+
 J\sum_{l=J}^{2J-1}R_l^{n-Mp}\lesssim J.
\]
Since $(h_J/R_l)^\delta=2^{-5-4l/J}\asymp1$,
\[
 w(B(x_l,ch_J))\asymp r_l^{n-\delta}\int_0^{ch_J}t^{\delta-1}\dd t
 \asymp J R_l^n(h_J/R_l)^\delta\asymp J R_l^n.
\]
By \eqref{eq:lower-many-balls},
\[
 \|\vec f\|_{\dot F_p^{\alpha,q}(W)}^p\lesssim J,\qquad
 \|T_{m_J}\vec f\|_{\dot F_p^{\alpha,q}(W)}^p\gtrsim J^{2+p/q}.
\]
Hence
\[
 \frac{\|T_{m_J}\vec f\|_{\dot F_p^{\alpha,q}(W)}}
 {\mathcal K_u^{n/p,\infty}[m_J]\|\vec f\|_{\dot F_p^{\alpha,q}(W)}}
 \gtrsim J^{1/p+1/q}\asymp [W]_{\mathcal A_p}^{1/p+1/q}.
\]

\par\smallskip
\noindent\textbf{Case 2.} $1<p\le2$. Here $s=n$. Put
$\lambda:=(n-\delta)(p-1)$ and
\[
 w(x):=|x|^\lambda\left(1+J^{1-p}
 \sum_{l=J}^{2J-1}\mathbf1_{B(x_l,r_l)}(x)
 (r_l/|x-x_l|)^{n-\delta}\right).
\]
Put $\sigma:=w^{-1/(p-1)}$. We first show that $[w]_{A_p}\asymp J$.
For $B=B(z,t)$ with $|z|\le4t$, we have $B\subseteq B(0,5t)$ and
$\sigma(x)\le|x|^{-n+\delta}$. Since $R_{l+1}=16R_l$,
\[
 \begin{aligned}
 w(B)&\lesssim t^{n+\lambda}
 +J^{1-p}\sum_{R_l\le6t}R_l^{n+\lambda-\delta}\int_0^{r_l}r^{\delta-1}\dd r
 \lesssim J^{2-p}t^{n+\lambda},\\
 \sigma(B)&\lesssim\int_0^{5t}r^{\delta-1}\dd r\lesssim Jt^\delta .
 \end{aligned}
\]
Consequently,
\[
 \frac{w(B)}{|B|}\left(\frac{\sigma(B)}{|B|}\right)^{p-1}
 \lesssim J^{2-p}t^\lambda(Jt^{\delta-n})^{p-1}=J.
\]
If $|z|>4t$, then $|x|\asymp|z|$ on $B$ and $B$ meets at most one
$B(x_l,r_l)$. By \cite[Lemma~5.5]{BGX} with exponent $n-\delta$,
the factor multiplying $|x|^\lambda$ has $A_1$ characteristic
$\lesssim\delta^{-1}$, since $0<J^{1-p}\le1$ and it is comparable
to a convex combination of $1$ and the weight in that lemma. Thus,
\[
 \frac{w(B)}{|B|}\left(\frac{\sigma(B)}{|B|}\right)^{p-1}
 \le\frac{w(B)}{|B|\operatorname*{ess\,inf}_B w}\lesssim J.
\]
Conversely, for $0<t\le r_l J^{-(p-1)/(n-\delta)}$ and $B=B(x_l,t)$,
\[
 w(x)\asymp R_l^\lambda J^{1-p}(r_l/|x-x_l|)^{n-\delta},\quad x\in B,\qquad
 \frac{w(B)}{|B|}\left(\frac{\sigma(B)}{|B|}\right)^{p-1}\asymp\delta^{-1}=J.
\]
By \eqref{eq:lower-envelope}, for $M>n$,
\[
 \int_{\rn}F(x)^pw(x)\dd x
 \lesssim\sum_{k=1}^J h_k^{-\delta(p-1)}+1+
 J^{2-p}\sum_{l=J}^{2J-1}R_l^{n+\lambda-Mp}\lesssim J.
\]
Since $R_l^{-\delta}\asymp h_J^\delta\asymp1$,
\[
 w(B(x_l,c h_J))\gtrsim
 J^{2-p}R_l^{n+\lambda-\delta}h_J^\delta
 \asymp J^{2-p}R_l^{np}.
\]
By \eqref{eq:lower-many-balls},
\[
 \|T_{m_J}\vec f\|_{\dot F_p^{\alpha,q}(W)}^p
 \gtrsim J^{p/q}\sum_{l=J}^{2J-1}R_l^{-np}w(B(x_l,ch_J))
 \gtrsim J^{3-p+p/q}.
\]
Thus
\[
 \frac{\|T_{m_J}\vec f\|_{\dot F_p^{\alpha,q}(W)}}
 {\mathcal K_u^{n,\infty}[m_J]\|\vec f\|_{\dot F_p^{\alpha,q}(W)}}
 \gtrsim J^{1/q+2/p-1}\asymp [W]_{\mathcal A_p}^{1/q+2/p-1}.
\]
In both cases, take $J:=\lfloor A/C_0\rfloor$ with $C_0$ sufficiently
large. Then $[W]_{\mathcal A_p}\le A$ and $J\asymp A$ for all sufficiently
large $A$. Applying \eqref{eq:char} to $m_J/\mathcal K_u^{s,\infty}[m_J]$
gives the assertion.
\end{proof}

\begin{remark}
For the functions in Case~2, the same exponent also bounds the ratio
when the numerator is restricted to $E:=\bigcup_{l=J}^{2J-1}B(x_l,ch_J)$.
For any $w\in A_p$ with $[w]_{A_p}\lesssim J$, put $\sigma:=w^{-1/(p-1)}$.
Since $b(0)>0$, integration over disjoint annuli $ch_i/2<|x|<ch_i$ gives
$\int_{B(0,1)}F(x)\dd x\gtrsim J$. Hence
\[
 \int_{\rn} F(x)^pw(x)\dd x\gtrsim J^p\sigma(B(0,1))^{1-p},\qquad
 w(B(0,2R_l))\lesssim J R_l^{np}\sigma(B(0,1))^{1-p}.
\]
For $x\in B(x_l,ch_J)$, Schwartz decay gives $|T_{m_J}g_{5i}(x)|\lesssim R_l^{-n}$.
Thus
\[
 \frac{\|\{\mathbf1_E T_{m_J}g_{5i}\}_{i=1}^J\|_{L^p(w;\ell^q)}^p}
 {\|F\|_{L^p(w)}^p}
 \lesssim\frac{J^{p/q}\sum_{l=J}^{2J-1}R_l^{-np}w(B(0,2R_l))}
 {J^p\sigma(B(0,1))^{1-p}}\lesssim J^{p/q+2-p}.
\]
\end{remark}

\subsection{Lower estimates for finite \texorpdfstring{$u$}{u} and \texorpdfstring{$2<p<\infty$}{2 < p < infinity}}
\begin{proposition}\label{prop:common-ball-lower}
Let $2<p<\infty$, $1<q<p$, $0<u<\infty$ and $\alpha\in\R$.
For all sufficiently large $A$,
\[
 \Phi_{p,q,u}^{n,\infty}(A)\gtrsim A^{1/q+(1-1/q)/(p-1)}.
\]
\end{proposition}
\begin{proof}
\noindent\textbf{Step 1.} Let $L$ be a sufficiently large integer and put
$J:=\lfloor L^{p-2}\rfloor$ and $\epsilon:=L^{1-p}$.
For each $1\le i\le J$, choose the dyadic scale $h_i:=16^{-3Li}$.
At this scale, put
\[
 R_{il}:=16^l h_i,\qquad B_{il}:=B(-R_{il}e_1,R_{il}/8),\qquad L\le l<2L.
\]
Since $R_{i,l+1}=16R_{il}$ and $R_{i+1,2L-1}=16^{-2L-1}R_{i,L}$,
the balls $B_{il}$ are pairwise disjoint. Moreover,
$h_J^\epsilon=16^{-3J/L^{p-2}}\asymp1$.
On each $B_{il}$ we rescale the profile used in
\cite[proof of Theorem~2.15~(ii), Case~1]{BGX}.
For $M>np+2n+2$, put
\[
 S_l(z):=1+\frac{16^{ln}}{L(1+|z|)^n}+16^{ln}\eta_{0,M}(z),\qquad
 w(x):=\begin{cases}
 R_{il}^{-n+\epsilon}S_l(x/h_i+16^le_1)^{1-p},&x\in B_{il},\\
 |x|^{-n+\epsilon},&x\notin\bigcup_{i,l}B_{il}.
 \end{cases}
\]
We claim that $[w]_{A_p}\asymp L^{p-1}$. Since $l<2L$,
\[
 \int_{|z|<16^l/8}S_l(z)\dd z
 \lesssim 16^{ln}\left(1+\frac{l}{L}\right)\lesssim 16^{ln}.
\]
Thus $w(x)\lesssim |x|^{-n+\epsilon}$ and, for $\sigma:=w^{-1/(p-1)}$,
\[
 \sigma(B_{il})\lesssim R_{il}^{(n-\epsilon)/(p-1)}h_i^n16^{ln}
 =R_{il}^{n+(n-\epsilon)/(p-1)}.
\]
If $B=B(c,t)$ with $|c|\le4t$, geometric summation gives
\[
 w(B)\lesssim\epsilon^{-1}t^\epsilon,\qquad
 \sigma(B)\lesssim t^{n+(n-\epsilon)/(p-1)}
 +\sum_{R_{il}\le6t}R_{il}^{n+(n-\epsilon)/(p-1)}
 \lesssim t^{n+(n-\epsilon)/(p-1)}.
\]
If $|c|>4t$, then $|x|\asymp|c|$ on $B$. If $B$ avoids all $B_{il}$,
$w$ is comparable to a constant on $B$. Otherwise $B$ meets exactly one
$B_{il}$ and
\[
 w(x)\asymp R_{il}^{-n+\epsilon}S_l(x/h_i+16^le_1)^{1-p},\quad x\in B,
\]
since $S_l(z)\asymp1$ for $|z|\ge 16^l/8$.
Write $(B+R_{il}e_1)/h_i=B(z_0,s)$. If $|z_0|>2s$, then $S_l(z)\asymp S_l(z_0)$
on this ball. If $|z_0|\le2s$, integration over $B(0,3s)$ yields
\[
 \fint_{B(z_0,s)}S_l(z)\dd z\lesssim1+\frac{16^{ln}}{(1+s)^n},\qquad
 \inf_{z\in B(z_0,s)}S_l(z)\gtrsim1+\frac{16^{ln}}{L(1+s)^n}.
\]
Here for $s>16^l$ we use $\log(2+s)\lesssim L+(s/16^l)^n$.
Consequently,
\[
 \frac{w(B)}{|B|}\left(\frac{\sigma(B)}{|B|}\right)^{p-1}
 \lesssim\left(\frac{\fint_{B(z_0,s)}S_l(z)\dd z}{\inf_{z\in B(z_0,s)}S_l(z)}\right)^{p-1}
 \lesssim L^{p-1}.
\]
For $B=B(0,h_J)$, $w(x)=|x|^{-n+\epsilon}$ on $B$, giving the reverse bound $\epsilon^{-1}=L^{p-1}$
up to a constant.

\par\smallskip
\noindent\textbf{Step 2.} Choose $b,\zeta$ as in Proposition~\ref{prop:spikes}.
Write $h_i=2^{-j_i}$ and put
\[
 g_{j_i}(x):=e^{2\pi i x_1/h_i}\sum_{l=L}^{2L-1} 16^{ln} b(x/h_i+16^le_1),
 \qquad f:=\sum_{i=1}^J h_i^\alpha g_{j_i},
\]
\[
 m(\xi):=\sum_{i=1}^J\zeta(h_i\xi)\sum_{l=L}^{2L-1} 16^{-ln}
 e^{-2\pi i R_{il}(\xi_1-1/h_i)} .
\]
By \eqref{eq:lower-blocks} and \eqref{eq:lower-translates} with
$d_l=2^jR_{il}\asymp 16^l$ whenever $|j-j_i|\le3$,
\[
 \|\vec f\|_{\dot F_p^{\alpha,q}(W)}=\|\{g_{j_i}\}_{i=1}^J\|_{L^p(w;\ell^q)},
 \qquad \mathcal K_u^{n,\infty}[m]\lesssim1.
\]
Since $S_l(z)\ge 16^{ln}\eta_{0,M}(z)$, the change of variables $z=x/h_i+16^le_1$ gives
\[
 \begin{aligned}
 \int_{B_{il}}16^{lnp}|b(x/h_i+16^le_1)|^pw(x)\dd x
 &\le 16^{ln}h_i^n R_{il}^{-n+\epsilon}
 \int_{\rn}|b(z)|^p(1+|z|)^{M(p-1)}\dd z\\
 &\lesssim R_{il}^{\epsilon}\le1.
 \end{aligned}
\]
For $t\ge R_{il}/8$, $w(B(-R_{il}e_1,t))\lesssim L^{p-1}t^\epsilon$.
Hence, by Schwartz decay, for $K>np+2$,
\[
 \int_{\rn\setminus B_{il}}16^{lnp}|b(x/h_i+16^le_1)|^pw(x)\dd x
 \lesssim L^{p-1}16^{lnp}\sum_{k=0}^\infty(2^k\cdot16^l)^{-K}(2^k R_{il})^\epsilon
 \lesssim L^{p-1}16^{l(np-K)}.
\]
By disjointness of the $B_{il}$ and the triangle inequality in $L^p(w;\ell^q)$,
\[
 \|\vec f\|_{\dot F_p^{\alpha,q}(W)}
 \lesssim(JL)^{1/p}+JL^{1-1/p}\sum_{l=L}^{2L-1}16^{l(n-K/p)}
 \lesssim(JL)^{1/p}.
\]

\par\smallskip
\noindent\textbf{Step 3.} Since $b\ge0$, for $|x|\le ch_J$ and $1\le i\le J$,
\[
 |T_m g_{j_i}(x)|
 =\sum_{l,k=L}^{2L-1}16^{n(k-l)} b(x/h_i+(16^k-16^l)e_1)
 \ge\sum_{l=L}^{2L-1}b(x/h_i)\gtrsim L.
\]
All modified balls lie outside $B(0,ch_J)$, so
$w(B(0,ch_J))\asymp h_J^\epsilon/\epsilon\asymp L^{p-1}$.
With $W=wI_N$ and $\vec f=f\vec e_1$, we obtain
\[
 \|T_m\vec f\|_{\dot F_p^{\alpha,q}(W)}\gtrsim L^{2-1/p}J^{1/q}.
\]
Since $J\asymp L^{p-2}$,
\[
 \frac{\|T_m\vec f\|_{\dot F_p^{\alpha,q}(W)}}
 {\mathcal K_u^{n,\infty}[m]\|\vec f\|_{\dot F_p^{\alpha,q}(W)}}
 \gtrsim L^{2-2/p}J^{1/q-1/p}
 \asymp [w]_{A_p}^{1/q+(1-1/q)/(p-1)}.
\]
Take $L:=\lfloor(A/C_0)^{1/(p-1)}\rfloor$ with $C_0$ sufficiently large.
Then $[w]_{A_p}\le A$ and $L^{p-1}\asymp A$ for all sufficiently large $A$.
The conclusion follows from \eqref{eq:char} applied to
$m/\mathcal K_u^{n,\infty}[m]$.
\end{proof}

\subsection{Completion of the proof of Theorem~\ref{th:weight}}
For $u=\infty$, combine \eqref{eq:lower-smooth} and \eqref{eq:lower-fixed}.
For $u<\infty$, \eqref{eq:lower-annular} and \eqref{eq:lower-smooth} give
\[
\Phi_{p,q,u}^{n/\min\{1,p\},\infty}(A)\gtrsim A^{2/p},\qquad
\Phi_{p,q,u}^{s,t}(A)\gtrsim A^{1/q},\qquad 0<q\le\infty.
\]
For $0<u<\infty$, $q<p$ and $1/q<1/\min\{1,p\}+1/u$, Propositions~\ref{prop:spikes}
and~\ref{prop:common-ball-lower} yield the additional bounds
\[
 \Phi_{p,q,u}^{n/\min\{1,p\},\infty}(A)\gtrsim
 \begin{cases}
 A^{1/p+1/q},&q<p\le1,\\
 A^{2/p+1/q-1},&q<1<p\le2,\\
 A^{1/q+(1-1/q)/(p-1)},&2<p,\ 1<q<p.
 \end{cases}
\]
Together with the upper estimates in Sections~\ref{sec:small}--\ref{sec:count},
these bounds prove \eqref{eq:optimal-power}.

\medskip
\noindent\textbf{Acknowledgements.}
Generative AI tools assisted with the exploration of multiplier
estimates, the construction of examples, the development of
proofs and the preparation of the manuscript.

\medskip
\begingroup
\raggedright
\noindent\textbf{Funding.}
This work was supported by the National Natural Science Foundation of
China (Grant No.~12561002), the Guangxi Natural Science Foundation
(2026GXNSFBA00640069), and the Hainan Provincial Natural Science Foundation
of China (Grant No.~126MS0135).
\par
\endgroup

\medskip
\noindent\textbf{Data Availability.}
No data are associated with this article.

\section*{Declarations}
\addcontentsline{toc}{section}{Declarations}
\noindent\textbf{Competing Interests.}
The authors declare that they have no competing interests related to
the research in this article.

\phantomsection
\addcontentsline{toc}{section}{References}
\begingroup
\hypersetup{linkcolor=blue}

\endgroup

\bigskip
\noindent\begin{minipage}{\textwidth}
\noindent Tengfei Bai, Pengfei Guo

\medskip
\noindent School of Mathematics and Statistics, Hainan Normal University,\\
Haikou, Hainan 571158, China

\medskip
\noindent Jingshi Xu (Corresponding author)

\medskip
\noindent School of Mathematics and Computing Science, Guangxi Colleges and
Universities Key Laboratory of Data Analysis and Computation, Guilin
University of Electronic Technology, Guilin, 541004, China

\smallskip
\noindent {\it E-mails}:
\texttt{202311070100007@hainnu.edu.cn} (T. Bai)

\noindent\phantom{{\it E-mails:}}
\texttt{guopf999@163.com} (P. Guo)

\noindent\phantom{{\it E-mails:}}
\texttt{jingshixu@126.com} (J. Xu)
\end{minipage}

\end{document}